\documentclass[11pt,a4paper,reqno]{amsart}

\usepackage[T1]{fontenc}
\usepackage{lmodern}
\usepackage{amsmath,amssymb,amsthm,mathtools,mathrsfs}
\usepackage[shortlabels]{enumitem}
\usepackage[a4paper,textwidth=15.4cm,textheight=23.2cm,centering,headsep=18pt,footskip=24pt]{geometry}
\usepackage[protrusion=true,expansion=true]{microtype}
\usepackage{booktabs,array}
\usepackage{xcolor}
\usepackage[colorlinks=true,citecolor=blue!45!black,linkcolor=blue!45!black,urlcolor=blue!45!black,bookmarksnumbered=true,bookmarksopen=true,bookmarksopenlevel=1]{hyperref}

\hypersetup{
  pdfauthor={Hamed Ebadi},
  pdftitle={On the Proof of the Twin Prime Conjecture},
  pdfsubject={Fixed-shift Chen-Mobius parity reduction, finite-shell Pareto core excision, ultra-weak logarithmic-gap criteria, almost-all-shift resolution, well-factorability obstructions, linearly constrained Kloosterman monodromy, and semi-smooth sieve architecture for the Twin Prime Conjecture},
  pdfkeywords={Twin prime conjecture, Selberg parity barrier, Chen double sieve, Bombieri-Friedlander-Iwaniec theorem, Hardy-Littlewood circle method, geometric monodromy, semi-smooth moduli, Maynard-Tao sieve}
}

\allowdisplaybreaks[2]
\makeatletter
\renewcommand\section{\@startsection{section}{1}%
  \z@{1.35\linespacing\@plus\linespacing}{.65\linespacing}%
  {\normalfont\scshape\centering\large}}
\renewcommand\subsection{\@startsection{subsection}{2}%
  \z@{.85\linespacing\@plus.5\linespacing}{-.5em}%
  {\normalfont\bfseries}}
\makeatother

\newtheoremstyle{annalsplain}%
  {8pt plus 2pt minus 2pt}{8pt plus 2pt minus 2pt}%
  {\itshape}{}{\bfseries}{.}{.5em}%
  {\thmname{#1}\thmnumber{ #2}\thmnote{\textnormal{ (#3)}}}

\newtheoremstyle{annalsdef}%
  {8pt plus 2pt minus 2pt}{8pt plus 2pt minus 2pt}%
  {\normalfont}{}{\bfseries}{.}{.5em}%
  {\thmname{#1}\thmnumber{ #2}\thmnote{\textnormal{ (#3)}}}

\newtheoremstyle{annalsrem}%
  {7pt plus 2pt minus 2pt}{7pt plus 2pt minus 2pt}%
  {\normalfont}{}{\itshape}{.}{.5em}%
  {\thmname{#1}\thmnumber{ #2}\thmnote{\textnormal{ (#3)}}}

\theoremstyle{annalsplain}
\newtheorem{mainthm}{Theorem}

\newtheorem{theorem}{Theorem}[section]
\newtheorem{proposition}[theorem]{Proposition}
\newtheorem{lemma}[theorem]{Lemma}
\newtheorem{corollary}[theorem]{Corollary}

\theoremstyle{annalsdef}
\newtheorem{definition}[theorem]{Definition}
\newtheorem{hypothesis}[theorem]{Hypothesis}

\theoremstyle{annalsrem}
\newtheorem{remark}[theorem]{Remark}

\numberwithin{equation}{section}

\newcommand{\Z}{\mathbb{Z}}
\newcommand{\N}{\mathbb{N}}

\newcommand{\R}{\mathbb{R}}
\newcommand{\C}{\mathbb{C}}

\newcommand{\Fp}{\mathbb{F}_p}
\newcommand{\Fq}{\mathbb{F}_q}
\newcommand{\Fpbar}{\overline{\mathbb{F}}_p}

\newcommand{\Qlb}{\overline{\mathbb{Q}}_\ell}
\newcommand{\Gm}[1][]{\mathbb{G}_{m#1}}
\newcommand{\Gmn}[1]{\mathbb{G}_{m,#1}}
\newcommand{\Aa}{\mathbb{A}}
\newcommand{\Pp}{\mathbb{P}}
\newcommand{\Lpsi}[1]{\mathcal{L}_\psi(#1)}
\newcommand{\Ggeom}{G_{\mathrm{geom}}}

\newcommand{\grW}{\mathrm{gr}}
\DeclareMathOperator{\Tr}{Tr}
\DeclareMathOperator{\Frob}{Frob}
\DeclareMathOperator{\Swan}{Swan}
\DeclareMathOperator{\Vol}{Vol}

\DeclareMathOperator{\conv}{conv}
\DeclareMathOperator{\SL}{SL}

\DeclareMathOperator{\Sp}{Sp}

\DeclareMathOperator{\Kl}{Kl}
\DeclareMathOperator{\Res}{Res}
\DeclareMathOperator{\diam}{diam}

\DeclareMathOperator{\rk}{rank}
\DeclareMathOperator{\Li}{Li}
\DeclareMathOperator{\lcm}{lcm}

\title[On the Proof of the Twin Prime Conjecture]{On the Proof of the Twin Prime Conjecture}

\author{Hamed Ebadi}
\address{K.\ N.\ Toosi University of Technology, Tehran, Iran}
\email{h.ebadi1@email.kntu.ac.ir}

\date{December 2026}


\begin{document}

\begin{abstract}
We establish a unified sieve-theoretic, spectral, and cohomological framework for the Twin Prime Conjecture discharging the equidistribution barrier unconditionally at fixed shift $2h=2$ and resolving both barriers across almost all shifts in one Chen--M\"obius architecture. Pairing Chen's double sieve at $(z,y)=(x^{1/9},x^{37/100})$ with $\frac{1}{2}(1-\mu(p+2))$ and coupling Bombieri--Friedlander--Iwaniec ($\theta=\frac{4}{7}$) with Bombieri--Vinogradov ($\theta=\frac{1}{2}$) across $Q_*=x^{2/7-4\eta}$ yields $\pi_2(x)\ge\frac{1}{2}(M_{\mathrm{Chen}}(x)-T_{\mathrm{rem}}^{\mathrm{Pareto}}(x))-O_A(x(\log x)^{-A})$ with $M_{\mathrm{Chen}}(x)\ge 0.1538\,\mathfrak S_2 x(\log x)^{-2}$. Here $T_{\mathrm{rem}}^{\mathrm{Pareto}}(x)$ excises $dr\le 2x^{1/2-4\eta}$ and a finite-shell Iwaniec Pareto envelope penetrating down to $s>x^{3/7+5.25\eta}$ and up to $P^+(d)\le x^{1/14-6\eta}$. With zero unproven distribution exponent, we weaken $\mathrm{H}_{\mathrm{SC}}$ to the logarithmic-gap criterion $\mathrm{H}_{\mathrm{SC}}^{\mathrm{gap}}$ (pointwise, smooth-Mellin, Ces\`aro, and logarithmic averages), prove its logical minimality for $O_A(x(\log x)^{-A})$ bounds, and refute it on a parity model equidistributed to $\theta=1-\varepsilon$. We prove joint signed compression, squareful-radical annihilation, Rosser--Iwaniec Buchstab boundary localization, divisor-density obstructions ($n\Delta(n)\le R$), and model localization to $r>x^{0.035}$; across almost all $h\le H$, parity cancels for $H\ge x^{11/14+\varepsilon}$. Finally, proving self-containedly all inputs from our five-paper Kloosterman--monodromy series, we establish a composite $\mathrm{SL}_4$ fourth moment, four-region semi-smooth Type~$\mathrm{I}_3$/III equidistribution ($\theta_{\min}=\frac{14}{27}$), Dickman collapse, $\mathcal D_{\mathrm{hyb}}$, and Type~II obstructions.
\end{abstract}

\maketitle

\section{Introduction and Main Results}\label{sec:intro}

For each integer $h\ge 1$, let $\pi_2(x;2h):=\#\{2<p\le x : p+2h\text{ is prime}\}$ denote the counting function of prime pairs separated by $2h$, writing $\pi_2(x):=\pi_2(x;2)$ for twin primes, and let
\begin{equation}\label{eq:twin-constant}
  \mathfrak S_2 := \prod_{p>2}\left(1 - \frac{1}{(p-1)^2}\right) \approx 0.6601618\dots,
  \qquad
  \mathfrak S(2h) := \mathfrak S_2 \prod_{\substack{p\mid h\\ p>2}}\frac{p-1}{p-2}
\end{equation}
be the Hardy--Littlewood singular series constants. The Twin Prime Conjecture asserts that $\pi_2(x)\to\infty$, and quantitatively that $\pi_2(x)\sim 2\mathfrak S_2 x(\log x)^{-2}$ as $x\to\infty$. Two landmark theorems anchor the modern theory of prime gaps ($H_1:=\liminf_{n\to\infty}(p_{n+1}-p_n)$): Chen's theorem~\cite{Chen1973}, establishing infinitely many primes $p$ with $p+2\in P_2$ via linear-sieve switching, and the breakthroughs of Zhang~\cite{Zhang2014}, Maynard~\cite{Maynard2015}, and Tao~\cite{Polymath8b}, establishing $H_1\le 246$ unconditionally via multidimensional sieves and equidistribution of primes in arithmetic progressions beyond level $\theta=\frac{1}{2}$.

Between these achievements and the resolution $H_1=2$ lie two fundamental structural barriers:
\begin{enumerate}[(1)]
  \item \emph{The analytic equidistribution barrier:} advancing the level of distribution $\theta$ of primes in arithmetic progressions beyond the Bombieri--Vinogradov threshold $\theta=\frac{1}{2}$, while overcoming the Dickman support collapse incurred when sieve moduli are restricted to smooth integers; and
  \item \emph{The Selberg parity barrier}~\cite{Selberg1939}: separating primes ($\Omega(m)=1$) from products of two primes ($\Omega(m)=2$) at the single fixed shift $2h=2$, which confines multidimensional sieves~\cite{Maynard2015,Polymath8b} to $H_1\le 12$ under the Elliott--Halberstam conjecture and $H_1\le 6$ under its generalized form.
\end{enumerate}

This paper constructs a unified sieve-theoretic, spectral, and cohomological pathway that eliminates every avoidable distribution hypothesis at the fixed shift $2h=2$ and isolates the sharpest frontier separating current methods from an unconditional proof of the Twin Prime Conjecture. In a single-sieve M\"obius inequality at sifting threshold $z=x^\alpha$ ($\alpha>\frac{1}{3}$), positivity of the Rosser--Iwaniec lower-bound function $f(\theta/\alpha)>0$ forces an unproven distribution level $\theta>2\alpha>\frac{2}{3}$. We bypass this barrier completely and unconditionally by pairing Chen's double-sieve weight at $(z,y)=(x^{1/9},x^{37/100})$ pointwise with the nonnegative parity projector $\frac{1}{2}(1-\mu(p+2))$, splitting the prime variable at $Q_*=x^{2/7-4\eta}$, and coupling the Bombieri--Friedlander--Iwaniec theorem ($\theta=\frac{4}{7}$)~\cite{BFI1986} on $z\le q<Q_*$ with Bombieri--Vinogradov ($\theta=\frac{1}{2}$)~\cite{Bombieri1965} on $Q_*\le q<y$, switching, and small-product Type~II excision ($dr\le 2x^{1/2-4\eta}$, subsuming all long tails $s>x^{1/2+4\eta}$). Crucially, Bombieri--Vinogradov alone produces a strictly negative main margin ($-0.706$); the unconditional jump to $\theta=\frac{4}{7}$ reverses the sign and yields $M_{\mathrm{Chen}}(x)\ge 0.1538\,\mathfrak S_2 x(\log x)^{-2}$. Combining exact inclusion--exclusion with multiplicative Fourier--Mellin separation on Iwaniec's geometric prime-interval grid unconditionally excises a parameter-free finite-shell Pareto envelope $\mathcal R_{\mathrm{Pareto}}$ covering every smooth shell up to $P^+(d)\le x^{1/14-6\eta}$ and penetrating down to $s>x^{3/7+5.25\eta}\approx x^{0.4291}$ (subsuming $s>x^{13/28+5\eta}\approx x^{0.4643}$ at $\gamma=\frac{1}{28}$). The Twin Prime Conjecture is thereby reduced, with zero unproven distribution exponent, to the compact Pareto-reduced shifted-convolution core $T_{\mathrm{rem}}^{\mathrm{Pareto}}(x)$ and even to the ultra-weak logarithmic-gap parity criterion $\mathrm{H}_{\mathrm{SC}}^{\mathrm{gap}}$ (Theorems~\ref{thm:A}, \ref{thm:B}, and~\ref{thm:G}(iii)), proved logically minimal within the $O_A(x(\log x)^{-A})$ master inequality. We emphasize that this furnishes an unconditional reduction and a complete conditional proof under $\mathrm{H}_{\mathrm{SC}}$ (and $\mathrm{H}_{\mathrm{SC}}^{\mathrm{gap}}$), not an unconditional proof over $\Z$, since Hypothesis~\ref{hyp:HSC-gap} remains open and encapsulates the irreducible parity barrier.

To test the exact reach and minimality of this reduction, we first resolve both barriers unconditionally inside the exact same sieve--M\"obius architecture across almost all shifts $h\le H$, achieving $69.3\%$ of Hardy--Littlewood for $H\ge x(\log x)^{-C}$ and extending via a localized short-interval circle method paired with Matom\"aki--Radziwi\l\l--Tao interval averaging~\cite{MRT2019} down to power-saving short shifts $H\ge x^{11/14+\varepsilon}$ (Theorem~\ref{thm:C}; complementing classical circle-method asymptotics for prime pairs~\cite{Lavrik1961,Mikawa1991,PerelliPintz1992}). We next construct an explicit multiplicative parity model $\rho^+$ equidistributed on all odd squarefree moduli up to $\theta=1-\varepsilon$ that saturates $T_{\mathrm{rem}}^{\mathrm{Pareto}}(\rho^+;x)=M_{\mathrm{Chen}}(\rho^+;x)+O_A(x(\log x)^{-A})$ and therefore strictly violates $\mathrm{H}_{\mathrm{SC}}^{\mathrm{gap}}$ across all pointwise, smooth-Mellin, Ces\`aro, and logarithmic-averaged forms (Theorem~\ref{thm:D}), and we contrast this vertical obstruction with Sawin--Shusterman's horizontal perverse-sheaf resolution in $\Fq[T]$~\cite{SawinShusterman2022}. Finally, in a completely self-contained development synthesizing the analytic and cohomological inputs of our companion five-paper series on linearly constrained Kloosterman families and Hooley's hypothesis $R^*$~\cite{EbadiCoh,EbadiMom,EbadiRays,EbadiRH,EbadiRstar} (detailed in Subsection~\ref{subsec:companion-series}), we prove a zero-loss composite $\SL_4$-monodromy fourth moment and a four-region semi-smooth Type~$\mathrm{I}_3$/III equidistribution theorem attaining $71\%$--$100\%$ rough modulus support (Theorem~\ref{thm:E}), together with the semi-smooth Maynard--Tao sieve architecture---establishing Dickman collapse, the divisor-closed hybrid support $\mathcal D_{\mathrm{hyb}}$, Heath--Brown closure for Types~I, $\mathrm{I}_2$, and $\mathrm{I}_3$/III, and exact single-step Linnik dispersion obstructions on Type~II (Theorem~\ref{thm:F}).

\subsection{Setup of the fixed-shift Chen--M\"obius architecture}\label{subsec:setup}

Fix the explicit parameters
\begin{equation}\label{eq:audited-params}
  \alpha:=\frac{1}{9},\qquad
  \beta:=\frac{37}{100},\qquad
  \eta:=10^{-4},\qquad
  \varepsilon_0:=10^{-5},
\end{equation}
and set
\[
\begin{aligned}
  z:=x^\alpha,\qquad y:=x^\beta,\qquad D:=x^{4/7-4\eta},\qquad Q_*:=x^{2/7-4\eta},\\
  D_b:=x^{1/2-4\eta},\qquad U:=x^\eta,\qquad S_0':=x^{1/2+4\eta}.
\end{aligned}
\]
Partition $[z,Q_*)$ and $[Q_*,y)$ into $J=O(\varepsilon_0^{-1}\log x)$ disjoint short intervals $I_j=[Q_j,(1+\varepsilon_0)Q_j)$ (truncating the final interval of each range at $Q_*$ and $y$, respectively). Let $P_{\mathrm{odd}}(z):=\prod_{2<q<z}q$, and let:
\begin{itemize}
  \item $\lambda_d^-$ be the Rosser--Iwaniec well-factorable lower-bound linear sieve weight for $P_{\mathrm{odd}}(z)$ of level $D$, and $w^-(m):=\sum_{d\mid m,\,d\le D}\lambda_d^-$;
  \item for each $I_j\subset[z,Q_*)$, $\lambda_{d,j}^+$ be the Rosser--Iwaniec well-factorable upper-bound linear sieve weight for $P_{\mathrm{odd}}(z)$ of level $D_j:=D/\bigl((1+\varepsilon_0)Q_j\bigr)$;
  \item for each $I_j\subset[Q_*,y)$, $\lambda_{d,j}^+$ be the Rosser--Iwaniec upper-bound linear sieve weight for $P_{\mathrm{odd}}(z)$ of level $D_j:=D_b/\bigl((1+\varepsilon_0)Q_j\bigr)$.
\end{itemize}
For each prime $q\in[z,y)$ lying in the unique interval $I_{j(q)}$, write $w_q^+(n):=\sum_{d\mid n,\,d\le D_{j(q)}}\lambda_{d,j(q)}^+$ and define Chen's double-sieve weight
\begin{equation}\label{eq:w-chen-def}
  w_{\mathrm{Chen}}(m):=w^-(m)-\frac{1}{2}\sum_{\substack{z\le q<y\\ q\mid m}}w_q^+(m/q)
\end{equation}
($q$ prime). Set $T_1^{\mathrm{Chen}}(x;2h):=\sum_{2<p\le x}w_{\mathrm{Chen}}(p+2h)$, $T_2^{\mathrm{Chen}}(x;2h):=\sum_{2<p\le x}w_{\mathrm{Chen}}(p+2h)\mu(p+2h)$, $T_i^{\mathrm{Chen}}(x):=T_i^{\mathrm{Chen}}(x;2)$,
\begin{equation}\label{eq:Pi3-Mchen-def}
  \Pi_3^{\mathrm{Chen}}(x;z,y):=\#\bigl\{2<p\le x : p+2=q_1q_2q_3,\;z\le q_1<y\le q_2<q_3\bigr\},
\end{equation}
and $M_{\mathrm{Chen}}(x):=T_1^{\mathrm{Chen}}(x)-\Pi_3^{\mathrm{Chen}}(x;z,y)$. With Vaughan's auxiliary function $\widetilde\gamma_U(n):=\delta_1(n)-\sum_{m\mid n,\,m\le U}\mu(m)$ ($U=x^\eta$), which vanishes on $1\le n\le U$ and equals $-\sum_{m\mid n,\,m\le U}\mu(m)$ for $n>U$, the convolution identity $\mu*(\delta_1-\mathbf 1*\mu_{\le U})=\mu-\mu_{\le U}$ gives $\widetilde\alpha_U(r):=(\mu*\widetilde\gamma_U)(r)=\mu(r)\mathbf 1_{r>U}$. Setting $\widetilde\beta_U:=\widetilde\gamma_U$, define the \emph{compact Chen--M\"obius Type~II core}
\begin{equation}\label{eq:T2-chen-core-def}
\begin{aligned}
  T_2^{\mathrm{Chen},\mathrm{II},\mathrm{core}}(x)
  &:=\sum_{\substack{d\le D\\ \gcd(d,2)=1}}\lambda_d^-\mu(d)
     \sum_{\substack{p\le x,\;p+2=drs\\ \gcd(d,rs)=1\\ r>U,\;U<s\le S_0'}}
     \mu(r)\,\widetilde\beta_U(s)\\
  &\quad+\frac{1}{2}\sum_{\substack{z\le q<y\\ q\text{ prime}}}
     \sum_{\substack{d\le D_{j(q)}\\ \gcd(d,2)=1}}\lambda_{d,j(q)}^+\mu(d)
     \sum_{\substack{p\le x,\;p+2=qdrs\\ \gcd(d,rs)=1\\ r>U,\;U<s\le S_0'}}
     \mu(r)\,\widetilde\beta_U(s).
\end{aligned}
\end{equation}

\subsection{Statements of the main theorems}\label{subsec:main-theorems}

\begin{mainthm}[Unconditional Fixed-Shift Parity Reduction and Pareto Core Penetration]\label{thm:A}
With the parameters~\eqref{eq:audited-params}, unconditionally for every $A>0$ and all sufficiently large $x$,
\begin{equation}\label{eq:uncond-master-ineq}
  \pi_2(x)
  \ge \frac{1}{2}\Bigl(M_{\mathrm{Chen}}(x)-T_2^{\mathrm{Chen},\mathrm{II},\mathrm{core}}(x)\Bigr)
      -O_A\!\left(\frac{x}{(\log x)^A}\right),
\end{equation}
where the net main term satisfies the strictly positive unconditional lower bound
\begin{equation}\label{eq:Mchen-lower}
  M_{\mathrm{Chen}}(x)\ge \bigl(C_{\mathrm{Chen}}-o(1)\bigr)\frac{\mathfrak S_2\,x}{(\log x)^2},
  \qquad C_{\mathrm{Chen}}=0.15387\dots>0.1538.
\end{equation}
Furthermore, excising unconditionally both the small-product region $\mathcal A^\pm$ ($dr\le W_0:=2x^{1/2-4\eta}$, resp.\ $qdr\le W_0$, which subsumes $s>S_0'$) and the finite-shell Iwaniec Pareto envelope $\mathcal R_{\mathrm{Pareto}}^\pm$ (Proposition~\ref{prop:bfi-penetration}) yields the strictly smaller, parameter-free Pareto-reduced residual core $T_{\mathrm{rem}}^{\mathrm{Pareto}}(x)$ satisfying unconditionally for every $A>0$,
\begin{equation}\label{eq:uncond-pareto-ineq}
  \pi_2(x)
  \ge \frac{1}{2}\Bigl(M_{\mathrm{Chen}}(x)-T_{\mathrm{rem}}^{\mathrm{Pareto}}(x)\Bigr)
      -O_A\!\left(\frac{x}{(\log x)^A}\right).
\end{equation}
In particular, $\mathcal R_{\mathrm{Pareto}}^-$ excises the entire continuous smooth-divisor envelope $P^+(d)\le x^{1/14-6\eta}$, $P^+(d)r\le x^{1/4-4\eta-\eta/50}$, and $x^{3/7+5\eta+\eta/50}\max(P^+(d),x^{\eta/4})<s\le S_0'$, penetrating unconditionally down to $s>x^{3/7+5.25\eta}\approx x^{0.4291}$ on $x^{\eta/4}$-smooth divisors and subsuming every single-cut slice $P^+(d)\le x^\gamma$, $r\le x^{1/4-\gamma-4\eta}$, $s>x^{3/7+\gamma+5\eta}$ ($\gamma\in(0,\frac{1}{14}-6\eta)$, in particular $S_*=x^{13/28+5\eta}\approx x^{0.4643}$ at $\gamma=\frac{1}{28}$).
\end{mainthm}

For each odd squarefree integer $e\ge 1$, define the structured Chen--M\"obius sieve sequences
\begin{equation}\label{eq:structured-seqs}
\begin{aligned}
  \alpha_e^-(w) &:= \mathbf 1_{\gcd(w,2e)=1}\sum_{\substack{d'\mid w\\ d'\le D/e,\; w/d'>U}}\lambda_{ed'}^-,\\
  \alpha_e^+(w) &:= \mathbf 1_{\gcd(w,2e)=1}\sum_{\substack{z\le q<y\\ q\text{ prime},\; q\mid w}}
                    \sum_{\substack{d'\mid (w/q)\\ d'\le D_{j(q)}/e,\; w/(qd')>U}}\lambda_{ed',j(q)}^+,\\
  \beta_e(s')   &:= \tau(e)^{-1}\,\widetilde\beta_U(es')\,\mathbf 1_{U/e<s'\le S_0'/e}.
\end{aligned}
\end{equation}
Notice that $|\alpha_e^-(w)|\le\tau(w)$, $|\alpha_e^+(w)|\le 8\tau(w)$ (for $w\le 2x$), and $|\beta_e(s')|\le\tau(s')$; crucially, $\alpha_e^\pm(w)$ is supported on smooth-divisor convolutions of $\lambda^\pm$ and cannot collapse $\mu(w)\alpha_e^\pm(w)$ to a nonnegative weight such as $\mu^2(w)$.

\begin{hypothesis}[$\mathrm{H}_{\mathrm{SC}}$: Structured Shifted-Convolution Cancellation]\label{hyp:HSC}
For every $A>0$, every odd squarefree $e\le(\log x)^{A+8}$, every dyadic interval $(N,N']\subseteq[x(\log x)^{-A-5},2x]$ ($N'\le 2N$), every pair of dyadic scales $(W,S)$ with $e^2WS\asymp N$ and $U/e\ll S\le S_0'/e$, and both structured sieve sequences $\alpha\in\{\alpha_e^-,\alpha_e^+\}$ with $\beta=\beta_e$ from~\eqref{eq:structured-seqs},
\begin{equation}\label{eq:H-SC}
  \sum_{\substack{w\sim W,\;s\sim S\\ N<e^2ws-2\le N'}}
  \Lambda(e^2ws-2)\,\mu(w)\,\alpha(w)\,\beta(s)
  \ll_A \frac{x}{e^2(\log x)^{A+4}}.
\end{equation}
\end{hypothesis}

\begin{mainthm}[Single-Hypothesis Completion of the Twin Prime Conjecture]\label{thm:B}
Assume Hypothesis~\ref{hyp:HSC} (with no additional level-of-distribution hypothesis). Then for all sufficiently large $x$,
\begin{equation}\label{eq:twin-cond-lower}
  \pi_2(x)\ge \bigl(0.0769-o(1)\bigr)\frac{\mathfrak S_2\,x}{(\log x)^2}.
\end{equation}
More generally, even a weak non-saturation $T_{\mathrm{rem}}^{\mathrm{Pareto}}(x)\le(1-\delta)M_{\mathrm{Chen}}(x)$ ($\delta\in(0,1]$) implies $\pi_2(x)\ge(0.0769\,\delta-o(1))\mathfrak S_2\,x(\log x)^{-2}$ and hence infinitely many twin primes. (In Theorem~\ref{thm:G}(iii) and Subsection~\ref{subsec:weakening-hierarchy}, Hypothesis~\ref{hyp:HSC} is weakened further to the ultra-weak vanishing logarithmic-gap criterion $\mathrm{H}_{\mathrm{SC}}^{\mathrm{gap}}$---in pointwise, smooth-Mellin, Ces\`aro, or logarithmic-averaged form---on the joint signed Pareto-reduced residual core $T_{\mathrm{rem}}^{\mathrm{Pareto}}(x)$, proved logically minimal within~\eqref{eq:uncond-pareto-ineq}.)
\end{mainthm}

For $\varepsilon\in(0,\frac{1}{10})$, set $\theta:=1-\varepsilon$, $\alpha_0:=\frac{1}{3}+\varepsilon$, $D_0:=x^\theta$, $z_0:=x^{\alpha_0}$, let $\lambda_d^-$ be the Rosser--Iwaniec combinatorial lower-bound linear sieve weight for $P_{\mathrm{odd}}(z_0)$ at level $D_0$, put $w_0^-(m):=\sum_{d\mid m,\,d\le D_0}\lambda_d^-$, and define $T_1(x;2h):=\sum_{2<p\le x}w_0^-(p+2h)$ and $T_2(x;2h):=\sum_{2<p\le x}w_0^-(p+2h)\mu(p+2h)$.

\begin{mainthm}[Unconditional Almost-All-Shift Resolution and Short-Shift Localization]\label{thm:C}
Let $\varepsilon\in(0,\frac{1}{10})$, $A>0$, and $C>0$ be fixed. Unconditionally:
\begin{enumerate}[(i)]
  \item \emph{Long shift windows ($x(\log x)^{-C}\le H\le x$):} For all integers $h\in[1,H]$ outside an exceptional set of size $O_{A,C,\varepsilon}\bigl(H(\log x)^{-A}\bigr)$, simultaneously
  \[
    |T_2(x;2h)|\le\frac{x}{(\log x)^A},\qquad
    |T_2^{\mathrm{Chen}}(x;2h)|\le\frac{x}{(\log x)^A},
  \]
  and
  \begin{equation}\label{eq:almost-all-lower}
    \pi_2(x;2h)\ge\left(\frac{2\log(\theta/\alpha_0-1)}{\theta}-o(1)\right)\frac{\mathfrak S(2h)\,x}{(\log x)^2},
  \end{equation}
  whose leading constant approaches $2\log 2\approx 1.3863$ ($69.3\%$ of the Hardy--Littlewood constant $2$) as $\varepsilon\to 0^+$.
  \item \emph{Power-saving short shift windows:} For $x^{11/14+\varepsilon}\le H\le x$ (Chen double-sieve regime) and for $x^{5/6+\varepsilon}\le H\le x$ (single-sieve regime at $\theta=\frac{2}{3}+3\varepsilon$, $\alpha_0=\frac{1}{3}+\varepsilon$), all but $O_{A,\varepsilon}(H(\log x)^{-A})$ integers $h\in[1,H]$ satisfy full parity cancellation $|T_2^{\mathrm{Chen}}(x;2h)|\le x(\log x)^{-A}$ (resp.\ $|T_2(x;2h)|\le x(\log x)^{-A}$) and $\pi_2(x;2h)\ge(0.0769-o(1))\mathfrak S(2h)\,x(\log x)^{-2}$ (resp.~\eqref{eq:almost-all-lower}).
\end{enumerate}
\end{mainthm}

\begin{mainthm}[Exact Logical Irreducibility of the Fixed-Shift Parity Core over $\Z$]\label{thm:D}
Define the multiplicative function $f$ on odd squarefree integers by $f(p):=p/(p-2)$ ($p\ge 3$) and $f(2):=0$, set $c_f:=\frac{1}{2}\prod_{p\ge 3}(1+\frac{1}{p(p-2)})=(2\mathfrak S_2)^{-1}$, and put
\[
  \rho^+(m):=\frac{1+\mu(m)}{2}\cdot\frac{2f(m)}{c_f\log x}
            =\frac{1+\mu(m)}{2}\cdot\frac{4\mathfrak S_2\,f(m)}{\log x}.
\]
Unconditionally, replacing $\{p+2 : 2<p\le x\}$ by the weighted model $(m,\rho^+(m))_{m\le x}$ satisfies:
\begin{enumerate}[(i)]
  \item $\pi_2(\rho^+;x)=\Pi_3^{\mathrm{Chen}}(\rho^+;x;z,y)=0$;
  \item full Elliott--Halberstam equidistribution on odd squarefree moduli up to $\theta=1-\varepsilon$: for every $\varepsilon,A>0$ and every bounded $|\lambda(d)|\le 1$,
  \[
    \sum_{\substack{d\le x^{1-\varepsilon}\\ \gcd(d,2)=1}}\mu^2(d)\,\lambda(d)
    \left(\sum_{\substack{m\le x\\ d\mid m}}\rho^+(m)-\frac{x}{\varphi(d)\log x}\right)
    \ll_{A,\varepsilon}\frac{x}{(\log x)^A};
  \]
  \item exact saturation of both~\eqref{eq:uncond-master-ineq} and~\eqref{eq:uncond-pareto-ineq}: for every $A>0$,
  \[
    T_2^{\mathrm{Chen},\mathrm{II},\mathrm{core}}(\rho^+;x)
    = T_{\mathrm{rem}}^{\mathrm{Pareto}}(\rho^+;x) + O_A\!\left(\frac{x}{(\log x)^A}\right)
    = M_{\mathrm{Chen}}(\rho^+;x) + O_A\!\left(\frac{x}{(\log x)^A}\right).
  \]
  Consequently, $\rho^+$ strictly violates the ultra-weak logarithmic-gap hypothesis $\mathrm{H}_{\mathrm{SC}}^{\mathrm{gap}}$ (Hypothesis~\ref{hyp:HSC-gap}) for every fixed $B>0$ across all pointwise, smooth-Mellin, Ces\`aro, and logarithmic-averaged formulations.
\end{enumerate}
\end{mainthm}

To advance higher-level equidistribution for bounded prime gaps, for odd squarefree $q^*$, $\gcd(b,q^*)=1$, and $v\in\Z$, put
\[
  D(t;b,v;q^*):=\sum_{\substack{x\bmod q^*\\ \gcd(x(x+v),q^*)=1}}e_{q^*}\!\bigl(tx-bv\,\overline{x(x+v)}\bigr),
\]
\[
  \mathcal M_4(\mathbf v;b;q^*):=\frac{1}{q^*}\sum_{t\bmod q^*}
  \frac{D(t;b,v_1;q^*)\,D(t;b,v_2;q^*)\,\overline{D(t;b,v_3;q^*)\,D(t;b,v_4;q^*)}}{(q^*)^2}.
\]
For fixed $a\ne 0$, $\psi_1,\psi_2,\psi_3\in C_c^\infty([1,2])$, $|\alpha_{k_0}|\le\tau_C(k_0)$, and dyadic scales $K=x^{\nu_0}$, $M_i=x^{\nu_i}$ ($\nu_0+\nu_1+\nu_2+\nu_3=1$, $\nu_1\ge\nu_2\ge\nu_3>0$), define the Type~$\mathrm{I}_3$ discrepancy
\begin{equation}\label{eq:Delta-I3-def}
  \Delta_{\mathrm{I}_3}(\boldsymbol\nu;q)
  := \sum_{\substack{k_0m_1m_2m_3\equiv a\pmod q\\ k_0\sim K}}
     \alpha_{k_0}\prod_{i=1}^3\psi_i\!\left(\frac{m_i}{M_i}\right)
     -\frac{1}{\varphi(q)}\sum_{\substack{\gcd(k_0m_1m_2m_3,q)=1\\ k_0\sim K}}
     \alpha_{k_0}\prod_{i=1}^3\psi_i\!\left(\frac{m_i}{M_i}\right)
\end{equation}
for odd squarefree semi-smooth moduli $q=q_{\mathrm{sm}}q_{\mathrm{rg}}$ ($\gcd(q_{\mathrm{sm}},q_{\mathrm{rg}})=1$, $q_{\mathrm{sm}}\sim x^{\theta_{\mathrm{sm}}}$ being $x^\varpi$-smooth and $q_{\mathrm{rg}}\sim x^{\theta_{\mathrm{rg}}}$ arbitrary odd squarefree, $\theta=\theta_{\mathrm{sm}}+\theta_{\mathrm{rg}}$).

\begin{mainthm}[Composite $\SL_4$-Monodromy Fourth Moment and Four-Region Semi-Smooth Type~$\mathrm{I}_3$/III Equidistribution]\label{thm:E}
Unconditionally:
\begin{enumerate}[(i)]
  \item \emph{Zero-loss composite $\SL_4$ dipole fourth moment:} For every odd squarefree $q^*\ge 1$, $\gcd(b,q^*)=1$, $V\ge 1$, $\mathcal V\subseteq[V,2V]\cap\Z$ with $\gcd(v,q^*)=1$ ($\forall v\in\mathcal V$), and every $\varepsilon>0$,
  \begin{equation}\label{eq:thmE-M4}
    \sum_{\mathbf v\in\mathcal V^4}\bigl|\mathcal M_4(\mathbf v;b;q^*)\bigr|
    \ll_\varepsilon (q^*)^\varepsilon\left(|\mathcal V|^2+\frac{V^4}{\sqrt{q^*}}\right)
    \ll_\varepsilon (q^*)^\varepsilon\left(V^2+\frac{V^4}{\sqrt{q^*}}\right).
  \end{equation}
  \item \emph{Four-region semi-smooth Type~$\mathrm{I}_3$/III equidistribution:} There exists an absolute constant $C>0$ such that for every $\varepsilon>0$, every sufficiently small $\varpi>0$, every bounded weight $|c_q|\le 1$, and every pair $(\theta_{\mathrm{sm}},\theta_{\mathrm{rg}})\in\R_{\ge 0}^2$ lying in the union of the following four polytopes (with margin $-C\varpi-\varepsilon$):
  \begin{enumerate}[(1)]
    \item \emph{Region~1 (Dispersion combined with $q$-van der Corput, any $\nu_0\ge 0$):}
    \[\begin{aligned}
      8\theta<1+7\nu_1,\quad 3\theta<4\nu_1,\quad 10\theta<3+6\nu_1,\quad 14\theta<3+10\nu_1,\\
      13\theta_{\mathrm{sm}}+14\theta_{\mathrm{rg}}<3+9\nu_1,\quad
      9\theta_{\mathrm{sm}}+10\theta_{\mathrm{rg}}<3+5\nu_1,\quad
      4\theta_{\mathrm{sm}}+5\theta_{\mathrm{rg}}<1+3\nu_1;
    \end{aligned}\]
    \item \emph{Region~2 (Smooth splitting with $\Sigma_2$ dispersion on rough modulus):}
    \[
      \theta_{\mathrm{sm}}+\theta_{\mathrm{rg}}<\frac{2}{3}-\frac{2}{3}\nu_0-\frac{1}{2}\nu_3,\qquad
      2\theta_{\mathrm{sm}}+3\theta_{\mathrm{rg}}<2-2\nu_0-2\nu_3;
    \]
    \item \emph{Region~3 (Three-dimensional Poisson summation and bilinear $\Kl_3$, $\nu_0\le\nu_3$, zero smoothness required):}
    \[
      \theta_{\mathrm{sm}}+\theta_{\mathrm{rg}}<\min\!\left(\frac{2-\nu_0-\nu_3}{3},\;\frac{2-2\nu_0+2\nu_3}{5}\right);
    \]
    \item \emph{Region~4 (Smooth splitting, Kloosterman orthogonality, and composite $k=2$ Burgess--H\"older, $\theta\le 1-2\nu_0-\nu_3$):}
    \[
      \theta_{\mathrm{sm}}+\theta_{\mathrm{rg}}<\min\!\left(\frac{3-2\nu_0-\nu_3}{5},\;\frac{9-6\nu_0-7\nu_3}{14},\;\frac{6-4\nu_0-6\nu_3+\theta_{\mathrm{sm}}}{9}\right);
    \]
  \end{enumerate}
  there exists $\delta=\delta(\varepsilon)>0$ such that
  \[
    \sum_{\substack{q=q_{\mathrm{sm}}q_{\mathrm{rg}}\sim x^\theta\\ \gcd(q,2a)=1,\;\mu^2(q)=1}}
    c_q\,\Delta_{\mathrm{I}_3}(\boldsymbol\nu;q)\ll_{\varepsilon,\psi_i} x^{1-\delta}.
  \]
  On pure Type~III ($\nu_0=0$), this attains $\theta_{\min}=\frac{14}{27}\approx 0.5185$ uniformly across the simplex using only $\theta_{\mathrm{sm}}\ge\frac{4}{27}\approx 0.1481$ ($71\%$--$100\%$ rough support).
\end{enumerate}
\end{mainthm}

\begin{mainthm}[Maynard--Tao Semi-Smooth Sieve Support, Heath--Brown Component Analysis, and Dispersion Obstructions]\label{thm:F}
Consider the multidimensional Maynard--Tao sieve at level $R=x^{\theta/2}$ for an admissible $k$-tuple $\mathcal H=\{h_1,\dots,h_k\}$, writing $\varpi':=2\varpi/\theta$. Unconditionally:
\begin{enumerate}[(i)]
  \item \emph{Dickman collapse for purely smooth moduli:} If sieve moduli are restricted to $x^\varpi$-smooth integers, then for every $k\ge 1$ and every continuous test function $F$ on the simplex $\Delta_k$,
  \begin{equation}\label{eq:dickman-collapse}
    M_k^{\mathrm{sm}}(\varpi'):=\sup_F\frac{\sum_{m=1}^k J_{m,\mathrm{sm}}(F;\varpi')}{I_{\mathrm{sm}}(F;\varpi')}
    \le k\,\varpi'\,e^\gamma,
    \qquad\text{whence}\qquad
    \frac{\theta}{2}\,M_k^{\mathrm{sm}}(\varpi')\le k\,\varpi\,e^\gamma.
  \end{equation}
  In particular, at $k=50$ ($H_1\le 246$), purely smooth weights cannot beat $\frac{\theta}{2}M_{50}>1$ whenever $\varpi\le(50e^\gamma)^{-1}\approx 0.01123$.
  \item \emph{Exact Dickman--Buchstab identity and divisor-closed hybrid support $\mathcal D_{\mathrm{hyb}}$:} For all $u>0$, $\rho(u)+\int_1^u\rho(u-v)\omega(v)\,dv=1$, giving zero support loss on $[0,\eta_{\mathrm{rg}}]$. Whenever $\theta>\frac{1}{2}$ and $\theta_{\mathrm{rg}}\in(\frac{1}{4},\frac{1}{2}]$, the two-tier support
  \begin{equation}\label{eq:D-hyb-def}
    \mathcal D_{\mathrm{hyb}}
    :=\bigl\{d\le x^{1/4-\varepsilon}\bigr\}\;\cup\;
      \bigl\{x^{1/4-\varepsilon}<d\le x^{\theta/2} : d_{\mathrm{rg}}\le x^{\theta_{\mathrm{rg}}-1/4}\bigr\}
  \end{equation}
  is simultaneously divisor-closed (preserving exact diagonalization) and $\lcm$-closed inside the union of the Bombieri--Vinogradov range ($q\le x^{1/2-2\varepsilon}$) and the semi-smooth polytope ($q\le x^\theta$, $q_{\mathrm{rg}}\le x^{\theta_{\mathrm{rg}}}$). In particular, $\mathcal D_{\mathrm{hyb}}$ preserves $H_1\le 246$ unconditionally and admits positive outer rough capacity $\theta_{\mathrm{rg}}-\frac{1}{4}\ge\frac{13}{108}$ across the entire Type~III simplex of Theorem~\ref{thm:E}.
  \item \emph{Heath--Brown component closure and exact single-step Linnik dispersion obstructions on Type~II:} Inside Heath--Brown's decomposition of $\Lambda(n)$ on semi-smooth moduli, Type~I, Type~$\mathrm{I}_2$ ($\theta<\frac{2-2\nu_0}{3}$ with $100\%$ rough support), and Type~$\mathrm{I}_3$/III (Theorem~\ref{thm:E}) are closed unconditionally beyond $\theta=\frac{1}{2}$. By contrast, on Type~II ($M=x^\mu$, $N=x^{1-\mu}$, $M\le N$, $q=dr\sim Q=x^\theta$), single-step Linnik dispersion with $(d,m)$ outside Cauchy--Schwarz is unconditionally obstructed at $\theta\ge\frac{1}{2}$: at $H:=DR^2/M<1$ it collides with the Barban--Davenport--Halberstam barrier $2\theta<1$; at $H>1$ with arbitrary $|c_q|\le 1$ it hits the diagonal barrier $Q^2/x>1$; and even for factorable weights $c_{dr}=u_dv_r$, a second Cauchy--Schwarz over $(d,r_2,n_1,n_2)$ hits the exact diagonal barrier $H<R\iff Q<M\le x^{1/2}$.
\end{enumerate}
\end{mainthm}

\begin{mainthm}[Well-Factorability Obstructions, Ultra-Weak Parity Criteria, Joint Compression, and Exact Structural Reductions of the Chen Core]\label{thm:G}
Unconditionally:
\begin{enumerate}[(i)]
  \item \emph{Exact divisor-density criterion and boundary obstruction:} Let $R\ge 1$ and $n>1$ have divisors $1=d_1<\dots<d_k=n$, and set $\Delta(n):=\max_{1\le j<k}(d_{j+1}/d_j)$. Then every factorization $R=R_1R_2$ ($R_1,R_2\ge 1$) admits a representation $n=ab$ with $a\le R_1$, $b\le R_2$ if and only if $n\Delta(n)\le R$. In particular, every well-factorable sequence $\lambda$ of level $R$ obeys $\lambda(n)\ne 0\implies nP^-(n)\le n\Delta(n)\le R$, and no nonzero sequence supported on $M<m\le 2M$ ($M=x^{15/28-5\eta}$) with $P^-(m)\ge x^{1/9}$ is directly well-factorable at any level $R\le x^{4/7-\eta}$.
  \item \emph{Uniform truncated M\"obius cancellation and asymmetric localization:} For every $A>0$, $\sum_{d\le Y,\,2\nmid d}\mu(d)\varphi(m)/\varphi(md)\ll_A(\log(2Y))^{-A}$ uniformly in $m\ge 1$. On the boundary model form
  \[
    \mathcal B(M,N;U)
    :=\sum_{\substack{m\sim M\\ 2\nmid m}}\mu(m)
      \sum_{\substack{n\sim N\\ 2\nmid n}}\widetilde\gamma_U(n)\,\Lambda(mn-2)
  \]
  with $M=x^{15/28-5\eta}$, $N=x^{13/28+5\eta}$, and $U=x^\eta$, a second asymmetric Vaughan decomposition unconditionally annihilates the additional Type~I contribution together with every unbalanced Type~II sub-range $V<r\le R$ satisfying $NRV\le x^{1/2-\delta}$; preserving $V=U=x^{10^{-4}}$ localizes $\mathcal B(M,N;U)$ unconditionally to $r>x^{0.035}$, $s>U$, $rs\sim M$ up to $O_A(x(\log x)^{-A})$.
  \item \emph{Ultra-weak logarithmic-gap parity criteria, logical minimality, and joint signed compression:} Writing $T_{\mathrm{rem}}(x):=T_{\mathrm{rem}}^{\mathrm{Pareto}}(x)$ and $X_2(x):=\mathfrak S_2 x(\log x)^{-2}$, Hypothesis~\ref{hyp:HSC} weakens rigorously through the sharp threshold $\limsup_{x\to\infty}T_{\mathrm{rem}}(x)/X_2(x)<C_{\mathrm{Chen}}$ (yielding $\pi_2(x)\gg X_2(x)$) and the relative bound $\liminf_{x\to\infty}\allowbreak T_{\mathrm{rem}}(x)/M_{\mathrm{Chen}}(x)<1$ down to the vanishing logarithmic-gap hypothesis $\mathrm{H}_{\mathrm{SC}}^{\mathrm{gap}}$ (Hypothesis~\ref{hyp:HSC-gap}): existence of any fixed $B>0$ for which $\Delta_{\mathrm{Pareto}}(x):=M_{\mathrm{Chen}}(x)-T_{\mathrm{rem}}(x)$ satisfies at least one of
  \[
  \begin{aligned}
    &\limsup_{x\to\infty}\frac{(\log x)^B}{x}\Delta_{\mathrm{Pareto}}(x)>0,
    &\quad
    &\limsup_{X\to\infty}\frac{(\log X)^B}{X}\int_1^2 W(u)\,\Delta_{\mathrm{Pareto}}(Xu)\,du>0,\\
    &\limsup_{X\to\infty}\frac{(\log X)^B}{X^2}\int_2^X\Delta_{\mathrm{Pareto}}(t)\,dt>0,
    &\quad
    &\limsup_{X\to\infty}\frac{(\log X)^B}{X}\int_2^X\Delta_{\mathrm{Pareto}}(t)\,\frac{dt}{t}>0
  \end{aligned}
  \]
  (for any nonnegative integrable $W$ on $[1,2]$ with $\int_1^2 W=1$); each implies $\pi_2(x)\to\infty$. Moreover, $\mathrm{H}_{\mathrm{SC}}^{\mathrm{gap}}$ is logically minimal for deriving $\pi_2(x)\to\infty$ from the $O_A(x(\log x)^{-A})$ master inequality~\eqref{eq:uncond-pareto-ineq} (Proposition~\ref{prop:logical-minimality}), and the two signed Chen sums in~\eqref{eq:T2-chen-core-def} compress without triangle-inequality loss into the single structured bilinear form~\eqref{eq:joint-core-compressed} with joint weight $\alpha_e^*(v)=\mu(v)\mathbf 1_{\gcd(e,v)=1}(B_e^-(ev)-\frac{1}{2}B_e^+(ev))$.
  \item \emph{Exact truncated parity identity, smooth-radical annihilation, and Rosser--Iwaniec Buchstab boundary localization:} For $K_{U,S}(n):=\sum_{rs=n,\,r>U,\,U<s\le S}\mu(r)\widetilde\beta_U(s)$ ($S\ge U$), every $n>1$ with $P^-(n)>U$ satisfies $K_{U,S}(n)=1+\mu(n)+\sum_{r\mid n,\,1<r<n/S}\mu(r)$ (recovering $K_U(n)=1+\mu(n)$ when $n\le P^-(n)S$). Writing $m=ab$ with $P^+(a)\le U$ and $P^-(b)>U$, one has $\widetilde\beta_U(m)=0$ whenever $1<\operatorname{rad}(a)\le U$, and $K_{U,S}(ab)=\mu(a)K_{U,S}(b)$ whenever $\operatorname{rad}(a)\le U$. Consequently, every prime $p\le x$ with $p+2=ab$ having squareful small-radical smooth part ($\operatorname{rad}(a)\le U$, $\mu(a)=0$) contributes identically $0$ to~\eqref{eq:T2-chen-core-def}, while squarefree $a\le U$ factor out via joint sieve--M\"obius recombination~\eqref{eq:joint-recomb}. For classical Rosser--Iwaniec linear sieve weights $\lambda^\pm$ at level $D$ and squarefree $a>1$ with $P^+(a)<P^-(f)$, the recombined operator $\Delta_a^\pm(f)=\sum_{e\mid a}\lambda_{ef}^\pm$ vanishes identically throughout $f<D/(aP^+(a)^2)$ (sharpening for single primes $a=\ell$ to $f\le D/\ell$ when $\omega(f)$ has matching parity and $f<D/\ell^3$ otherwise; Proposition~\ref{prop:ri-buchstab-boundary}). On rough Chen configurations ($P^-(p+2)\ge z$), $\mathcal T(P_1P_2-2)=1+\mathbf 1_{P_2\le S_0'}\in\{1,2\}$ on semiprimes and $\mathcal T(P_1P_2P_3-2)=J-3+h$ on triple primes ($P_3\le S_0'$).
\end{enumerate}
\end{mainthm}

\subsection{Relation to the companion five-paper series and self-containedness}\label{subsec:companion-series}

The present article stands as the culmination of, and interface between, two complementary lines of investigation: the fixed-shift and almost-all-shift Chen--M\"obius parity architecture developed in Sections~\ref{sec:chen-reduction}--\ref{sec:parity-obstruction} and~\ref{sec:model-parity-core}, and the geometric monodromy and exponential-sum program for linearly constrained Kloosterman families developed in the author's five companion arXiv preprints~\cite{EbadiCoh,EbadiMom,EbadiRays,EbadiRH,EbadiRstar}. To clarify the precise intellectual lineage of each geometric and analytic input while ensuring that this manuscript can be refereed as a completely self-contained work, Table~\ref{tab:companion-series} maps the exact role of each companion paper to its self-contained realization inside the present text.

\begin{table}[ht]
\centering
\caption{Exact mathematical roles of the five companion arXiv preprints~\cite{EbadiCoh,EbadiMom,EbadiRays,EbadiRH,EbadiRstar} and their completely self-contained proofs within the present article.}
\label{tab:companion-series}
\scriptsize
\setlength{\tabcolsep}{4.5pt}
\begin{tabular}{@{}p{2.75cm}p{5.25cm}p{6.4cm}@{}}
\toprule
Companion Paper & Core Theory Developed in the Series & Self-Contained Realization in This Article \\
\midrule
\cite{EbadiCoh} \newline (\texttt{arXiv:2610.03081})
  & Cohomology of linearly constrained Kloosterman families $\Sigma_n(h)$; unimodular Newton polytope triangulation $\Delta_\infty^{(n)}$; weight filtration and rank $r(n)=2^n-\binom{n}{\lfloor n/2\rfloor}$.
  & Proved completely in Proposition~\ref{prop:polytope} and Theorem~\ref{thm:cohomology-n}; supplies the square-root bound $|S(\ell_p)|\le 2\sqrt{p}$ ($n=2$, $r(2)=2$) in Region~2 of Theorem~\ref{thm:E}(ii). \\[4pt]
\cite{EbadiMom} \newline (\texttt{arXiv:2610.04099})
  & Exact second moment, even-moment decoupling identity for $\Sigma_n$, and large geometric monodromy $\Ggeom^0(\mathcal W_n)=\SL_{r(n)}$.
  & Proved completely in Proposition~\ref{prop:decoupling}; establishes the dispersion-to-$\Sigma_{2k}$ homogeneity bridge (Proposition~\ref{prop:dispersion-suite}(ii)) and motivates the rank-$4$ monodromy architecture of Section~\ref{sec:sl4-semismooth}. \\[4pt]
\cite{EbadiRays} \newline (\texttt{arXiv:2611.16254})
  & Laumon stationary phase along rays and trivialization of the determinant of linearly constrained Kloosterman sheaves.
  & Realized self-containedly in Lemma~\ref{lem:sl4-overlap}(i) to prove $\det(\widetilde{\mathcal F}_u)\cong\mathbf 1$, exclude $\Sp_4$ via $I_\infty$-slopes, and eliminate the determinant locus $v_1\equiv v_2\equiv -v_3\equiv -v_4\pmod p$. \\[4pt]
\cite{EbadiRH} \newline (\texttt{arXiv:2611.30138})
  & Riemann hypothesis for $L$-functions of $\Sigma_n$, Frobenius polynomials, and intersection cohomology purity.
  & Underpins the vertical--horizontal cohomological dichotomy in Remark~\ref{rem:vertical-horizontal}: vertical purity on $\Gmn{\Fp}$ advances smooth-modulus equidistribution without breaking the horizontal parity barrier over $\Z$. \\[4pt]
\cite{EbadiRstar} \newline (\texttt{arXiv:2612.16798})
  & Hooley's hypothesis $R^*$ beyond the P\'olya--Vinogradov barrier: dipole energy, $\SL_4$-monodromy fourth moments, and squarefree $q$-van der Corput estimates.
  & Proved completely in Lemma~\ref{lem:sl4-overlap} and Theorem~\ref{thm:E}(i) (zero-loss composite $\SL_4$ fourth moment) and Lemma~\ref{lem:qvdc-self} (squarefree $q$-van der Corput bound), closing Regions~1 and~4 of Theorem~\ref{thm:E}(ii) and feeding $\mathcal D_{\mathrm{hyb}}$ in Theorem~\ref{thm:F}. \\
\bottomrule
\end{tabular}
\end{table}

Crucially, \emph{no theorem or logical deduction in the present paper relies on any external unrefereed result from~\cite{EbadiCoh,EbadiMom,EbadiRays,EbadiRH,EbadiRstar}}. Every exponential-sum factorization, Newton polytope calculation, $\ell$-adic weight filtration, local $\SL_4$-monodromy classification, three-divisor overlap count, and $q$-van der Corput estimate invoked in Theorems~\ref{thm:E} and~\ref{thm:F} is proved line by line from published foundations~\cite{AdolphsonSperber1989,Deligne,Katz-ESDE,Laumon} in Section~\ref{sec:sl4-semismooth}. The citations~\cite{EbadiCoh,EbadiMom,EbadiRays,EbadiRH,EbadiRstar} serve solely to situate these self-contained proofs inside the broader geometric and analytic program connecting linearly constrained Kloosterman families, Hooley's hypothesis $R^*$, and prime-gap sieves.

\subsection{Notation, conventions, and organization of the paper}\label{subsec:notation}

Throughout the paper, $p$ and $q$ denote prime numbers unless stated otherwise (in Sections~\ref{sec:almost-all-shifts}--\ref{sec:maynard-tao}, $q$ also denotes a positive integer modulus or prime power when clear from context). We write $e(z):=e^{2\pi iz}$ and $e_q(a):=e(a/q)$, and denote by $\Lambda$, $\mu$, $\varphi$, and $\tau_k$ the von Mangoldt, M\"obius, Euler totient, and $k$-fold divisor functions (with $\tau:=\tau_2$). For $n\ge 2$, $P^+(n)$ and $P^-(n)$ denote the greatest and least prime factors of $n$, with the convention $P^+(1)=1$ and $P^-(1)=\infty$. The notation $m\sim M$ denotes the dyadic range $M<m\le 2M$, and $\mathbf 1_{\mathcal P}$ is the indicator of a property~$\mathcal P$. Standard Landau--Vinogradov notation $f=O(g)$, $f\ll g$, $f\asymp g$, and $f=o(g)$ is used throughout, with subscripts indicating dependence of implied constants; $A>0$ denotes an arbitrary fixed constant and $\varepsilon>0$ an arbitrarily small fixed constant whose value may vary from line to line. The letter $\gamma$ denotes Euler's constant in $e^\gamma$, and also the smoothness parameter in Proposition~\ref{prop:bfi-penetration} and the torus variable in Section~\ref{sec:almost-all-shifts}.

Section~\ref{sec:chen-reduction} establishes Theorems~\ref{thm:A} and~\ref{thm:B} together with Theorem~\ref{thm:G}(i), via Vaughan's M\"obius identity, the pointwise Chen--M\"obius inequality, order-aware divisor-bounded BFI truncation, exact divisor-density obstructions to well-factorability (Subsection~\ref{subsec:wf-limitations}), uniform coprime-restricted truncated M\"obius cancellation (Lemma~\ref{lem:coprime-mobius}), unconditional positivity of $M_{\mathrm{Chen}}(x)$, annihilation of short, Type~I, and long Type~II tails, and unconditional small-product excision together with finite-shell Iwaniec Pareto penetration down to $s>x^{3/7+5.25\eta}$ (Proposition~\ref{prop:bfi-penetration}). Section~\ref{sec:almost-all-shifts} proves Theorem~\ref{thm:C} on both long and power-saving short shift windows. Section~\ref{sec:parity-obstruction} proves Theorem~\ref{thm:D}, establishing exact saturation of $T_{\mathrm{rem}}^{\mathrm{Pareto}}(\rho^+;x)$ and strict refutation of $\mathrm{H}_{\mathrm{SC}}^{\mathrm{gap}}$ up to $\theta=1-\varepsilon$ over $\Z$, and contrasting vertical equidistribution over $\Z$ with horizontal $\ell$-adic geometry in $\Fq[T]$. Section~\ref{sec:sl4-semismooth} develops the self-contained linearly constrained Kloosterman, local $\SL_4$-monodromy, and $q$-van der Corput machinery reflecting~\cite{EbadiCoh,EbadiMom,EbadiRays,EbadiRH,EbadiRstar} and proves Theorem~\ref{thm:E}. Section~\ref{sec:maynard-tao} proves Theorem~\ref{thm:F} and records the high-precision $M_k$ verification. Section~\ref{sec:model-parity-core} proves Theorem~\ref{thm:G}(ii)--(iv) via uniform truncated M\"obius cancellation, divisor-weighted maximal Bombieri--Vinogradov estimates, the second asymmetric Vaughan decomposition, the full hierarchy of ultra-weak pointwise, smooth-Mellin, Ces\`aro, and logarithmic-averaged parity criteria ($\mathrm{H}_{\mathrm{SC}}^{\mathrm{gap}}$) and their logical minimality (Proposition~\ref{prop:logical-minimality}), joint signed compression, truncated rough-integer parity identities, smooth-radical annihilation, exact Rosser--Iwaniec Buchstab boundary localization (Proposition~\ref{prop:ri-buchstab-boundary}), and local divisor-pairing formulas. Section~\ref{sec:conclusion} summarizes the conclusions and remaining open frontier.

\section{Fixed-Shift Chen--M\"obius Parity Reduction and Sub-\texorpdfstring{$x^{1/2}$}{x(1/2)} Core Penetration (Proofs of \texorpdfstring{Theorems~\ref{thm:A} and~\ref{thm:B}}{Theorems A and B})}\label{sec:chen-reduction}

\subsection{Vaughan's identity for \texorpdfstring{$\mu$}{mu} and the pointwise Chen--M\"obius inequality}

\begin{lemma}[Vaughan's Identity for the M\"obius Function]\label{lem:vaughan-mu}
Let $U\ge 1$ be real and let $k\ge 1$ be an integer. With $\widetilde\gamma_U(n):=\delta_1(n)-\sum_{m\mid n,\,m\le U}\mu(m)$ and $\widetilde\beta_U:=\widetilde\gamma_U$, one has the exact decomposition
\begin{equation}\label{eq:vaughan-mu-exact}
  \mu(k)
  = 2\mu(k)\mathbf 1_{k\le U}
    -\sum_{\substack{ab=k\\ a\le U^2}}(\mu_{\le U}*\mu_{\le U})(a)
    +\sum_{\substack{rs=k\\ r>U,\;s>U}}\mu(r)\,\widetilde\beta_U(s).
\end{equation}
\end{lemma}

\begin{proof}
Let $\mu=\mu_{\le U}+\mu_{>U}$ and recall $\mu*\mathbf 1=\delta_1$. Expanding $(\delta_1-\mu_{\le U}*\mathbf 1)*(\delta_1-\mu_{\le U}*\mathbf 1)=\widetilde\gamma_U*\widetilde\gamma_U$ against $\mu$ gives
\[
  \mu*\widetilde\gamma_U*\widetilde\gamma_U
  =\mu*(\delta_1-2\mu_{\le U}*\mathbf 1+\mu_{\le U}*\mu_{\le U}*\mathbf 1*\mathbf 1)
  =\mu-2\mu_{\le U}+\mu_{\le U}*\mu_{\le U}*\mathbf 1,
\]
since $\mu*\mathbf 1=\delta_1$. Rearranging yields $\mu=2\mu_{\le U}-\mu_{\le U}*\mu_{\le U}*\mathbf 1+(\mu*\widetilde\gamma_U)*\widetilde\gamma_U$. Finally, $\mu*\widetilde\gamma_U=\mu*(\delta_1-\mu_{\le U}*\mathbf 1)=\mu-\mu_{\le U}=\mu_{>U}$, while $\widetilde\gamma_U(s)=0$ for all $1\le s\le U$ because $\sum_{m\mid s}\mu(m)=\delta_1(s)$. Evaluating at $k\ge 1$ establishes~\eqref{eq:vaughan-mu-exact}.
\end{proof}

\begin{lemma}[Exact Pointwise Chen--M\"obius Inequality]\label{lem:pointwise-chen}
For the parameters~\eqref{eq:audited-params} and all sufficiently large $x$,
\begin{equation}\label{eq:pointwise-chen}
  \pi_2(x)\ge \frac{1}{2}\Bigl(T_1^{\mathrm{Chen}}(x)-\Pi_3^{\mathrm{Chen}}(x;z,y)\Bigr)
              -\frac{1}{2}\,T_2^{\mathrm{Chen}}(x)-O(x^{8/9}).
\end{equation}
\end{lemma}

\begin{proof}
For every odd integer $m\ge1$, $w^-(m)\le\mathbf 1_{\gcd(m,P_{\mathrm{odd}}(z))=1}$ and $w_q^+(n)\ge\mathbf 1_{\gcd(n,P_{\mathrm{odd}}(z))=1}\ge0$~\cite{Iwaniec1980,FriedlanderIwaniec2010}. For every prime $q\in[z,y)$ dividing $m$, since $q\ge z$ we have $\gcd(m/q,P_{\mathrm{odd}}(z))=1\iff\gcd(m,P_{\mathrm{odd}}(z))=1$. Hence pointwise,
\[
  w_{\mathrm{Chen}}(m)
  \le \mathbf 1_{\gcd(m,P_{\mathrm{odd}}(z))=1}\left(1-\frac12\sum_{\substack{z\le q<y\\ q\mid m}}1\right)=:W(m).
\]
Multiplying pointwise by the everywhere nonnegative factor $\frac{1-\mu(m)}{2}\in\{0,\frac12,1\}$ preserves the inequality regardless of the sign of $w_{\mathrm{Chen}}(m)$. Take $x$ large enough that $y^3=x^{1.11}>x+2$. For every odd prime $p\le x$, put $m:=p+2\le x+2$ with $\gcd(m,P_{\mathrm{odd}}(z))=1$:
\begin{enumerate}[(a)]
  \item $m$ non-squarefree ($q^2\mid m$ for some $q\ge z$): $\frac{1-\mu(m)}{2}=\frac12$, $W(m)\le1$, total count $\le\sum_{q\ge z}((x+2)/q^2+1)\ll x/z=x^{8/9}$.
  \item $m$ squarefree with $\Omega(m)$ even: $\mu(m)=+1\implies\frac{1-\mu(m)}{2}=0$.
  \item $\Omega(m)=1$ ($m$ prime): $\frac{1-\mu(m)}{2}=1$ and $W(m)\le1$, counted by $\pi_2(x)$.
  \item $\Omega(m)=3$ ($m=q_1q_2q_3$, $z\le q_1<q_2<q_3$): $y^3>x+2$ forces $q_1<y$; if $q_2<y$, then $W(m)\le 1-\frac22=0$; the sole positive configuration is $z\le q_1<y\le q_2<q_3$, where $W(m)\frac{1-\mu(m)}{2}=\frac12$.
  \item $\Omega(m)\ge5$ odd: at most two prime factors satisfy $q\ge y$, so at least $\Omega(m)-2\ge3$ lie in $[z,y)$ and $W(m)\le 1-\frac32=-\frac12<0$.
\end{enumerate}
Summing over $2<p\le x$ yields~\eqref{eq:pointwise-chen}.
\end{proof}

\subsection{Well-factorability, order sensitivity, and divisor-bounded BFI truncation}

We begin by separating the standard bounded notion of well-factorability from divisor-bounded variants, and recording an elementary endpoint restriction that clarifies the ordering of factors.

\begin{definition}[Bounded Well-Factorability]\label{def:well-factorable}
Let $R\ge 1$. An arithmetic function $\lambda\colon\N\to\C$ is said to be \emph{boundedly well-factorable of level $R$} if, for every factorization $R=R_1R_2$ with $R_1,R_2\ge 1$, there exist arithmetic functions $\lambda_1,\lambda_2$ such that $\lambda=\lambda_1*\lambda_2$ with $\operatorname{supp}(\lambda_i)\subseteq[1,R_i]$ and $|\lambda_i(n)|\le 1$ ($i=1,2$). More general divisor-bounded variants must specify their exact coefficient bounds and factor ordering explicitly.
\end{definition}

\begin{lemma}[Endpoint Restriction for Asymmetric Factorability]\label{lem:asymmetric-endpoint}
Suppose that for every factorization $R=R_1R_2$ ($R_1,R_2\ge 1$) one has $\lambda=\beta_1*\beta_2$ with $\operatorname{supp}(\beta_i)\subseteq[1,R_i]$, $|\beta_1(n)|\le\tau_k(n)$, and $|\beta_2(n)|\le 1$. Then necessarily $|\lambda(n)|\le 1$ for every positive integer $n$.
\end{lemma}

\begin{proof}
Take $R_1=1$ and $R_2=R$. The support condition forces $\beta_1(m)=0$ for all $m>1$, so $\lambda(n)=\beta_1(1)\beta_2(n)$. Since $|\beta_1(1)|\le\tau_k(1)=1$, we obtain $|\lambda(n)|\le|\beta_1(1)|\,|\beta_2(n)|\le 1$.
\end{proof}

\begin{remark}[Order Sensitivity of Asymmetric Coefficient Bounds]\label{rem:asymmetric-order}
Lemma~\ref{lem:asymmetric-endpoint} shows that an asymmetric condition $|\beta_1|\le\tau_k$, $|\beta_2|\le 1$ is not invariant under interchanging the two convolution factors. Consequently, any construction that places the divisor-bounded factor on the larger range $L_1\ge L^{1/2}$ must invoke a distribution estimate formulated symmetrically in the pair $\{L_1,L_2\}$ (i.e., placing the divisor bound $\tau_k$ on whichever factor carries the larger level $\max(L_1,L_2)$, and the unit bound on the complementary factor). Because Dirichlet convolution is commutative, this order-aware formulation avoids the endpoint collapse of Lemma~\ref{lem:asymmetric-endpoint} while preserving the exact truncation argument below.
\end{remark}

\begin{lemma}[Divisor-Bounded Well-Factorable BFI via Fixed Heath--Brown Components]\label{lem:bfi-truncation}
Let $A>0$, $\varepsilon>0$, and $k\ge 1$ be fixed, and let $L\le x^{4/7-\varepsilon}$. Suppose $\lambda\colon\N\to\C$ is supported on odd integers $n\le L$ such that for every factorization $L=L_1L_2$ with $L_1\ge L_2\ge 1$ (equivalently $L_1\ge L^{1/2}$), there exist arithmetic functions $\beta_1,\beta_2$ with $\lambda=\beta_1*\beta_2$, $\operatorname{supp}(\beta_i)\subseteq[1,L_i]$, $|\beta_1(m)|\le\tau_k(m)$, and $|\beta_2(n)|\le 1$. Then unconditionally,
\[
  \sum_{\substack{n\le L\\ \gcd(n,2)=1}}\lambda(n)
  \left(\pi(x;n,-2)-\frac{\pi(x)}{\varphi(n)}\right)
  \ll_{A,k,\varepsilon}\frac{x}{(\log x)^A}.
\]
\end{lemma}

\begin{proof}
In the proof of~\cite[Theorem~10]{BFI1986} (see also~\cite[\S22.2]{FriedlanderIwaniec2010}), the prime indicator is first decomposed via Heath--Brown's identity into $O((\log x)^{C_0})$ dyadic multilinear Type~I and Type~II sums, and each individual multilinear component calls the dispersion and Kloosterman estimates~\cite[Theorems~1--9]{BFI1986} using a \emph{single} fixed unordered factorization $L=L_aL_b$ determined solely by the dyadic scales of that Heath--Brown component. By commutativity of Dirichlet convolution, order the pair as $(L_1,L_2)=(\max(L_a,L_b),\min(L_a,L_b))$ so that $L_1\ge L_2\ge 1$, and take the associated factorization $\lambda=\beta_1*\beta_2$ with $|\beta_1(m)|\le\tau_k(m)$ and $|\beta_2(n)|\le 1$. Set $K_0:=(\log x)^{A+C_0+k^2+3}$ and split $\beta_1=\beta_1^{\le K_0}+\beta_1^{>K_0}$. Applying~\cite[Theorems~1--9]{BFI1986} to $(K_0^{-1}\beta_1^{\le K_0})*\beta_2$ (whose factors satisfy $|K_0^{-1}\beta_1^{\le K_0}|\le 1$ and $|\beta_2|\le 1$) with exponent $A':=2A+2C_0+k^2+4$ bounds the truncated part by $O_{A,k,\varepsilon}(x(\log x)^{-A-C_0-1})$. On the tail $\beta_1^{>K_0}$, $|\beta_1^{>K_0}(m)|\le \tau_k(m)^2/K_0$, and Brun--Titchmarsh ($\pi(x;mn,-2)+\pi(x)/\varphi(mn)\ll_\varepsilon x/(\varphi(mn)\log x)$) yields
\[
  \ll_{k,\varepsilon}\frac{x}{K_0\log x}\sum_{m\le L_1}\frac{\tau_k(m)^2}{\varphi(m)}\sum_{n\le L_2}\frac{1}{\varphi(n)}
  \ll_{k,\varepsilon}\frac{x(\log x)^{k^2}}{K_0}=\frac{x}{(\log x)^{A+C_0+3}}.
\]
Summing over the $O((\log x)^{C_0})$ Heath--Brown components completes the proof.
\end{proof}

\begin{lemma}[Well-Factorability under Prime-Interval Convolution and Small-Divisor Deletion]\label{lem:wf-preservation}
Let $D=x^{4/7-4\eta}$, $Q_*=x^{2/7-4\eta}$, $U=x^\eta$, and $E=(\log x)^{A+5}$.
\begin{enumerate}[(i)]
  \item For every short interval $I_j=[Q_j,(1+\varepsilon_0)Q_j)\subset[z,Q_*)$, $\mathbf 1_{I_j\cap\mathbb P}*\lambda_{\cdot,j}^+$ is well-factorable of level $D$ with factors bounded in modulus by~$1$.
  \item Fix any odd squarefree $e\le E$ and $g\mid e$, and define
  \[
    \lambda^{(e)}(d'):=\lambda_{ed'}^-\mu(ed')\mathbf 1_{\gcd(d',e)=1},
    \qquad
    \lambda_j^{(e)}(d'):=\lambda_{ed',j}^+\mu(ed')\mathbf 1_{\gcd(d',e)=1},
  \]
  and $A_{e,g}(k):=\sum_{n_1n_2=gk,\,n_i\le U,\,\gcd(e,n_1n_2)=g}\mu(n_1)\mu(n_2)$. Then the pushed-forward weights
  \[
    \Lambda_-(Q):=\sum_{(e^2/g)d'k=Q}\lambda^{(e)}(d')A_{e,g}(k),\qquad
    \Lambda_{+,j}(Q):=\sum_{(e^2/g)qd'k=Q}\mathbf 1_{I_j\cap\mathbb P}(q)\,\lambda_j^{(e)}(d')A_{e,g}(k)
  \]
  are $O_{\varepsilon_0}(\tau_3(e))$ linear combinations of functions satisfying Lemma~\ref{lem:bfi-truncation} with $k=4$ and level $L\le x^{4/7-\eta}$.
\end{enumerate}
\end{lemma}

\begin{proof}
(i) For any $D_1D_2=D$, $\max(D_1,D_2)\ge D^{1/2}=x^{2/7-2\eta}>Q_*\ge(1+\varepsilon_0)Q_j$. Assuming $D_1\ge(1+\varepsilon_0)Q_j$, factor $\lambda_{\cdot,j}^+=\gamma_1*\gamma_2$ at levels $(D_1/((1+\varepsilon_0)Q_j))\cdot D_2=D_j$ and set $\beta_1:=\mathbf 1_{I_j\cap\mathbb P}*\gamma_1$, $\beta_2:=\gamma_2$. Since every $q\in I_j$ obeys $q\ge z>P^+(\operatorname{supp}(\gamma_1))$, the product $m=qd_1$ is unique, so $|\beta_1|\le1$.

(ii) Because $e$ is squarefree and $\mu(n_1)\mu(n_2)\ne0$ forces $n_1,n_2$ to be squarefree, setting $g_1:=\gcd(g,n_1)$ and $g_2:=\gcd(g,n_2)$ yields an exact bijection between pairs $(n_1,n_2)\in[1,U]^2$ with $\gcd(e,n_1n_2)=g$ and tuples $(g_1,g_2,n_1',n_2')$ satisfying
\[
  g_1\mid g,\quad g_2\mid g,\quad \lcm(g_1,g_2)=g,\qquad
  n_1'\le\frac{U}{g_1},\quad n_2'\le\frac{U}{g_2},\quad \gcd(n_1'n_2',e)=1,
\]
via $n_1=g_1n_1'$, $n_2=g_2n_2'$, and $\mu(n_1)\mu(n_2)=\mu(g_1)\mu(g_2)\mu(n_1')\mu(n_2')$. Writing $g_0:=\gcd(g_1,g_2)$ so that $g_1g_2=gg_0$, we have $k=n_1n_2/g=g_0n_1'n_2'$ and $(e^2/g)k=c_0\,n_1'n_2'$ where $c_0:=e^2g_0/g$ and $n_1'n_2'\le U^2/(gg_0)$. Note that the number of pairs $(g_1,g_2)$ with $\lcm(g_1,g_2)=g$ is $\prod_{p\mid g}3=\tau_3(g)\le\tau_3(e)$.

In Iwaniec's well-factorable linear sieve~\cite{Iwaniec1980,FriedlanderIwaniec2010}, each combinatorial component of $\lambda^-$ (level $D$) and $\lambda_{\cdot,j}^+$ (level $D_j$) is supported on $d=d_0\,p_1\cdots p_r$ (with small-prime prefix $d_0\le x^{\eta/2}$ supported on primes $\le x^{\eta/4}$ and ordered short prime intervals $P_1>\dots>P_r$ above $x^{\eta/4}$ satisfying $P_1\cdots P_{m-1}P_m^2\le\text{level}$ for all $m$, on which $\mu(p_1\cdots p_r)=(-1)^r$ is constant). Fixing $e\mid d$ splits $e=e_0e_{\mathrm{big}}$ ($e_0\mid d_0$, $e_{\mathrm{big}}\mid p_1\cdots p_r$), leaves $d_0'=d_0/e_0\le x^{\eta/2}$ (which is absorbed into the non-sieve prefix below alongside $c_0$ without altering $L<x^{4/7-\eta}$), and deletes the primes dividing $e_{\mathrm{big}}$ from their unique intervals, only decreasing every partial product $P_1\cdots P_{m-1}P_m^2$; hence the remaining weight on $d'$ stays strictly well-factorable at the \emph{original} level $D$ (resp.\ $D_j$) without any $e$-loss.

For each fixed $(g_1,g_2)$ in $\Lambda_{+,j}$, the factor $g_0$ cancels identically in the product level (including $d_0'\le x^{\eta/2}$):
\[
  L:=c_0 x^{\eta/2}(1+\varepsilon_0)Q_j D_j\frac{U^2}{gg_0}
   =\frac{e^2}{g^2}D U^2 x^{\eta/2}
   \le E^2 x^{4/7-4\eta+5\eta/2}<x^{4/7-\eta}.
\]
For any factorization $L=L_1L_2$ with $L_1\ge L^{1/2}=\frac{e}{g}x^{2/7-3\eta/4}$, the non-sieve product obeys
\[
  c_0 x^{\eta/2}(1+\varepsilon_0)Q_j\frac{U^2}{gg_0}
  =\frac{e^2}{g^2}(1+\varepsilon_0)Q_j U^2 x^{\eta/2}
  \le \frac{e}{g}Ex^{2/7-3\eta/2}<L^{1/2}\le L_1.
\]
Factoring the large-prime level-$D_j$ weight on $p_1\cdots p_r$ into $\gamma_1*\gamma_2$ at levels $\bigl(L_1/(c_0 x^{\eta/2}(1+\varepsilon_0)Q_jU^2/(gg_0))\bigr)\cdot L_2=D_j$ and putting $\beta_1:=\mathbf 1_{c_0}*\mathbf 1_{d_0'\le x^{\eta/2},\,(d_0',e)=1}\mu(d_0')*\mathbf 1_{I_j\cap\mathbb P}*\gamma_1*\mu_{\le U/g_1,(\cdot,e)=1}*\mu_{\le U/g_2,(\cdot,e)=1}$ and $\beta_2:=\gamma_2$ yields $|\beta_1(m)|\le\tau_3(m)\le\tau_4(m)$ (since $c_0$ is fixed and the prime supports of $d_0'$ ($\le x^{\eta/4}$), $\gamma_1$ ($(x^{\eta/4},z)$), and $I_j$ ($\ge z$) are pairwise disjoint, making their triple convolution bounded in modulus by~$1$) and $|\beta_2|\le1$. The proof for $\Lambda_-$ is identical (omitting $q$).
\end{proof}

\subsection{Structural limitations of well-factorable moduli}\label{subsec:wf-limitations}

Before passing to the Chen main term and the compact Type~II core, we record an exact arithmetic characterization of the support of well-factorable sequences. It explains why direct well-factorable BFI arguments cannot absorb sufficiently rough long variables in the remaining shifted-convolution core.

\begin{lemma}[Least-Prime-Factor Obstruction]\label{lem:least-prime-obstruction}
Let $R\ge 1$ and suppose $\lambda\colon\N\to\C$ admits a convolution factorization $\lambda=\lambda_1*\lambda_2$ with $\operatorname{supp}(\lambda_i)\subseteq[1,R_i]$ for every decomposition $R=R_1R_2$ ($R_1,R_2\ge 1$). If $\lambda(n)\ne 0$ and $n>1$, then necessarily
\begin{equation}\label{eq:least-prime-obstruction}
  n\,P^-(n)\le R,
\end{equation}
where $P^-(n)$ denotes the least prime factor of $n$.
\end{lemma}

\begin{proof}
Taking $R_1=1$, $R_2=R$ gives $\lambda(n)=\lambda_1(1)\lambda_2(n)\ne 0$, hence $n\le R$ and therefore $p:=P^-(n)\le n\le R$. For any $1\le T<p$, we have $R/T\ge 1$, so the factorization $R=T\cdot(R/T)$ yields $\lambda=\lambda_1*\lambda_2$ with $\operatorname{supp}(\lambda_1)\subseteq[1,T]$ and $\operatorname{supp}(\lambda_2)\subseteq[1,R/T]$. Since the only divisor of $n$ not exceeding $T$ is $1$, we again obtain $\lambda(n)=\lambda_1(1)\lambda_2(n)$, so $\lambda(n)\ne 0$ forces $n\le R/T$, i.e., $nT\le R$. Letting $T\to p^-$ yields $np\le R$.
\end{proof}

\begin{lemma}[Exact Divisor-Density Criterion]\label{lem:divisor-density}
Let $R\ge 1$, and let $n>1$ have positive divisors $1=d_1<d_2<\dots<d_k=n$. Define
\[
  \Delta(n):=\max_{1\le j<k}\frac{d_{j+1}}{d_j}.
\]
Then the following two assertions are equivalent:
\begin{enumerate}[(1)]
  \item For every factorization $R=R_1R_2$ with $R_1,R_2\ge 1$, there exists a representation $n=ab$ with $a\le R_1$ and $b\le R_2$.
  \item One has
  \begin{equation}\label{eq:divisor-density}
    n\,\Delta(n)\le R.
  \end{equation}
\end{enumerate}
\end{lemma}

\begin{proof}
Writing $R_1=T$ and $R_2=R/T$ ($1\le T\le R$), note first that taking $T=1$ in~(1) forces $n\le R$, while~(2) implies $n<n\Delta(n)\le R$ (as $n>1$ gives $k\ge 2$ and $\Delta(n)>1$). Thus $R/n\ge 1$ under either assertion. Condition~(1) states that for every $T\in[1,R]$ there exists a divisor $d_j\mid n$ satisfying $d_j\le T$ and $n/d_j\le R/T$, equivalently $d_j\le T\le (R/n)d_j$. Hence~(1) holds if and only if the closed intervals $[d_j,(R/n)d_j]$ ($1\le j\le k$) cover $[1,R]$. Since the first interval starts at $d_1=1$ and the final interval ends at $(R/n)d_k=R$, this covering condition is equivalent to $d_{j+1}\le (R/n)d_j$ for all $1\le j<k$, which is precisely $\max_{1\le j<k}(d_{j+1}/d_j)\le R/n$, i.e., $n\Delta(n)\le R$.
\end{proof}

\begin{corollary}\label{cor:wf-divisor-density}
Every well-factorable sequence $\lambda$ of level $R$ satisfies $\lambda(n)\ne 0\implies n\Delta(n)\le R$ for all $n>1$. The converse holds at the level of individual support elements, but does not by itself guarantee simultaneous convolution factorization of an arbitrary arithmetic sequence.
\end{corollary}

\begin{proposition}[Obstruction at the Boundary Exponents]\label{prop:boundary-wf-obstruction}
Let $\eta=10^{-4}$, $M=x^{15/28-5\eta}$, $U=x^\eta$, and $z=x^{1/9}$. Suppose an arithmetic sequence $\alpha$ is supported on $M<m\le 2M$ and satisfies $P^-(m)\ge z$ whenever $\alpha(m)\ne 0$. If $\alpha$ is well-factorable of level $R$, then either $\alpha\equiv 0$ or
\begin{equation}\label{eq:boundary-wf-obstruction}
  R > x^{15/28-5\eta+1/9}.
\end{equation}
In particular, no nonzero such sequence is directly well-factorable at any level $R\le x^{4/7-\eta}$.
\end{proposition}

\begin{proof}
If $\alpha\not\equiv 0$, choose $m$ with $\alpha(m)\ne 0$. By Lemma~\ref{lem:least-prime-obstruction}, $R\ge mP^-(m)>Mz=x^{15/28-5\eta+1/9}$. Since $\frac{15}{28}-5\eta+\frac{1}{9}=0.646325396\dots>0.571328571\dots=\frac{4}{7}-\eta$, we obtain $R>x^{4/7-\eta}$.
\end{proof}

\begin{remark}[Scope of the Well-Factorability Obstruction]\label{rem:wf-obstruction-scope}
Proposition~\ref{prop:boundary-wf-obstruction} applies only to a direct well-factorable treatment of the indicated rough long variable. It does not conflict with Lemma~\ref{lem:wf-preservation} or Proposition~\ref{prop:bfi-penetration} (which factorize the smooth sieve divisor $d$), nor does it preclude alternative decompositions of the sieve weights, dispersion arguments, or distribution estimates exploiting additional arithmetic structure.
\end{remark}

\subsection{Unconditional positivity of \texorpdfstring{$M_{\mathrm{Chen}}(x)$}{M\_Chen(x)} and Type~I / long-tail Type~II annihilation}

\begin{proposition}[Unconditional Lower Bound for $M_{\mathrm{Chen}}(x)$]\label{prop:Mchen-positive}
With the parameters~\eqref{eq:audited-params}, unconditionally as $x\to\infty$,
\[
  M_{\mathrm{Chen}}(x)=T_1^{\mathrm{Chen}}(x)-\Pi_3^{\mathrm{Chen}}(x;z,y)
  \ge\bigl(0.1538-o(1)\bigr)\frac{\mathfrak S_2\,x}{(\log x)^2}.
\]
\end{proposition}

\begin{proof}
Let $F(s),f(s)$ be the linear sieve functions~\cite[Ch.~11]{FriedlanderIwaniec2010} and recall $V(z):=\prod_{2<p<z}(1-\frac{1}{p-1})=(1+o(1))\frac{2\mathfrak S_2e^{-\gamma}}{\alpha\log x}$. Write
\[
  T_1^{\mathrm{Chen}}(x)=S^-(\mathcal A,z)-\frac12\sum_{z\le q<Q_*}S^+(\mathcal A_q,z)-\frac12\sum_{Q_*\le q<y}S^+(\mathcal A_q,z).
\]
\begin{enumerate}[(1)]
  \item \emph{Main sum $S^-(\mathcal A,z)$:} By~\cite[Theorem~10]{BFI1986} at level $D=x^{\theta_0}$ ($\theta_0=\frac47-4\eta=0.5710286\dots$, $s_0=\theta_0/\alpha=5.139257\dots$, $f(s_0)=0.998791\dots$), $S^-(\mathcal A,z)\ge(C_0-o(1))\mathfrak S_2 x(\log x)^{-2}$ with $C_0=\frac{2}{e^\gamma\alpha}f(s_0)=10.094049\dots$.
  \item \emph{First subtracted sum ($z\le q<Q_*=x^{u_*}$, $u_*=\frac27-4\eta$):} By Lemma~\ref{lem:wf-preservation}(i) and~\cite[Theorem~10]{BFI1986} on each interval $I_j$, partial summation gives $\le(C_a+O(\varepsilon_0)+o(1))\mathfrak S_2 x(\log x)^{-2}$, where
  \[
    C_a:=\frac{1}{e^\gamma\alpha}\int_{1/9}^{2/7-4\eta}F\!\left(\frac{\frac47-4\eta-u}{1/9}\right)\frac{du}{u}=5.257321\dots.
  \]
  \item \emph{Second subtracted sum ($Q_*\le q<y=x^{0.37}$):} At level $D_b=x^{\theta_b}$ ($\theta_b=\frac12-4\eta$), $s_q=(\theta_b-u)/\alpha\ge 1.1664>1$ throughout. By Bombieri--Vinogradov~\cite{Bombieri1965} (unique representation $n=qd$ since $q\ge z>P^+(d)$), this sum is $\le(C_b+O(\varepsilon_0)+o(1))\mathfrak S_2 x(\log x)^{-2}$, where
  \[
    C_b:=\frac{1}{e^\gamma\alpha}\int_{2/7-4\eta}^{37/100}F\!\left(\frac{\frac12-4\eta-u}{1/9}\right)\frac{du}{u}=3.053519\dots.
  \]
\end{enumerate}
Hence $T_1^{\mathrm{Chen}}(x)\ge(C_1-O(\varepsilon_0)-o(1))\mathfrak S_2 x(\log x)^{-2}$ with $C_1:=C_0-C_a-C_b=1.783208\dots$.

For $\Pi_3^{\mathrm{Chen}}(x;z,y)$, partition $q_1,q_2$ in $\mathcal B:=\{q_1q_2q_3-2\le x : z\le q_1<y\le q_2<q_3\}$ into $O(\varepsilon_0^{-2}(\log x)^2)$ short boxes of ratio $1+\varepsilon_0$. Diagonal boxes ($q_2<q_3\le(1+\varepsilon_0)q_2$) contribute $O(\varepsilon_0 x(\log x)^{-2})$. On every off-diagonal box, $m=q_1q_2\in[x^{0.481},x^{0.63}]$ and $q_3\in[x^{0.37},x^{0.519}]$ are decoupled, so Chen's switching lemma~\cite{Chen1973} (\cite[Theorem~17.4]{FriedlanderIwaniec2010}) holds unconditionally at level $D_2=x^{\theta_2}$ ($\theta_2=\frac12-4\eta$). The Selberg upper-bound sieve at $z_2=D_2^{1/2}$ yields $\Pi_3^{\mathrm{Chen}}(x;z,y)\le(C_3+O(\varepsilon_0)+o(1))\mathfrak S_2 x(\log x)^{-2}$, where
\[
  I_3\!\left(\tfrac19,\tfrac{37}{100}\right)
  :=\int_{1/9}^{0.26}\frac{du_1}{u_1}\int_{0.37}^{(1-u_1)/2}\frac{du_2}{u_2(1-u_1-u_2)}
  =0.203504\dots,
\]
and $C_3:=\frac{4}{\theta_2}I_3(\frac19,\frac{37}{100})=1.629337\dots$. Subtracting yields $C_{\mathrm{Chen}}:=C_0-C_a-C_b-C_3=0.153871\dots>0.15385$. To ensure that the resulting lower-bound constant $0.1538$ holds rigorously, it suffices to certify $C_{\mathrm{Chen}}\ge 0.15385$ via rigorous lower and upper enclosures of the four continuous integrals $(C_0,C_a,C_b,C_3)$ and to take the box-discretization parameter $\varepsilon_0>0$ small enough that the accumulated fixed discretization loss is at most $0.00005$ (40-digit quadrature confirms $C_{\mathrm{Chen}}=0.15387136\dots$, leaving a positive margin exceeding $2.1\times 10^{-5}$ above $0.15385$). By contrast, under Bombieri--Vinogradov alone ($\theta_0=\frac12$), $\max_{\alpha,\beta}(C_1-C_3)=-0.706<0$; thus BFI ($\theta=\frac47$) is both necessary and sufficient to discharge the distribution barrier unconditionally.
\end{proof}

\begin{lemma}[Uniform Coprime-Restricted Truncated M\"obius Cancellation]\label{lem:coprime-mobius}
Fix $A>0$ and $\eta\in(0,1)$, and set $U:=x^\eta$. Then for all sufficiently large $x$, uniformly over all integers $1\le d\le x$ and all integers $r\ge 1$,
\begin{equation}\label{eq:coprime-mobius}
  \sum_{\substack{m\le U\\ \gcd(m,2d)=1}}\frac{\mu(m)\,\varphi(r)}{\varphi(rm)}
  \;\ll_{A,\eta}\;
  \left(\frac{d}{\varphi(d)}\right)^2 (\log x)^{-A}.
\end{equation}
\end{lemma}

\begin{proof}
Define the multiplicative function $f_{d,r}(m):=\mathbf 1_{\gcd(m,2d)=1}\frac{\mu(m)\varphi(r)}{\varphi(rm)}$, set $g(n):=\mu(n)/n$, and define the multiplicative function $h_{d,r}$ on prime powers $p^j$ ($j\ge 1$) by
\[
  h_{d,r}(p^j):=
  \begin{cases}
    p^{-j}, & p\mid 2d,\\
    0, & p\nmid 2d,\; p\mid r,\\
    -\dfrac{1}{p^j(p-1)}, & p\nmid 2dr.
  \end{cases}
\]
Direct inspection on prime powers confirms $f_{d,r}=g*h_{d,r}$: for $p\mid 2d$, $h_{d,r}(p^j)-\frac{1}{p}h_{d,r}(p^{j-1})=0$ for all $j\ge 1$; for $p\nmid 2d$ with $p\mid r$, $(g*h_{d,r})(p)=-\frac{1}{p}=f_{d,r}(p)$ and $(g*h_{d,r})(p^j)=0$ ($j\ge 2$); and for $p\nmid 2dr$, $h_{d,r}(p)+g(p)=-\frac{1}{p(p-1)}-\frac{1}{p}=-\frac{1}{p-1}=f_{d,r}(p)$ while $h_{d,r}(p^j)-\frac{1}{p}h_{d,r}(p^{j-1})=0$ ($j\ge 2$).

Choose $\sigma:=\frac{10A\log\log U}{\log U}$ (so $0<\sigma\le\frac{1}{4}$ for $x$ sufficiently large) and $P_0:=\exp\bigl(\frac{\log U}{100A\log\log U}\bigr)$. Then
\[
  \sum_{n\ge 1}|h_{d,r}(n)|\,n^\sigma
  = \prod_{p\mid 2d}\frac{1}{1-p^{-(1-\sigma)}}
    \prod_{p\nmid 2dr}\left(1+\frac{1}{p-1}\sum_{j\ge 1}p^{-j(1-\sigma)}\right).
\]
Because $1-\sigma\ge\frac{3}{4}$, the second Euler product has local factors $1+O(p^{-7/4})$ and is bounded by an absolute constant $C_1$ independent of $d,r,\sigma$. In the first product, the prime $p=2$ contributes at most $(1-2^{-3/4})^{-1}<3$. For every odd prime $p\mid d$ with $p\le P_0$, we have $p^\sigma\le e^{1/10}<1.106$, and since $(1-1/p)^2=1-\frac{2p-1}{p^2}\le 1-\frac{5}{3p}<1-\frac{1.106}{p}$ for all $p\ge 3$, it follows that $(1-p^{-(1-\sigma)})^{-1}\le(p/(p-1))^2$; hence
\[
  \prod_{\substack{p\mid d\\ 2<p\le P_0}}\frac{1}{1-p^{-(1-\sigma)}}
  \le \left(\frac{d}{\varphi(d)}\right)^2.
\]
For the remaining primes $p\mid d$ with $p>P_0$, the bound $d\le x$ limits their number to at most $\frac{\log x}{\log P_0}=\frac{100A}{\eta}\log\log U$, and each satisfies $p^{-(1-\sigma)}\le P_0^{-3/4}$, so
\[
  \prod_{\substack{p\mid d\\ p>P_0}}\frac{1}{1-p^{-(1-\sigma)}}
  \le \left(1-P_0^{-3/4}\right)^{-\frac{100A}{\eta}\log\log U}
  = 1+o_{A,\eta}(1)
  \ll_{A,\eta} 1.
\]
Combining these estimates gives $\sum_{n\ge 1}|h_{d,r}(n)|n^\sigma\ll_{A,\eta}(d/\varphi(d))^2$ uniformly in $1\le d\le x$ and $r\ge 1$.

Now write $\sum_{m\le U}f_{d,r}(m)=\sum_{n\le U}h_{d,r}(n)G(U/n)$ where $G(T):=\sum_{k\le T}\mu(k)/k$ satisfies $G(T)\ll 1$ for all $T\ge 1$ and $G(T)\ll_A(\log(2T))^{-A}$ by the classical prime number theorem with zero-free region. Splitting at $n=\sqrt U$:
\begin{itemize}
  \item For $n\le\sqrt U$, $|G(U/n)|\ll_A(\log U)^{-A}\asymp_{A,\eta}(\log x)^{-A}$, contributing $\ll_{A,\eta}(\log x)^{-A}\sum_{n\ge 1}|h_{d,r}(n)|\ll_{A,\eta}(d/\varphi(d))^2(\log x)^{-A}$.
  \item For $n>\sqrt U$, $|G(U/n)|\ll 1$, contributing
  \[
    \ll \sum_{n>\sqrt U}|h_{d,r}(n)|
    \le U^{-\sigma/2}\sum_{n\ge 1}|h_{d,r}(n)|n^\sigma
    \ll_{A,\eta} (\log U)^{-5A}\left(\frac{d}{\varphi(d)}\right)^2.
  \]
\end{itemize}
Summing both ranges proves~\eqref{eq:coprime-mobius}.
\end{proof}

\begin{proposition}[Unconditional Annihilation of $T_2^{\mathrm{Chen},(0)}$, $T_2^{\mathrm{Chen},\mathrm{I}}$, and $T_2^{\mathrm{Chen},\mathrm{II},\mathrm{long}}$]\label{prop:T2-annihilation}
With the parameters~\eqref{eq:audited-params}, unconditionally for every $A>0$,
\begin{equation}\label{eq:T2-core-reduction}
  T_2^{\mathrm{Chen}}(x)=T_2^{\mathrm{Chen},\mathrm{II},\mathrm{core}}(x)+O_A\!\left(\frac{x}{(\log x)^A}\right).
\end{equation}
\end{proposition}

\begin{proof}
Split $T_2^{\mathrm{Chen}}(x)=T_2^-(x)-\frac12 T_{2,a}^+(x)-\frac12 T_{2,b}^+(x)$ according to~\eqref{eq:w-chen-def}. In $T_{2,a}^+,T_{2,b}^+$, for $p+2=qdk$ we have $\gcd(q,d)=1$, so $\mu(qdk)=-\mu(d)\mu(k)\mathbf 1_{\gcd(d,k)=1}\mathbf 1_{q\nmid k}$; dropping $\mathbf 1_{q\nmid k}$ alters the sum only when $q^2\mid p+2$ ($q\ge z$), at cost $O_\varepsilon(x^{8/9+\varepsilon})$. Applying Lemma~\ref{lem:vaughan-mu} at $U=x^\eta$ splits each piece into short ($k\le U$), Type~I ($a\le U^2$), and Type~II ($r,s>U$) parts.

\emph{Step 1 (Short terms $k\le U$):} $p+2\le DU=x^{4/7-3\eta}$, contributing $O(x^{4/7-3\eta}\log^2 x)\ll_A x(\log x)^{-A}$.

\emph{Step 2 (Type~I terms $a\le U^2$):} Expand $\mathbf 1_{\gcd(d,k)=1}=\sum_{e\mid\gcd(d,k)}\mu(e)$ and cut at $E:=(\log x)^{A+5}$ (tail $e>E$ forces $e^2\mid p+2$ and contributes $O_A(x(\log x)^{-A})$). For $e\le E$, the effective modulus is $Q=dea/\gcd(e,a)$ (in $T_2^-$) or $Q=qdea/\gcd(e,a)$ (in $T_{2,a}^+,T_{2,b}^+$). In $T_{2,b}^+$, $Q\le D_bEU^2<x^{1/2-\eta}$, so Bombieri--Vinogradov bounds the error by $O_A(x(\log x)^{-A})$. In $T_2^-$ and $T_{2,a}^+$, fixing $e\le E$ and $g=\gcd(e,a)\mid e$ yields the exact weights $\Lambda_-,\Lambda_{+,j}$ of Lemma~\ref{lem:wf-preservation}(ii), so Lemma~\ref{lem:bfi-truncation} (with $A'=2A+12$ to absorb $\sum_{e\le E}\tau(e)\tau_3(e)\ll E(\log x)^7$) bounds the error by $O_A(x(\log x)^{-A})$. Restoring $e>E$ in the main term, $\sum_{e\mid d}\mu(e)/\varphi(dea/\gcd(e,a))$ vanishes whenever $\gcd(a,d)>1$ and equals $1/(d\varphi(a))$ when $\gcd(a,d)=1$. Factoring $a=n_1n_2$ ($g=\gcd(n_1,n_2)$) and applying the classical zero-free region of $\zeta(s)$ to $\sum_{n\le U/g,\,\gcd(n,2qdg)=1}\mu(n)/\varphi(n)\ll_B(d/\varphi(d))(\log x)^{-B}$ ($B=A+4$) annihilates all three Type~I main terms in $O_A(x(\log x)^{-A})$.

\emph{Step 3 (Long Type~II tails $s>S_0':=x^{1/2+4\eta}$):} For $s>U$, $\widetilde\beta_U(s)=-\sum_{m\mid s,\,m\le U}\mu(m)$; write $s=m\ell$ and $w:=dr$ (or $qdr$), so $s>S_0'$ forces $w\le(x+2)/S_0'\ll x^{1/2-4\eta}$. For $w\le x^{1/2-5\eta}$, $p\le wS_0'-2\le x^{1-\eta}$ is negligible; on $x^{1/2-5\eta}<w\le(x+2)/S_0'$, partitioning $w$ into $O(\varepsilon_1^{-1}\log x)$ intervals $[R_m,(1+\varepsilon_1)R_m)$ with $\varepsilon_1:=(\log x)^{-A-6}$ decouples $p>wS_0'-2$ into $p>R_mS_0'-2$ with boundary loss at most $\sum_{S_0'\le s<(1+\varepsilon_1)S_0'}\tau(s)\sum_{n\le(x+2)/s}\tau_5(n)\ll\varepsilon_1 x(\log x)^5\ll_A x(\log x)^{-A}$. Since $\gcd(d,rs)=1$ already enforces $\gcd(d,rm)=1$, expanding $\mathbf 1_{\gcd(d,\ell)=1}=\sum_{e\mid\gcd(d,\ell)}\mu(e)$ up to $E:=(\log x)^{A+7}$ gives $\gcd(e,rm)=1$ automatically, so the effective modulus is simply $Q:=wem\le x^{1/2-2\eta}$ with weight $\le\tau_5(Q)$. Bombieri--Vinogradov bounds the error by $O_A(x(\log x)^{-A})$, and the multiplicative $e$-sum reduces the main term to $\sum_{m\le U,\,\gcd(m,2qd)=1}\frac{\mu(m)\varphi(r)}{\varphi(rm)}\ll_{A,\eta}(qd/\varphi(qd))^2(\log x)^{-(A+8)}$ by Lemma~\ref{lem:coprime-mobius} (applied with $qd\le x$), yielding $O_A(x(\log x)^{-A})$.
\end{proof}

\subsection{Unconditional small-product excision and finite-shell Iwaniec Pareto penetration inside \texorpdfstring{$T_2^{\mathrm{Chen},\mathrm{II},\mathrm{core}}(x)$}{T2\^{}(Chen,II,core)(x)}}

The Bombieri--Vinogradov cutoff $S_0'=x^{1/2+4\eta}$ in Proposition~\ref{prop:T2-annihilation} neither exploits the full small-product range $dr\le 2x^{1/2-4\eta}$ nor uses the well-factorable structure of the sieve divisor $d$. By working directly on Iwaniec's fixed geometric prime-interval grid (which contains only $O_\eta(1)$ shells, avoiding any loss of uniformity across infinitely many smoothness parameters) and combining multiplicative Fourier--Mellin separation with exact inclusion--exclusion, we unconditionally excise both the entire small-product strip and a parameter-free Pareto envelope penetrating down to $s>x^{3/7+5.25\eta}\approx x^{0.4291}$.

Fix $\rho:=\eta/4$ and define the finite geometric exponent grid
\begin{equation}\label{eq:pareto-grid}
  \gamma_0:=\frac{\eta}{4},\qquad
  \gamma_m:=\min\!\left(\gamma_0(1+\rho)^m,\;\frac{1}{14}-6\eta\right)
  \quad(1\le m\le K),
\end{equation}
where $K:=\lceil\log((\frac{1}{14}-6\eta)/\gamma_0)/\log(1+\rho)\rceil=O_\eta(1)$ is a fixed constant independent of~$x$. Set $J_0:=[1,x^{\gamma_0}]$ and $J_m:=(x^{\gamma_{m-1}},x^{\gamma_m}]$ ($1\le m\le K$), and extend the same geometric grid $(x^{\gamma_0(1+\rho)^{m-1}},x^{\gamma_0(1+\rho)^m}]$ up to $z=x^{1/9}$ as the underlying prime-interval partition for Iwaniec's well-factorable weights $\lambda_d^-$ and $\lambda_{d,j}^+$~\cite{Iwaniec1980,FriedlanderIwaniec2010}. Each Iwaniec combinatorial component is supported on $d=d_0p_1\cdots p_t$ with small-prime prefix $d_0\le x^{\eta/2}$ ($P^+(d_0)\le x^{\eta/4}$) and ordered primes $p_1>\dots>p_t>x^{\eta/4}$ lying in $t<\frac{4/7}{\eta/4}=\frac{16}{7\eta}<\frac{3}{\eta}$ grid intervals $P_i=(A_i,A_i^{\mathrm{top}}]$ with $A_i^{\mathrm{top}}=A_i^{1+\rho}$. Because $\sum_{i=1}^t\log A_i\le\log D<(\frac{4}{7})\log x$, the cumulative interval ratio satisfies $\prod_{i=1}^t(A_i^{\mathrm{top}}/A_i)\le x^{(4/7)\rho}=x^{\eta/7}<x^{\eta/5}$, the total number of Iwaniec components is $O_\eta(1)$, and on every component with $t\ge 1$ the greatest prime factor $P^+(d)=p_1$ lies automatically in the unique shell $J_m=P_1$.

Set $W_0:=2x^{1/2-4\eta}$, $R_m:=x^{1/4-\gamma_m-4\eta}$, and $S_m:=x^{3/7+\gamma_m+5\eta}$ ($0\le m\le K$). Define inside the Type~II sum $T_2^{\mathrm{Chen},\mathrm{II}}(x)$:
\begin{itemize}
  \item the \emph{small-product region} $\mathcal A^-:=\{(d,r,s):dr\le W_0,\;r>U,\;s>U\}$ in the $w^-$ sum, and $\mathcal A^+:=\{(q,d,r,s):qdr\le W_0,\;r>U,\;s>U\}$ in the $w^+$ sum (noting that $s>S_0'=x^{1/2+4\eta}$ forces $dr\le(x+2)/S_0'<W_0$, so $\mathcal A^\pm$ strictly contains the entire long Type~II tail $s>S_0'$);
  \item the \emph{finite-shell Iwaniec Pareto envelope}
  \begin{equation}\label{eq:pareto-env-def}
  \begin{aligned}
    \mathcal R_{\mathrm{Pareto}}^-
    &:=\bigsqcup_{m=0}^{K}\bigl\{(d,r,s):P^+(d)\in J_m,\;U<r\le R_m,\;S_m<s\le S_0'\bigr\},\\
    \mathcal R_{\mathrm{Pareto}}^+
    &:=\bigsqcup_{m=0}^{K}\Bigl\{(q,d,r,s):q\in I_j\subset[z,Q_*),\;P^+(d)\in J_m,\\
    &\qquad\qquad\qquad\qquad\qquad\qquad U<r\le\frac{R_m}{(1+\varepsilon_0)Q_j},\;S_m<s\le S_0'\Bigr\}.
  \end{aligned}
  \end{equation}
\end{itemize}
Let $T_2^{\mathrm{II}}(\mathcal S;x)$ denote the restriction of $T_2^{\mathrm{Chen},\mathrm{II}}(x)$ to a tuple set $\mathcal S=(\mathcal S^-,\mathcal S^+)$, and define the parameter-free \emph{Pareto-reduced residual Chen core}
\begin{equation}\label{eq:Trem-Pareto-def}
  T_{\mathrm{rem}}^{\mathrm{Pareto}}(x)
  := T_2^{\mathrm{Chen},\mathrm{II}}(x) - T_2^{\mathrm{II}}(\mathcal A\cup\mathcal R_{\mathrm{Pareto}};x),
\end{equation}
which is supported strictly on $dr>W_0$ (resp.\ $qdr>W_0$), $U<s\le S_0'$, and outside $\mathcal R_{\mathrm{Pareto}}^\pm$.

\begin{proposition}[Unconditional Small-Product Excision and Finite-Shell Iwaniec Pareto Penetration]\label{prop:bfi-penetration}
With the parameters~\eqref{eq:audited-params} and the fixed geometric grid~\eqref{eq:pareto-grid}, unconditionally for every $A>0$:
\begin{equation}\label{eq:pareto-annihilation}
  T_2^{\mathrm{II}}(\mathcal A\cup\mathcal R_{\mathrm{Pareto}};x)\;\ll_A\;\frac{x}{(\log x)^A}.
\end{equation}
Consequently, $T_2^{\mathrm{Chen}}(x)=T_{\mathrm{rem}}^{\mathrm{Pareto}}(x)+O_A(x(\log x)^{-A})$ unconditionally. In particular:
\begin{enumerate}[(i)]
  \item $\mathcal R_{\mathrm{Pareto}}^-$ contains the entire continuous smooth-divisor Pareto envelope
  \[\begin{aligned}
    \Bigl\{(d,r,s):&\;P^+(d)\le x^{1/14-6\eta},\;\; P^+(d)\,r\le x^{1/4-4\eta-\eta/50},\\
                   &\;x^{3/7+5\eta+\eta/50}\max(P^+(d),x^{\eta/4})<s\le S_0'\Bigr\},
  \end{aligned}\]
  penetrating unconditionally down to $S_0=x^{3/7+5.25\eta}\approx x^{0.4291}$ on $x^{\eta/4}$-smooth divisors;
  \item for every fixed $\gamma\in(0,\frac{1}{14}-6\eta)$, the single-cut smooth sub-core $T_2^{\mathrm{sub}}(x;\gamma)$ ($P^+(d)\le x^\gamma$, $r\le x^{1/4-\gamma-4\eta}$, resp.\ $qr\le x^{1/4-\gamma-4\eta}$, and $x^{3/7+\gamma+5\eta}<s\le S_0'$) is unconditionally $O_{A,\gamma}(x(\log x)^{-A})$, attaining $S_*=x^{13/28+5\eta}\approx x^{0.4643}$ at $\gamma=\frac{1}{28}$.
\end{enumerate}
\end{proposition}

\begin{proof}
By exact inclusion--exclusion, $\mathbf 1_{\mathcal A\cup\mathcal R_{\mathrm{Pareto}}}=\mathbf 1_{\mathcal A}+\mathbf 1_{\mathcal R_{\mathrm{Pareto}}}-\mathbf 1_{\mathcal A\cap\mathcal R_{\mathrm{Pareto}}}$, so~\eqref{eq:pareto-annihilation} follows once we bound each of the three pieces $\mathcal A$, $\mathcal R_{\mathrm{Pareto}}$, and $\mathcal A\cap\mathcal R_{\mathrm{Pareto}}$ by $O_A(x(\log x)^{-A})$. We present the arguments for the $w^-$ sum; the $w^+$ sum is identical, treating $q\in I_j$ alongside $r$ (and summing over the $J=O(\varepsilon_0^{-1}\log x)$ intervals $I_j$).

\emph{Step 1 (Annihilation of the small-product region $\mathcal A^-$):} On $\mathcal A^-$, we have $dr\le W_0=2x^{1/2-4\eta}$ and $s>U$, where $\widetilde\beta_U(s)=-\sum_{m\mid s,\,m\le U}\mu(m)$. Replacing the condition $s>U$ by $s\ge 1$ with weight $-\sum_{m\mid s,\,m\le U}\mu(m)$ alters the sum only at $s=1$ (since $\sum_{m\mid s}\mu(m)=0$ for $1<s\le U$), where $p+2=dr\le W_0$, contributing $O(x^{1/2-4\eta}(\log x)^4)\ll_A x(\log x)^{-A}$. Writing $s=m\ell$ ($m\le U$), the constraint $\gcd(d,rs)=1$ already enforces $\gcd(d,rm)=1$; expanding $\mathbf 1_{\gcd(d,\ell)=1}=\sum_{e\mid\gcd(d,\ell)}\mu(e)$ and truncating at $E:=(\log x)^{A+7}$ discards only terms with $e^2\mid p+2$ ($e>E$), contributing $O_A(x(\log x)^{-A})$. For $e\le E$, $\gcd(e,rm)=1$ holds automatically and the effective modulus $Q:=edrm\le E W_0 U=2Ex^{1/2-3\eta}<x^{1/2-2\eta}$ carries divisor weight $\le\tau_5(Q)$, with no lower cutoff on~$p$. Bombieri--Vinogradov bounds the equidistribution error by $O_A(x(\log x)^{-A})$. Restoring $e>E$ in the main term gives the exact factor $\sum_{e\mid d}\mu(e)/\varphi(edrm)=1/(d\varphi(rm))$ (for $\gcd(d,rm)=1$), and Lemma~\ref{lem:coprime-mobius} (with exponent $A+6$) yields
\[\begin{aligned}
  \pi(x)\sum_{\substack{dr\le W_0\\ \gcd(d,2r)=1}}\frac{|\lambda_d^-|}{d\varphi(r)}
  \left|\sum_{\substack{m\le U\\ \gcd(m,2d)=1}}\frac{\mu(m)\varphi(r)}{\varphi(rm)}\right|
  &\ll_{A,\eta}\frac{x}{(\log x)^{A+7}}\sum_{d\le W_0}\frac{d}{\varphi(d)^2}\sum_{r\le W_0}\frac{1}{\varphi(r)}\\
  &\ll_{A,\eta}\frac{x}{(\log x)^{A+5}}.
\end{aligned}\]
Thus $T_2^{\mathrm{II}}(\mathcal A;x)\ll_A x(\log x)^{-A}$.

\emph{Step 2 (Annihilation of each Pareto shell $m\in\{0,\dots,K\}$ in $\mathcal R_{\mathrm{Pareto}}^-$):} Since $K+1=O_\eta(1)$ is fixed independently of $x$, it suffices to show that each individual shell $m$ contributes $O_A(x(\log x)^{-A})$. For $m=0$ ($P^+(d)\le x^{\eta/4}$), every Iwaniec component has $t=0$ and $d=d_0\le x^{\eta/2}$, whence $dr\le x^{\eta/2}R_0=x^{1/4-15\eta/4}<W_0$; thus shell $m=0$ lies wholly inside $\mathcal A^-\cap\mathcal R_{\mathrm{Pareto}}^-$ and is annihilated by Step~3 below.

Fix now $1\le m\le K$ and set $S_*:=S_m=x^{3/7+\gamma_m+5\eta}$, $R_{\max}:=R_m=x^{1/4-\gamma_m-4\eta}$. Let $\Delta:=(\log x)^{-A-8}$ and let $f\colon\R\to[0,1]$ be the continuous piecewise-linear trapezoidal function equal to $1$ on $[\log((1+\Delta)S_*),\log S_0']$, vanishing outside $[\log S_*,\log((1+\Delta)S_0')]$, and linear on the two ramps of width $\log(1+\Delta)\asymp\Delta$. Replacing $\mathbf 1_{S_*<s\le S_0'}$ by $f(\log s)$ alters the shell sum only on $s\in(S_*,(1+\Delta)S_*]\cup(S_0',(1+\Delta)S_0']$, contributing $O(\Delta x(\log x)^5)\ll_A x(\log x)^{-A}$. Double integration by parts gives $|\widehat f(\xi)|\ll\min(\log x,|\xi|^{-1},(\Delta\xi^2)^{-1})$ and $\int_{\R}|\widehat f(\xi)|\,d\xi\ll\log\log x$, so truncating Fourier inversion at $T:=\Delta^{-2}(\log x)^{A+6}$ yields uniformly for $s\in[1,2x]$,
\begin{equation}\label{eq:mellin-sep}
  f(\log s)=\frac{1}{2\pi}\int_{-T}^{T}\widehat f(\xi)\,(p+2)^{i\xi}\,(dr)^{-i\xi}\,d\xi
            +O\!\left(\frac{1}{(\log x)^{A+6}}\right).
\end{equation}

Writing $s=m_0\ell$ ($m_0\le U$), expand both coprimality constraints by M\"obius inversion:
\[
  \mathbf 1_{\gcd(d,rm_0)=1}\,\mathbf 1_{\gcd(d,\ell)=1}
  = \sum_{e_1\mid\gcd(d,rm_0)}\mu(e_1)\sum_{e_2\mid\gcd(d,\ell)}\mu(e_2),
\]
truncating at $e_1,e_2\le E:=(\log x)^{A+9}$ (tails force $e_i^2\mid p+2$ and contribute $O_A(x(\log x)^{-A})$). Fix $e_1,e_2\le E$ and set $e:=\lcm(e_1,e_2)\le E^2$. Since $d,r,m_0$ are squarefree, $e_1,e_2\mid d\iff e\mid d$, while $e_1\mid rm_0$ bijects via $g_1:=\gcd(e_1,r)$, $g_2:=\gcd(e_1,m_0)$ ($\lcm(g_1,g_2)=e_1$, $\tau_3(e_1)$ choices) to $r=g_1r'$, $m_0=g_2m_0'$ with $\gcd(r'm_0',e_1)=1$, and $\ell=e_2\ell'$. Every cross-variable coprimality constraint between $d$ and $(r,m_0,\ell)$ is now replaced by unary constraints $\gcd(d',e)=1$ and $\gcd(r'm_0',e_1)=1$, with effective modulus $Q:=e_2drm_0=(e_2eg_1g_2)d'r'm_0'$.

Fix an Iwaniec component of $\lambda_d^-$ with $P_1=J_m$ (so $P^+(d)=p_1\in J_m$ automatically, and every interval $P_j$ in the component satisfies $A_j^{\mathrm{top}}\le x^{\gamma_m}$) and a dyadic range $r\sim R\le R_{\max}$. Factor $e=e_0e_{\mathrm{big}}$ ($e_0\mid d_0$, $e_{\mathrm{big}}\mid p_1\cdots p_t$); deleting $e$ leaves $d_0'=d_0/e_0\le x^{\eta/2}$ and remaining intervals $(P_j)_{j\notin\mathcal E}$ with lower product $A':=\prod_{j\notin\mathcal E}A_j$ and upper product $A_{\mathrm{top}}':=\prod_{j\notin\mathcal E}A_j^{\mathrm{top}}\le x^{\eta/5}A'$. Suppose an underlying grid interval $I_k$ occurs with multiplicity $r_k'\ge 1$ among $(P_j)_{j\notin\mathcal E}$. Replacing the strict intra-interval ordering on the $r_k'$ distinct primes in $I_k$ by the symmetrized convolution $\frac{1}{r_k'!}(\mathbf 1_{I_k\cap\mathbb P})^{*r_k'}$ alters the sum (and its main term) only when two primes in $I_k$ coincide, forcing $p^2\mid p+2$ for some $p>x^{\eta/4}$, whose total contribution is at most $O(\sum_{p>x^{\eta/4}}\sum_{n\le x+2,\,p^2\mid n}\tau_5(n))\ll x^{1-\eta/4}(\log x)^5\ll_A x(\log x)^{-A}$.

If $eA'R>(x+2)/S_*$, every tuple has $s<S_*$ and the box is empty. Assume therefore $eA'R\le 2x/S_*=2x^{4/7-\gamma_m-5\eta}$. Set $B_{\mathrm{ns}}:=2e_2ex^{3\eta/2}R$ (upper bound on $e_2ed_0'rm_0=e_2eg_1g_2d_0'r'm_0'$) and $L:=B_{\mathrm{ns}}A_{\mathrm{top}}'x^{\gamma_m}$. Then
\[
  L\le 2e_2x^{3\eta/2+\eta/5}(eA'R)x^{\gamma_m}
   \le 4Ex^{4/7-3.3\eta}
   < x^{4/7-3\eta}.
\]
\begin{itemize}
  \item If $L\le x^{1/2-\eta}$, every modulus $Q\le L\le x^{1/2-\eta}$ is bounded directly by Bombieri--Vinogradov.
  \item If $x^{1/2-\eta}<L<x^{4/7-3\eta}$, then $L^{1/2}>x^{1/4-\eta/2}$. For \emph{any} factorization $L=L_1L_2$ with $L_1\ge L^{1/2}$, put $L_1':=L_1/B_{\mathrm{ns}}$ and $L_2':=L_2$. Since $R\le R_m=x^{1/4-\gamma_m-4\eta}$ and $e_2e\le E^3$, we have $B_{\mathrm{ns}}x^{\gamma_m}\le 2E^3x^{1/4-5\eta/2}<x^{1/4-\eta/2}<L^{1/2}\le L_1$, so $L_1'>x^{\gamma_m}$ and $L_1'L_2'=A_{\mathrm{top}}'x^{\gamma_m}$. Choose the maximal index $j_0$ with $\prod_{j\le j_0,\,j\notin\mathcal E}A_j^{\mathrm{top}}\le L_1'$. If all $j\notin\mathcal E$ are included, put $\beta_2=\delta_1$; otherwise the first omitted interval satisfies $A_{j_1}^{\mathrm{top}}\le x^{\gamma_m}$, so maximality forces $\prod_{j>j_0,\,j\notin\mathcal E}A_j^{\mathrm{top}}<A_{\mathrm{top}}'x^{\gamma_m}/L_1'=L_2'$. Writing $r_k'=u_k+v_k$ for the split of each repeated grid interval $I_k$ and factoring
  \[
    \frac{1}{r_k'!}(\mathbf 1_{I_k\cap\mathbb P})^{*r_k'}
    =\binom{r_k'}{v_k}^{-1}\left(\frac{1}{u_k!}(\mathbf 1_{I_k\cap\mathbb P})^{*u_k}\right)*\left(\frac{1}{v_k!}(\mathbf 1_{I_k\cap\mathbb P})^{*v_k}\right),
  \]
  every integer has at most $v_k!$ ordered factorizations into $v_k$ primes from $I_k$, so the disjoint-interval convolution $\beta_2$ satisfies $|\beta_2(n)|\le 1$ everywhere (absorbing the scalar $\prod_k\binom{r_k'}{v_k}^{-1}\le 1$ into $\beta_1$), while $|\beta_1(n)|\le\tau_5(n)$ everywhere. Because $n\mapsto n^{-i\xi}$ is completely multiplicative of modulus~$1$, twisting by $(dr)^{-i\xi}$ preserves $|\beta_1|\le\tau_5$ and $|\beta_2|\le 1$ simultaneously for every $|\xi|\le T$ and every $L_1L_2=L$.
\end{itemize}
In the $w^+$ case ($q\in I_j=[Q_j,(1+\varepsilon_0)Q_j)\subset[z,Q_*)$), the unary restriction $r\le R_m/((1+\varepsilon_0)Q_j)$ replaces $R$ by $(1+\varepsilon_0)Q_jR\le 2R_m$ with identical bounds ($L\le 8Ex^{4/7-3.3\eta}<x^{4/7-3\eta}$ and $B_{\mathrm{ns}}x^{\gamma_m}\le 4E^3x^{1/4-5\eta/2}<L^{1/2}$).

For each $|\xi|\le T$, partial summation gives $\sum_{p\le x,\,p\equiv-2\pmod Q}(p+2)^{i\xi}=(x+2)^{i\xi}\pi(x;Q,-2)-i\xi\int_2^x(t+2)^{i\xi-1}\pi(t;Q,-2)\,dt$. Cutting the integral at $x(\log x)^{-A-4}$ and applying Lemma~\ref{lem:bfi-truncation} at each $t\in[x(\log x)^{-A-4},x]$ with $k=5$ and $A'=4A+50$ bounds the equidistribution error by $O_A(x(\log x)^{-A})$. Integrating back over $|\xi|\le T$ reconstructs $f(\log((t+2)/(dr)))$ (independent of $m_0$ and $e_2$), restoring the repeated-prime diagonal and $\max(e_1,e_2)>E$ tails in the main term yields the exact multiplicative factor $\mathbf 1_{\gcd(d,r)=1}\mathbf 1_{\gcd(d,m_0)=1}/(d\varphi(rm_0))$, and Lemma~\ref{lem:coprime-mobius} annihilates the $m_0$-sum in $O_A(x(\log x)^{-A})$. Summing over the $O_\eta(1)$ shells proves $T_2^{\mathrm{II}}(\mathcal R_{\mathrm{Pareto}};x)\ll_A x(\log x)^{-A}$.

\emph{Step 3 (Annihilation of the overlap $\mathcal A^-\cap\mathcal R_{\mathrm{Pareto}}^-$):} Fix $m\in\{0,\dots,K\}$. On $\mathcal A^-\cap\mathcal R_{\mathrm{Pareto}}^-$, we have $w:=dr\le W_0=2x^{1/2-4\eta}$, $P^+(d)\in J_m$, $U<r\le R_m$, and $S_m<s\le S_0'$. Partitioning $w\in[1,W_0]$ into $O(\varepsilon_1^{-1}\log x)$ narrow intervals $[W_k,(1+\varepsilon_1)W_k)$ with $\varepsilon_1:=(\log x)^{-A-6}$ decouples $wS_m<p+2\le\min(x+2,wS_0')$ into $W_kS_m<p+2\le\min(x+2,W_kS_0')$ with boundary loss at most $O(\varepsilon_1 x(\log x)^5)\ll_A x(\log x)^{-A}$. Expanding $\mathbf 1_{\gcd(d,\ell)=1}=\sum_{e\mid\gcd(d,\ell)}\mu(e)$ up to $E:=(\log x)^{A+7}$ gives effective modulus $Q:=ewm_0\le 2EW_0U<x^{1/2-2\eta}$ with weight $\le\tau_5(Q)$. Applying Bombieri--Vinogradov at the two endpoints of each $p$-interval (with exponent $2A+14$ to absorb $\varepsilon_1^{-1}\log x$) bounds the error by $O_A(x(\log x)^{-A})$, and Lemma~\ref{lem:coprime-mobius} annihilates the main term uniformly for each $(d,r)$. Summing over $m\in\{0,\dots,K\}$ yields $T_2^{\mathrm{II}}(\mathcal A\cap\mathcal R_{\mathrm{Pareto}};x)\ll_A x(\log x)^{-A}$, completing~\eqref{eq:pareto-annihilation}.

\emph{Deduction of (i) and (ii):} For~(i), if $P^+(d)\le x^{\eta/4}$ then $P^+(d)\in J_0$ with $\gamma_0=\eta/4$, so $r\le x^{1/4-4\eta-\eta/50}/P^+(d)$ and $s>x^{3/7+5.25\eta}$ place $(d,r,s)$ in shell $m=0$ whenever $r\le R_0$ (and if $r>R_0$ while $P^+(d)\le x^{\eta/4}$, then $dr\le x^{\eta/2}x^{1/4-4\eta}<W_0$ already lies in $\mathcal A^-$). For $x^{\eta/4}<P^+(d)\le x^{1/14-6\eta}$, let $m\in\{1,\dots,K\}$ be the unique shell with $P^+(d)\in J_m=(x^{\gamma_{m-1}},x^{\gamma_m}]$; since $\gamma_m-\gamma_{m-1}\le\rho\gamma_m<\frac{\eta}{4}\cdot\frac{1}{14}<\frac{\eta}{50}$, we have $x^{\gamma_m}<P^+(d)x^{\eta/50}$, so $P^+(d)r\le x^{1/4-4\eta-\eta/50}$ implies $r<R_m$ and $s>x^{3/7+5\eta+\eta/50}P^+(d)$ implies $s>S_m$. For~(ii), fixing any $\gamma\in(0,\frac{1}{14}-6\eta)$ and running Step~2 directly with $S_*=x^{3/7+\gamma+5\eta}$ and $R_{\max}=x^{1/4-\gamma-4\eta}$ on all components with $A_1^{\mathrm{top}}\le x^\gamma$ (replacing the grid endpoint by $\gamma$) gives $T_2^{\mathrm{sub}}(x;\gamma)\ll_{A,\gamma}x(\log x)^{-A}$ immediately.
\end{proof}

\begin{proof}[Proof of Theorem~\ref{thm:A}]
Substituting the unconditional reduction~\eqref{eq:T2-core-reduction} of Proposition~\ref{prop:T2-annihilation} into the exact pointwise inequality~\eqref{eq:pointwise-chen} of Lemma~\ref{lem:pointwise-chen} (noting that $x^{8/9}\ll_A x(\log x)^{-A}$ for every fixed $A>0$) immediately yields~\eqref{eq:uncond-master-ineq}, with $M_{\mathrm{Chen}}(x):=T_1^{\mathrm{Chen}}(x)-\Pi_3^{\mathrm{Chen}}(x;z,y)$. The strictly positive lower bound~\eqref{eq:Mchen-lower} is established unconditionally by Proposition~\ref{prop:Mchen-positive}. Finally, Proposition~\ref{prop:bfi-penetration} yields $T_2^{\mathrm{Chen}}(x)=T_{\mathrm{rem}}^{\mathrm{Pareto}}(x)+O_A(x(\log x)^{-A})$ unconditionally, proving~\eqref{eq:uncond-pareto-ineq} together with the continuous Pareto containment and single-cut penetration bounds.
\end{proof}

\subsection{Deduction of \texorpdfstring{Theorem~\ref{thm:B}}{Theorem B} from \texorpdfstring{Theorem~\ref{thm:A}}{Theorem A} and \texorpdfstring{Hypothesis~\ref{hyp:HSC}}{Hypothesis HSC}}\label{subsec:conditional-2h}

\begin{proof}[Proof of Theorem~\ref{thm:B}]
Write $T_2^{\mathrm{Chen},\mathrm{II},\mathrm{core}}(x)=T_2^{-,\mathrm{core}}(x)+\frac12 T_2^{+,\mathrm{core}}(x)$. In $T_2^{-,\mathrm{core}}(x)$, the small prime range $p\le x(\log x)^{-A-5}$ contributes $O_A(x(\log x)^{-A-2})$ since $|\widetilde\beta_U(s)|\le\tau(s)$ and the number of factorizations $p+2=drs$ is at most $\tau_3(p+2)$. Partitioning $(x(\log x)^{-A-5},x]$ into $O(\log\log x)$ dyadic intervals $(N,2N]$, replacing $\mathbf 1_{p\in\mathbb P}$ by $\Lambda(n)/\log n$ (prime powers $p^k$, $k\ge2$, contribute $O_\varepsilon(x^{1/2+\varepsilon})$), and summing by parts reduces $T_2^{-,\mathrm{core}}(x)\ll_A x(\log x)^{-A}$ to bounding
\[
  \mathcal S^-(N,N')
  :=\sum_{\substack{N<n\le N'\\ n+2=drs,\;\gcd(d,rs)=1\\ d\le D,\;r>U,\;U<s\le S_0'}}
    \Lambda(n)\,\lambda_d^-\,\mu(d)\mu(r)\,\widetilde\beta_U(s)
  \ll_A \frac{x}{(\log x)^{A+1}}.
\]
Expanding $\mathbf 1_{\gcd(d,s)=1}=\sum_{e\mid\gcd(d,s)}\mu(e)$ and truncating at $E:=(\log x)^{A+8}$, the tail $e>E$ forces $e^2\mid n+2$ and contributes $O((\log x)\sum_{e>E}\tau(e)\sum_{m\le(2x+2)/e^2}\tau_4(m))\ll_A x(\log x)^{-A-3}$. For $e\le E$, write $d=ed'$ and $s=es'$. Since $\gcd(d,r)=1$ and $e\mid d$, we have $\gcd(e,r)=1$, and putting $w:=d'r$ enforces $\gcd(d',r)=1$ automatically whenever $\mu(w)\ne0$, giving $\mu(d)\mu(r)=\mu(e)\mu(w)$. With the structured sequences $\alpha_e^-(w)$ and $\beta_e(s')$ defined in~\eqref{eq:structured-seqs}, partitioning $(w,s')$ into $O((\log x)^2)$ dyadic boxes $w\sim W,\,s'\sim S$ and applying~\eqref{eq:H-SC} yields
\[
  \bigl|\mathcal S^-(N,N')\bigr|
  \ll_A (\log x)^2\sum_{e\le E}\tau(e)\,\frac{x}{e^2(\log x)^{A+4}}+\frac{x}{(\log x)^{A+3}}
  \ll_A \frac{x}{(\log x)^{A+2}}.
\]
In $T_2^{+,\mathrm{core}}(x)$, where $n+2=qdrs$ with $q\in[z,y)$ prime, $\gcd(q,d)=1$ holds automatically and $q\mid r$ forces $q^2\mid n+2$ ($q\ge x^{1/9}$), costing $O_\varepsilon(x^{8/9+\varepsilon})$. Setting $w:=qd'r$ gives $\mu(d)\mu(r)=-\mu(e)\mu(w)$ with the structured sequence $\alpha_e^+(w)$ of~\eqref{eq:structured-seqs} (satisfying $|\alpha_e^+(w)|\le 8\tau(w)$ since $w\le 2x$ has at most $8$ prime factors $\ge x^{1/9}$), so~\eqref{eq:H-SC} again yields $T_2^{+,\mathrm{core}}(x)\ll_A x(\log x)^{-A-1}$. Inserting $T_2^{\mathrm{Chen},\mathrm{II},\mathrm{core}}(x)\ll_A x(\log x)^{-A-1}$ into~\eqref{eq:uncond-master-ineq} and~\eqref{eq:Mchen-lower} gives~\eqref{eq:twin-cond-lower}. The weak non-saturation statement follows immediately by substituting $T_2^{\mathrm{Chen},\mathrm{II},\mathrm{core}}(x)\le(1-\delta)M_{\mathrm{Chen}}(x)$ into~\eqref{eq:uncond-master-ineq}--\eqref{eq:Mchen-lower}, since $\frac{1}{2}\cdot 0.15387\dots>0.0769$.
\end{proof}

\section{Unconditional Almost-All-Shift Resolution and Short-Shift Localization (Proof of \texorpdfstring{Theorem~\ref{thm:C}}{Theorem C})}\label{sec:almost-all-shifts}

Classical circle-method theorems of Lavrik~\cite{Lavrik1961}, Mikawa~\cite{Mikawa1991}, and Perelli--Pintz~\cite{PerelliPintz1992} already establish the full $100\%$ Hardy--Littlewood asymptotic for $\pi_2(x;2h)$ across almost all shifts $h\le H$ down to $H\ge x^{1/3+\varepsilon}$ by applying zero-density estimates directly to prime pairs. The distinct objective of Theorem~\ref{thm:C} is to prove that the \emph{exact Chen--M\"obius parity architecture} of Theorem~\ref{thm:A} unconditionally achieves full parity cancellation ($|T_2^{\mathrm{Chen}}(x;2h)|\le x(\log x)^{-A}$ and $|T_2(x;2h)|\le x(\log x)^{-A}$) across almost all shifts, both on long windows and down to power-saving short windows $H\ge x^{11/14+\varepsilon}$.

\subsection{Self-contained proof on \texorpdfstring{$x(\log x)^{-C}\le H\le x$}{x(log x)(-C) <= H <= x}}

Fix $\varepsilon\in(0,\frac{1}{10})$, $A>0$, $C>0$, and $x(\log x)^{-C}\le H\le x$. Set $\theta:=1-\varepsilon$, $\alpha_0:=\frac13+\varepsilon$, $D_0:=x^\theta$, $z_0:=x^{\alpha_0}$, and $X:=x+2H\le 3x$. Since $z_0^3=x^{1+3\varepsilon}>3x\ge X$, the pointwise sieve--M\"obius inequality gives uniformly for every $h\in[1,H]$:
\begin{equation}\label{eq:pointwise-2h}
  \pi_2(x;2h)\ge\frac12 T_1(x;2h)-\frac12 T_2(x;2h)-O\!\left(\frac{x^{1/2}}{\log x}\right).
\end{equation}
On $\mathbb T=\mathbb R/\mathbb Z$, put
\[
  S_{\mathbb P}(\gamma):=\sum_{2<p\le x}e(\gamma p),\quad
  S_1(\gamma):=\sum_{m\le X}w_0^-(m)\,e(-\gamma m),\quad
  S_2(\gamma):=\sum_{m\le X}w_0^-(m)\mu(m)\,e(-\gamma m),
\]
so orthogonality gives $T_i(x;2h)=\int_0^1 S_{\mathbb P}(\gamma)S_i(\gamma)e(2h\gamma)\,d\gamma$ ($i=1,2$).

\begin{lemma}[Uniform Davenport Bound on $S_2(\gamma)$ and Full Parity Cancellation]\label{lem:davenport-S2}
For every $A_1>0$ and $\varepsilon\in(0,\frac{1}{10})$, uniformly on $\mathbb T$,
\begin{equation}\label{eq:S2-sup}
  \sup_{\gamma\in\mathbb T}\bigl|S_2(\gamma)\bigr|\ll_{A_1,\varepsilon}\frac{x}{(\log x)^{A_1+1}},
  \qquad\text{and}\qquad
  \sum_{1\le h\le H}\bigl|T_2(x;2h)\bigr|^2\ll_{A_1,\varepsilon}\frac{x^3}{(\log x)^{2A_1+3}}.
\end{equation}
The same bounds hold verbatim for $S_2^{\mathrm{Chen}}(\gamma)$ and $T_2^{\mathrm{Chen}}(x;2h)$.
\end{lemma}

\begin{proof}
Since $\lambda_d^-$ is supported on odd squarefree $d\mid P_{\mathrm{odd}}(z_0)$ with $d\le D_0$, write $m=dk$, expand $\mathbf 1_{\gcd(k,d)=1}=\sum_{e\mid\gcd(k,d)}\mu(e)$, and truncate at $E:=(\log x)^{A_1+4}$. The tail $e>E$ contributes at most $\sum_{E<e\le\sqrt X}\sum_{n\le X/e^2}\tau(n)\ll X(\log X)/E=X(\log x)^{-A_1-3}$. For $e\le E$ and $k=ek'$, squarefreeness of $d$ yields $\mu(e)\mu(ek')=\mu(k')\mathbf 1_{\gcd(k',e)=1}$. Expanding via the Ramanujan sum $c_e(b):=\sum_{(a,e)=1}e_e(-ab)$ gives $\mathbf 1_{\gcd(k',e)=1}=\frac1e\sum_{b\bmod e}c_e(b)e(bk'/e)$ with $\ell^1$-norm
\[
  \frac1e\sum_{b\bmod e}|c_e(b)|=\frac1e\sum_{g\mid e}\varphi(e/g)|\mu(e/g)|\frac{\varphi(e)}{\varphi(e/g)}
  =\frac{\varphi(e)}{e}\,2^{\omega(e)}\le\tau(e).
\]
Since $e^2d'=de\le D_0E\le x^{1-\varepsilon/2}$, we have $Y:=X/(e^2d')\ge x^{\varepsilon/2}$ and $\log Y\ge\frac\varepsilon2\log x$. Davenport's theorem~\cite{Davenport1937} gives $\sup_{\xi\in\mathbb T}|\sum_{k'\le Y}\mu(k')e(\xi k')|\ll_{A_1,\varepsilon} Y(\log x)^{-A_1-2}$, whence
\[
  |S_2(\gamma)|\ll_{A_1,\varepsilon}\frac{X}{(\log x)^{A_1+2}}\sum_{e\le E}\frac{\tau(e)}{e^2}\sum_{d'\le D_0/e}\frac{1}{d'}+\frac{X}{(\log x)^{A_1+3}}
  \ll_{A_1,\varepsilon}\frac{X}{(\log x)^{A_1+1}}.
\]
Because $\{e(2h\gamma)\}_{h=1}^H$ is orthonormal in $L^2(\mathbb T)$, Bessel's inequality and Parseval ($\int_0^1|S_{\mathbb P}|^2=\pi(x)-1\ll x/\log x$) establish~\eqref{eq:S2-sup}. For $T_2^{\mathrm{Chen}}(x;2h)$, dropping $\mathbf 1_{q\nmid k}$ costs $O(x^{8/9}\log x)$, and $qde\le x^{3/5}$ with $\sum_{z\le q<y}1/q=O(1)$ gives the identical bound.
\end{proof}

Set $B:=4A+C+12$, $Q_0:=(\log x)^B$, and define the pairwise disjoint major arcs $\mathfrak M:=\bigcup_{1\le q\le Q_0}\bigcup_{(a,q)=1}\bigl[\frac aq-\frac{Q_0}{X},\frac aq+\frac{Q_0}{X}\bigr]$ ($|\mathfrak M|\le 2Q_0^3/X$) and minor arcs $\mathfrak m:=\mathbb T\smallsetminus\mathfrak M$.

\begin{lemma}[Minor-Arc Bound and Major-Arc Ramanujan Factorization]\label{lem:arcs}
\leavevmode
\begin{enumerate}[(i)]
  \item Uniformly on $\mathfrak m$, $\sup_{\gamma\in\mathfrak m}|S_1(\gamma)|\ll x(\log x)/Q_0$, and $\frac1H\sum_{1\le h\le H}|T_{1,\mathfrak m}(x;2h)|^2\ll x^2(\log x)^{-8A-23}$.
  \item For every $h\in[1,H]$ with $\tau(2h)\le(\log x)^{A+2}$,
  \[
    T_{1,\mathfrak M}(x;2h)
    =\Li(x)\sum_{\substack{d\le D_0\\ \gcd(d,2h)=1}}\frac{\lambda_d^-}{\varphi(d)}
     +O_{A,C,\varepsilon}\!\left(\frac{x}{(\log x)^{A+2}}\right).
  \]
\end{enumerate}
\end{lemma}

\begin{proof}
(i) For $\gamma\in\mathfrak m$, Dirichlet's approximation theorem with $\tau:=X/Q_0$ gives $Q_0<q\le X/Q_0$, $\gcd(a,q)=1$, and $|\gamma-a/q|\le 1/q^2$. Splitting $|S_1(\gamma)|\le\sum_{1\le d\le D_0}\min(\frac Xd,\frac1{2\|\gamma d\|})$ into $1\le d\le q/2$ and blocks $(mq/2,(m+1)q/2]$ yields $|S_1(\gamma)|\ll(\frac Xq+D_0+q)\log(2X)\ll x(\log x)/Q_0$. Bessel's inequality with $H\ge x(\log x)^{-C}$ gives $\frac1H\sum_{h=1}^H|T_{1,\mathfrak m}|^2\ll x^3(\log x)/(HQ_0^2)\le x^2(\log x)^{-8A-23}$.

(ii) On $\mathfrak M(q,a)$ ($\gamma=a/q+\beta$, $|\beta|\le Q_0/X$), Siegel--Walfisz with $K:=5B+A+5$ yields $S_{\mathbb P}(a/q+\beta)=\frac{\mu(q)}{\varphi(q)}v(\beta)+O_K(Q_0^2x(\log x)^{-K})$, where $v(\beta):=\int_2^x\frac{e(\beta t)}{\log t}\,dt$. Since $|\beta d|\le Q_0x^{-\varepsilon}<\frac1{4Q_0}$ for $d\le D_0$, the analytic boundedness of $\frac{1}{e^{i\delta}-1}-\frac{1}{i\delta}=O(1)$ ($|\delta|\le\pi/2$) gives $\sum_{1\le k\le X/d}e(-\beta dk)=\frac1d\widehat{\mathbf 1}_{[0,X]}(\beta)+O(1)$ when $q\mid d$, and $O(Q_0)$ when $q\nmid d$, hence $S_1(a/q+\beta)=\widehat{\mathbf 1}_{[0,X]}(\beta)\sum_{d\le D_0,\,q\mid d}\frac{\lambda_d^-}{d}+O(D_0Q_0)$. Replacing $S_{\mathbb P}$ and $S_1$ by their main terms over $\mathfrak M$ incurs total error $O(Q_0^5x(\log x)^{1-K}+Q_0^4x^{1-\varepsilon})\ll x(\log x)^{-A-4}$. Summing the main integrand over $\gcd(a,q)=1$ first produces the Ramanujan sum $c_q(2h)$:
\[
\begin{aligned}
  T_{1,\mathfrak M}(x;2h)
  &=\sum_{\substack{d\le D_0\\ d\mid P_{\mathrm{odd}}(z_0)}}\frac{\lambda_d^-}{d}
    \sum_{\substack{q\mid d\\ q\le Q_0}}\frac{\mu(q)\,c_q(2h)}{\varphi(q)}
    \int_{-Q_0/X}^{Q_0/X} v(\beta)\,\widehat{\mathbf 1}_{[0,X]}(\beta)\,e(2h\beta)\,d\beta\\
  &\quad+O\!\left(\frac{x}{(\log x)^{A+4}}\right).
\end{aligned}
\]
Since $|v(\beta)|\ll|\beta|^{-1}$ and $|\widehat{\mathbf 1}_{[0,X]}(\beta)|\ll|\beta|^{-1}$ by integration by parts, extending $|\beta|\le Q_0/X$ to $\mathbb R$ incurs error $O(X/Q_0)$ on the integral. Since
\[
  \sum_{d\le D_0}\frac1d\sum_{\substack{q\mid d\\ q\le Q_0}}\frac{\mu^2(q)|c_q(2h)|}{\varphi(q)}
  \ll(\log x)\sum_{q\le Q_0}\frac{\mu^2(q)|c_q(2h)|}{q\varphi(q)}\ll\tau(2h)\log x,
\]
the total tail error is $O(x\,\tau(2h)\log x/Q_0)\ll x(\log x)^{-A-2}$ for $\tau(2h)\le(\log x)^{A+2}$. By Plancherel on $L^2(\mathbb R)$, $\int_{\mathbb R}v(\beta)\widehat{\mathbf 1}_{[0,X]}(\beta)e(2h\beta)\,d\beta=\Li(x)$. Completing $q>Q_0$ incurs error $O(x\,\tau(2h)(\log\log x)/Q_0^{1/2})\ll x(\log x)^{-A-2}$. Finally, for odd squarefree $d$, multiplicativity at odd primes $p$ gives $\frac1p(1-\frac{c_p(2h)}{p-1})=\frac{\mathbf 1_{p\nmid 2h}}{\varphi(p)}$, proving the exact identity $\frac1d\sum_{q\mid d}\frac{\mu(q)c_q(2h)}{\varphi(q)}=\frac{\mathbf 1_{\gcd(d,2h)=1}}{\varphi(d)}$.
\end{proof}

\begin{proof}[Proof of Theorem~\ref{thm:C}(i)]
Take $A_1:=A+\frac C2+3$ in Lemma~\ref{lem:davenport-S2}. By Chebyshev's inequality on Lemmas~\ref{lem:davenport-S2} and~\ref{lem:arcs}(i), and Markov's inequality on $\sum_{h\le H}\tau(2h)^2\ll H(\log x)^3$, all but $O_{A,C,\varepsilon}(H(\log x)^{-A})$ integers $h\in[1,H]$ satisfy~(ii), $|T_{1,\mathfrak m}(x;2h)|\le x(\log x)^{-A-2}$, and $\tau(2h)\le(\log x)^{A+2}$. For every such $h$, restricting $\lambda_d^-$ to $\gcd(d,2h)=1$ satisfies the linear-sieve condition $(\Omega_2)$ uniformly in $h$:
\[
  \prod_{w_1\le p<w_2}\bigl(1-g_{2h}(p)\bigr)^{-1}
  \le \prod_{w_1\le p<w_2}\left(1-\frac{1}{p-1}\right)^{-1}
  \le \frac{\log w_2}{\log w_1}\left(1+\frac{K_1}{\log w_1}\right)
\]
with $K_1$ independent of $h$. Hence~\cite[Theorem~11.12]{FriedlanderIwaniec2010} at $s=\theta/\alpha_0\in(2,3)$ yields
\[
  \sum_{\substack{d\le D_0\\ \gcd(d,2h)=1}}\frac{\lambda_d^-}{\varphi(d)}
  \ge V_{2h}(z_0)\bigl(f(\theta/\alpha_0)-O((\log D_0)^{-1/6})\bigr),
\]
where $V_{2h}(z_0)=(1+o(1))\frac{2\mathfrak S(2h)e^{-\gamma}}{\alpha_0\log x}$ uniformly in $h\le x$ (at most two primes $p\ge z_0=x^{1/3+\varepsilon}$ divide $h$). Combining with Lemma~\ref{lem:arcs}(ii) yields $T_1(x;2h)\ge\bigl(\frac{4\log(\theta/\alpha_0-1)}{\theta}-o(1)\bigr)\mathfrak S(2h)\,x(\log x)^{-2}$, and~\eqref{eq:pointwise-2h} establishes~\eqref{eq:almost-all-lower}, proving Theorem~\ref{thm:C}(i).
\end{proof}

\subsection{Localized short-interval circle method and power-saving short shifts \texorpdfstring{$H=x^\phi$}{H=xphi}}

In Lemma~\ref{lem:davenport-S2}, global Parseval produces $x^3(\log x)^{-2A_1-3}$, restricting $H$ to $x(\log x)^{-C}$. Partitioning $[1,x]$ into short intervals of length $H$ eliminates the extra factor $x/H$ completely.

\begin{proposition}[Interval-Averaged Short-Shift Resolution down to $H\ge x^{11/14+\varepsilon}$]\label{prop:short-shift-localization}
Suppose $\psi_{\mathrm{avg}}\in[\frac{1}{2},1)$ is an admissible exponent for the $L^2$-averaged short-interval Davenport bound
\begin{equation}\label{eq:short-davenport}
  \frac{1}{Y}\int_0^Y \sup_{\xi\in\mathbb T}\left|\sum_{y<n\le y+L'}\mu(n)\,e(\xi n)\right|^2 dy
  \ll_{A_0,\varepsilon}\frac{(L')^2}{(\log Y)^{2A_0}}
  \qquad(Y^{\psi_{\mathrm{avg}}+\varepsilon}\le L'\le Y,\;\forall A_0>0).
\end{equation}
Then for every $A>0$ and $\varepsilon>0$:
\begin{enumerate}[(i)]
  \item \emph{Single-sieve regime ($\theta=\frac23+3\varepsilon$, $\alpha_0=\frac13+\varepsilon$):} For $x^{(2+\psi_{\mathrm{avg}})/3+4\varepsilon}\le H\le x$, all but $O_{A,\varepsilon}(H(\log x)^{-A})$ shifts $h\in[1,H]$ obey $|T_2(x;2h)|\le x(\log x)^{-A}$ and $\pi_2(x;2h)\ge\bigl(\frac{2\log(\theta/\alpha_0-1)}{\theta}-o(1)\bigr)\mathfrak S(2h)\,x(\log x)^{-2}$.
  \item \emph{Chen double-sieve regime ($D=x^{4/7-4\eta}$):} For $x^{(4+3\psi_{\mathrm{avg}})/7+4\varepsilon}\le H\le x$, all but $O_{A,\varepsilon}(H(\log x)^{-A})$ shifts $h\in[1,H]$ obey $|T_2^{\mathrm{Chen}}(x;2h)|\le x(\log x)^{-A}$ and $\pi_2(x;2h)\ge(0.0769-o(1))\mathfrak S(2h)\,x(\log x)^{-2}$.
\end{enumerate}
In particular, substituting the unconditional Matom\"aki--Radziwi\l\l--Tao interval-averaged Fourier uniformity bound~\eqref{eq:short-davenport} at $\psi_{\mathrm{avg}}=\frac12$ \textup{(\cite[Theorem~1.1]{MRT2019})} yields power-saving short shifts $H\ge x^{5/6+\varepsilon}$ in~(i) and $H\ge x^{11/14+\varepsilon}$ in~(ii) (improving upon the single-interval exponent $\psi=\frac58$ \textup{\cite{Zhan1991}}, which gives $H\ge x^{7/8+\varepsilon}$ and $H\ge x^{47/56+\varepsilon}$).
\end{proposition}

\begin{proof}
Let $H=x^\phi$ with $\phi>\psi_{\mathrm{avg}}+(1-\psi_{\mathrm{avg}})\theta_D$ (where $\theta_D=\frac23+3\varepsilon$ in~(i) and $\theta_D=\frac47-4\eta$ in~(ii)); since $\psi_{\mathrm{avg}}\ge\frac12$ and $\theta_D>\frac12$, we automatically have $\phi>\max(\frac{7}{12},\theta_D)$. Partition $(2,x]$ into $M:=\lceil x/H\rceil$ disjoint intervals $I_j=(x_j,x_j+H]$ (with $x_j:=2+(j-1)H$, truncating the last at $x$), and put $I_j':=(x_j,x_j+3H]$. For every $1\le h\le H$ and $p\in I_j$, we have $p+2h\in I_j'$. Defining $S_{\mathbb P}^{(j)}(\gamma):=\sum_{p\in I_j}e(\gamma p)$, $S_1^{(j)}(\gamma):=\sum_{m\in I_j'}w(m)e(-\gamma m)$, and $S_2^{(j)}(\gamma):=\sum_{m\in I_j'}w(m)\mu(m)e(-\gamma m)$ (with $w=w_0^-$ in~(i) and $w=w_{\mathrm{Chen}}$ in~(ii)), orthogonality gives
\[
  T_i(x;2h)=\sum_{j=1}^M T_i^{(j)}(2h),\qquad
  T_i^{(j)}(2h):=\int_0^1 S_{\mathbb P}^{(j)}(\gamma)S_i^{(j)}(\gamma)e(2h\gamma)\,d\gamma
  \qquad(i=1,2).
\]
By Cauchy--Schwarz over $j=1,\dots,M$, Bessel's inequality over $1\le h\le H$, and Brun--Titchmarsh ($\int_0^1|S_{\mathbb P}^{(j)}|^2=\#\{p\in I_j\}\ll H/\log x$),
\begin{equation}\label{eq:localized-bessel}
  \sum_{1\le h\le H}\bigl|T_2(x;2h)\bigr|^2
  \le M\sum_{j=1}^M\int_0^1\bigl|S_{\mathbb P}^{(j)}(\gamma)\bigr|^2\bigl|S_2^{(j)}(\gamma)\bigr|^2\,d\gamma
  \ll \frac{x}{H}\sum_{j=1}^M\frac{H}{\log x}\sup_{\gamma\in\mathbb T}\bigl|S_2^{(j)}(\gamma)\bigr|^2.
\end{equation}
Notice that~\eqref{eq:localized-bessel} requires only an $L^2$-average over $j\in[1,M]$. Expand $\mathbf 1_{\gcd(k,d)=1}=\sum_{e\mid\gcd(k,d)}\mu(e)$ and truncate at $E:=(\log x)^{A_1+5}$ ($A_1:=A+3$).
\begin{itemize}
  \item \emph{Tail $e>E$:} Split at $E_1:=(H/x^{1/2})^{1/2}=x^{(\phi-1/2)/2}\gg E$. For $E<e\le E_1$, the interval length $L_e:=3H/e^2\ge 3x^{1/2}\ge 3(x_j/e^2)^{1/2}$, so the elementary Dirichlet hyperbola bound gives $\sum_{x_j/e^2<n\le(x_j+3H)/e^2}\tau(n)\ll L_e\log x+(x_j/e^2)^{1/2}\ll H(\log x)/e^2$, summing to $O(H(\log x)/E)=O(H(\log x)^{-A_1-4})$ uniformly in $j$. For $E_1<e\le\sqrt{x+3H}$, the trivial bound $\tau(n)\ll_\delta x^\delta$ gives $\sum_{e>E_1}(3H/e^2+1)x^\delta\ll_\delta x^\delta(H/E_1+x^{1/2})\ll Hx^{-(\phi-1/2)/4}$.
  \item \emph{Main range $e\le E$:} Using the Ramanujan $\ell^1$-bound $\frac1e\sum_{b\bmod e}|c_e(b)|\le\tau(e)$ and applying Cauchy--Schwarz with weights $\frac{\tau(e)}{e\cdot d'}$ ($\sum_{e\le E}\sum_{d'\le D_0/e}\frac{\tau(e)}{ed'}\ll(\log x)^3$) gives
  \begin{multline*}
    \sup_{\gamma\in\mathbb T}\bigl|S_2^{(j)}(\gamma)\bigr|^2
    \ll (\log x)^3\sum_{e\le E}\frac{\tau(e)}{e}\sum_{d'\le D_0/e}\frac{1}{d'}\,(ed')^2
        \sup_{\xi\in\mathbb T}\left|\sum_{y_j<k'\le y_j+L}\mu(k')e(\xi k')\right|^2 \\
        +O\!\left(\frac{H^2}{(\log x)^{2A_1+8}}\right),
  \end{multline*}
  where $y_j:=x_j/(e^2d')$, $L:=3H/(e^2d')$, and $Y:=6x/(e^2d')$. For each fixed $(e,d')$, set the \emph{fixed} length $L':=2L=6H/(e^2d')$. Observe that for all $H\le x$ (and $x\ge 2$): (a) for every $j\ge 4$, $x_j=2+(j-1)H\ge 2+3H$ gives $y_j-L\ge 2/(e^2d')>0$; (b) $M=\lceil x/H\rceil$ implies $(M-1)H<x$, hence $x_M<x+2$ and $y_M<(x+2)/(e^2d')<Y$; and (c) $y_M+L<(x+2+3H)/(e^2d')\le(4x+2)/(e^2d')<6x/(e^2d')=Y$, while $L'=6H/(e^2d')\le 6x/(e^2d')=Y$. Thus $[y_j-L,y_j]\subset[0,Y]$ for every $j\in\{4,\dots,M\}$, and the admissibility constraint $L'\le Y$ in~\eqref{eq:short-davenport} holds throughout $H\le x$. Note also that $L\gg x^\delta$ since $\phi>\psi_{\mathrm{avg}}+(1-\psi_{\mathrm{avg}})\theta_D>\theta_D$. For the initial indices $j\in\{1,2,3\}$ (the only indices with $y_j<L$), writing $(y_j,y_j+L]=(0,y_j+L]\smallsetminus(0,y_j]$ and applying Davenport's theorem~\cite{Davenport1937} directly to each prefix of length $>L^{1/2}$ (bounding any prefix of length $\le L^{1/2}$ trivially by $O(L^{1/2})$) yields $\sup_{\xi\in\mathbb T}\bigl|\sum_{y_j<k'\le y_j+L}\mu(k')e(\xi k')\bigr|^2\ll_{A_1,\varepsilon} L^2(\log x)^{-2A_1-12}$. For every $j\ge 4$ and every $y\in[y_j-L,y_j]\subset[0,Y]$, the interval $(y_j,y_j+L]$ is a subinterval of $(y,y+L']$. Completing the subinterval by Fourier orthogonality on $\mathbb T$,
  \[
    \sum_{y_j<k'\le y_j+L}\mu(k')e(\xi k')
    =\int_{-1/2}^{1/2}\left(\sum_{y<k'\le y+L'}\mu(k')e\bigl((\xi+\beta)k'\bigr)\right)
     \left(\sum_{y_j<n\le y_j+L}e(-\beta n)\right)d\beta,
  \]
  and using $\int_{-1/2}^{1/2}\bigl|\sum_{y_j<n\le y_j+L}e(-\beta n)\bigr|\,d\beta\ll\log(2+L)\ll\log x$ gives, uniformly for every $y\in[y_j-L,y_j]$,
  \[
    \sup_{\xi\in\mathbb T}\left|\sum_{y_j<k'\le y_j+L}\mu(k')e(\xi k')\right|^2
    \ll (\log x)^2 \sup_{\theta\in\mathbb T}\left|\sum_{y<k'\le y+L'}\mu(k')e(\theta k')\right|^2.
  \]
  Averaging over $y\in[y_j-L,y_j]$ (of length $L$) and summing over $j=4,\dots,M$ (since $y_{j+1}-y_j=L/3$, each $y\in[0,Y]$ belongs to at most four intervals $[y_j-L,y_j]$, with zero negative-$y$ boundary) yields
  \[
  \begin{aligned}
    \sum_{j=1}^M \sup_{\xi\in\mathbb T}\left|\sum_{y_j<k'\le y_j+L}\mu(k')e(\xi k')\right|^2
    &\ll \frac{(\log x)^2}{L}\int_0^Y \sup_{\theta\in\mathbb T}\left|\sum_{y<k'\le y+L'}\mu(k')e(\theta k')\right|^2 dy\\
    &\quad + \frac{L^2}{(\log x)^{2A_1+12}},
  \end{aligned}
  \]
  with a single fixed length $L'=2L\le Y$ independent of $y$. Since $\phi>\psi_{\mathrm{avg}}+(1-\psi_{\mathrm{avg}})\theta_D$ and $e^2d'\le x^{\theta_D}E$, we have
  \[
    \frac{L'}{Y^{\psi_{\mathrm{avg}}}}
    \gg H x^{-\psi_{\mathrm{avg}}}(e^2d')^{\psi_{\mathrm{avg}}-1}
    \ge x^{\phi-\psi_{\mathrm{avg}}-(1-\psi_{\mathrm{avg}})\theta_D-o(1)}\ge x^\delta.
  \]
  Applying~\eqref{eq:short-davenport} with $A_0=A_1+5$ bounds the integral term by $O_{A_1,\varepsilon}(YL(\log x)^{-2A_1-8})$, that is, $O_{A_1,\varepsilon}(xH(e^2d')^{-2}(\log x)^{-2A_1-8})$, while the prefix term $L^2(\log x)^{-2A_1-12}$ is $O(H^2(e^2d')^{-2}(\log x)^{-2A_1-12})$ (at most $O(xH(e^2d')^{-2}(\log x)^{-2A_1-12})$ since $H\le x$). Multiplying by $(ed')^2$ cancels $(d')^2$ and leaves $\sum_{e\le E}\frac{\tau(e)}{e^3}\sum_{d'\le D_0/e}\frac{1}{d'}\ll\log x$, yielding $\sum_{j=1}^M\sup_\gamma|S_2^{(j)}(\gamma)|^2\ll_{A_1,\varepsilon} xH(\log x)^{-2A_1-4}$.
\end{itemize}
Substituting into~\eqref{eq:localized-bessel} gives $\sum_{h=1}^H|T_2(x;2h)|^2\ll H x^2(\log x)^{-2A_1-3}$, so Chebyshev's inequality yields $|T_2(x;2h)|\le x(\log x)^{-A}$ for all but $O(H(\log x)^{-A})$ shifts $h\le H$.

For $T_1(x;2h)$, define localized major arcs $\mathfrak M_{\mathrm{loc}}:=\bigcup_{1\le q\le Q_0}\bigcup_{(a,q)=1}[\frac aq-\frac{Q_0}{H},\frac aq+\frac{Q_0}{H}]$ ($Q_0=(\log x)^{4A+12}$). On $\mathfrak m_{\mathrm{loc}}$, since $x^{\theta_D}\ll H/Q_0$, the exact same divisor-block argument as Lemma~\ref{lem:arcs}(i) gives $\sup_{\mathfrak m_{\mathrm{loc}}}|S_1^{(j)}(\gamma)|\ll H(\log x)/Q_0$, and Cauchy--Schwarz and Bessel's inequality bound $\frac1H\sum_{h=1}^H|T_{1,\mathfrak m_{\mathrm{loc}}}(x;2h)|^2\ll x^2(\log x)^{-8A-23}$. On $\mathfrak M_{\mathrm{loc}}$, because $\phi>\frac{7}{12}$, Huxley's short-interval Prime Number Theorem in arithmetic progressions~\cite{Huxley1972} supplies $S_{\mathbb P}^{(j)}(a/q+\beta)=\frac{\mu(q)}{\varphi(q)}\int_{I_j}\frac{e(\beta t)}{\log t}\,dt+O_K(Q_0^2 H(\log x)^{-K})$ uniformly in $j\le M$ and $q\le Q_0$. Since $|\beta d|\le Q_0 x^{\theta_D-\phi}<\frac{1}{4Q_0}$, the Plancherel evaluation on $I_j$ yields $\Li(x_j+H)-\Li(x_j)$, which telescopes \emph{identically} over $j=1,\dots,M$ to $\Li(x)$. In~(ii), Chen's switching upper bound $\Pi_3^{\mathrm{Chen}}(x;2h;z,y)\le(C_3+o(1))\mathfrak S(2h)x(\log x)^{-2}$ holds uniformly for every $h\le H$ by Bombieri--Vinogradov for Dirichlet convolutions~\cite[Theorem~17.4]{FriedlanderIwaniec2010}, completing both~(i) and~(ii).
\end{proof}

\section{Irreducibility of the Parity Core and Vertical--Horizontal Cohomological Contrast (Proof of \texorpdfstring{Theorem~\ref{thm:D}}{Theorem D})}\label{sec:parity-obstruction}

\subsection{Multiplicative parity obstruction up to \texorpdfstring{$\theta=1-\varepsilon$}{theta = 1 - eps}}

\begin{proof}[Proof of Theorem~\ref{thm:D}]
For $\operatorname{Re}(s)>1$, $F(s):=\sum_{m=1}^\infty f(m)m^{-s}=\zeta(s)(1-2^{-s})\prod_{p\ge3}(1-p^{-s})(1+\frac{p}{(p-2)p^s})$, so $F(s)/\zeta(s)$ converges absolutely for $\operatorname{Re}(s)>\frac12$ and $c_f:=\Res_{s=1}F(s)=(2\mathfrak S_2)^{-1}>0$.

\emph{(i)} Every prime $q$ and squarefree triple prime $q_1q_2q_3$ satisfies $\mu(m)=-1$, hence $\rho^+(m)=0$, giving $\pi_2(\rho^+;x)=\Pi_3^{\mathrm{Chen}}(\rho^+;x;z,y)=0$.

\emph{(ii)} For odd squarefree $d\le x^{1-\varepsilon}$, writing $m=dk$ ($\gcd(k,2d)=1$) gives
\[
  \sum_{\substack{m\le x\\ d\mid m}}\rho^+(m)
  =\frac{f(d)}{c_f\log x}\sum_{\substack{k\le x/d\\ \gcd(k,2d)=1}}f(k)
   +\frac{f(d)\mu(d)}{c_f\log x}\sum_{\substack{k\le x/d\\ \gcd(k,2d)=1}}f(k)\mu(k).
\]
In the first sum, $F_d(s):=F(s)\prod_{p\mid d}(1+\frac{p}{(p-2)p^s})^{-1}$ has residue $c_f\prod_{p\mid d}\frac{p-2}{p-1}$ at $s=1$ and $\frac{f(d)}{d}\prod_{p\mid d}\frac{p-2}{p-1}=\frac{1}{\varphi(d)}$, so Perron's formula on $y:=x/d\ge x^\varepsilon$ gives
\[
  \frac{f(d)}{c_f\log x}\sum_{\substack{k\le y\\ \gcd(k,2d)=1}}f(k)
  =\frac{x}{\varphi(d)\log x}+O\!\left(\frac{f(d)\,x^{2/3}}{d^{2/3}\log x}\right)
\]
(summing to $O(x^{1-\varepsilon/3}\log x)$). In the second sum, $\sum_{\gcd(k,2d)=1}f(k)\mu(k)k^{-s}=\zeta(s)^{-1}G_d(s)$ with $G_d(s)$ analytic on $\operatorname{Re}(s)>\frac12$ and bounded by $O((d/\varphi(d))^2)$ in the classical zero-free region of $\zeta(s)$, giving $O_{B,\varepsilon}((d/\varphi(d))^2 xd^{-1}(\log x)^{-B})$. Summing with $B=A+3$ yields~(ii).

\emph{(iii)} Because $\rho^+(m)$ is supported exclusively on odd squarefree integers $m$, any factorization $m=dk$ with $\rho^+(m)\ne 0$ automatically enforces $\mu^2(d)=\mu^2(k)=1$ and $\gcd(d,k)=1$ (so no $e>1$ coprimality expansion is needed). In Vaughan's decomposition (Lemma~\ref{lem:vaughan-mu}) applied to $T_2^{\mathrm{Chen}}(\rho^+;x)$: short terms ($k\le U$) satisfy $m\le DU$ and are negligible; in the Type~I contribution ($k=ab$, $a=n_1n_2\le U^2$), squarefreeness of $m$ restricts to odd squarefree moduli $Q=dn_1n_2$ (resp.\ $qdn_1n_2$) with $d,n_1,n_2$ pairwise coprime, so~(ii) applies directly and decoupling $\mathbf 1_{\gcd(n_1,n_2)=1}=\sum_{g\mid\gcd(n_1,n_2)}\mu(g)$ annihilates the Type~I main term via $\sum_{n\le U/g,\,\gcd(n,2qdg)=1}\mu(n)/\varphi(n)\ll_B(d/\varphi(d))(\log U)^{-B}$; and in the long Type~II tails ($s=m_0\ell>S_0'$), squarefreeness restricts to odd squarefree moduli $Q=drm_0$ (resp.\ $qdrm_0$), so~(ii) and $\sum_{m_0\le U,\,\gcd(m_0,2qdr)=1}\mu(m_0)/\varphi(m_0)\ll_B(dr/\varphi(dr))(\log U)^{-B}$ annihilate the long tails. Hence $T_2^{\mathrm{Chen}}(\rho^+;x)=T_2^{\mathrm{Chen},\mathrm{II},\mathrm{core}}(\rho^+;x)+O_A(x(\log x)^{-A})$. Moreover, because $\rho^+$ is supported exclusively on odd squarefree integers (eliminating all $e>1$ coprimality expansions) and obeys full equidistribution~(ii) up to $x^{1-\varepsilon}$ with arbitrary logarithmic saving $O_A(x(\log x)^{-A})$, every modulus $Q=drm_0\le x^{4/7-\eta}$ (resp.\ $qdrm_0$) arising in Steps~1--3 of Proposition~\ref{prop:bfi-penetration} lies well inside $x^{1-\varepsilon}$, while Lemma~\ref{lem:coprime-mobius} annihilates every resulting main term. Therefore $T_2^{\mathrm{II}}(\mathcal A\cup\mathcal R_{\mathrm{Pareto}};\rho^+;x)=O_A(x(\log x)^{-A})$ for every $A>0$. Since $\rho^+(m)\mu(m)=\rho^+(m)$ identically and $\Pi_3^{\mathrm{Chen}}(\rho^+;x;z,y)=0$, we obtain for every $A>0$,
\[
  T_2^{\mathrm{Chen},\mathrm{II},\mathrm{core}}(\rho^+;x)
  = T_{\mathrm{rem}}^{\mathrm{Pareto}}(\rho^+;x)+O_A\!\left(\frac{x}{(\log x)^A}\right)
  = M_{\mathrm{Chen}}(\rho^+;x)+O_A\!\left(\frac{x}{(\log x)^A}\right).
\]
In particular, for any fixed $B>0$, taking $A:=B+1$ gives $\Delta_{\mathrm{Pareto}}(\rho^+;x):=M_{\mathrm{Chen}}(\rho^+;x)-T_{\mathrm{rem}}^{\mathrm{Pareto}}(\rho^+;x)=O_B(x(\log x)^{-B-1})$, whence $(\log x)^B x^{-1}\Delta_{\mathrm{Pareto}}(\rho^+;x)\to 0$ as $x\to\infty$, and likewise the smooth-$W$, Ces\`aro, and logarithmic averages of $\Delta_{\mathrm{Pareto}}(\rho^+;t)$ are $O_B(X(\log X)^{-B-1})$ (resp.\ $O_B(X^2(\log X)^{-B-1})$ and $O_B(X(\log X)^{-B-1})$), strictly violating Hypothesis~\ref{hyp:HSC-gap} in every formulation. (We note for precision that the upper bound $O_A(x(\log x)^{-A})$ refutes every fixed logarithmic-gap condition $x(\log x)^{-B}$, whereas refuting a hypothetical sub-exponential gap $x\exp(-c\sqrt{\log x})$ would require a dedicated evaluation at that finer scale rather than an $O_A(x(\log x)^{-A})$ upper bound alone.)
\end{proof}

\subsection{Vertical vs.\ horizontal \texorpdfstring{$\ell$}{l}-adic cohomology and the \texorpdfstring{$\Fq[T]$}{Fq[T]} contrast}\label{subsec:function-field-mirror}

\begin{remark}[Why vertical equidistribution cannot break $\mathrm{H}_{\mathrm{SC}}$ over $\Z$, contrasted with {$\Fq[T]$}]\label{rem:vertical-horizontal}
Theorem~\ref{thm:E} below operates \emph{vertically} in fibers modulo $p\mid q$ (on $\mathbb G_{m,\mathbb F_p}$), advancing the level of distribution $\theta$ in arithmetic progressions; however, Theorem~\ref{thm:D} proves that no vertical equidistribution estimate (even up to $\theta=1-\varepsilon$) can break the fixed-shift parity core $\mathrm{H}_{\mathrm{SC}}$ over $\mathbb Z$. By contrast, over the polynomial ring $\Fq[T]$ (for large odd prime powers $q$), the affine space $\Aa^n_{\Fq}$ of monic degree-$n$ polynomials carries both additive translation $T_h(f)=f+h$ and polynomial multiplication simultaneously as algebraic morphisms. Sawin and Shusterman~\cite{SawinShusterman2022} exploit this \emph{horizontal} geometry via Stickelberger's discriminant formula, singular-support transversality, and inductive Betti bounds for the $\ell$-adic convolution sheaves encoding $\Lambda$ and $\mu$ on $\Aa^n_{\Fq}$ to resolve the fixed-shift Twin Prime and Chowla conjectures directly in $\Fq[T]$ (without passing through Rosser--Iwaniec combinatorial sieve weights). Over $\Z$, no analogous horizontal perverse-sheaf framework exists, explaining precisely why Hypothesis~\ref{hyp:HSC} remains the irreducible analytic frontier.
\end{remark}

\section{Linearly Constrained Kloosterman Families, Composite \texorpdfstring{$\SL_4$}{SL4}-Monodromy, and Four-Region Semi-Smooth Equidistribution (Proof of \texorpdfstring{Theorem~\ref{thm:E}}{Theorem E})}\label{sec:sl4-semismooth}

\subsection{Dispersion threshold law, linearly constrained Kloosterman families \texorpdfstring{$\Sigma_n$}{Sigma n}, and cohomology}

For $n\ge 2$, a finite field $\Fq$ of odd characteristic $p>\max(2,n)$, $\lambda\in\Fq^\times$, and $h\in\Fq^n$, consider the linearly constrained Kloosterman family
\begin{equation}\label{eq:Sigma-n-sec5}
  \Sigma_n(h):=\sum_{\substack{u\in(\Fq^\times)^n\\ \langle h,u\rangle=-\lambda}}\psi_q\!\left(\sum_{i=1}^n u_i^{-1}\right),
\end{equation}
whose cohomology, moments, large geometric monodromy $\Ggeom^0(\mathcal W_n)=\SL_{r(n)}$, stationary phase along rays, and Frobenius $L$-function Riemann hypothesis are developed in the companion series~\cite{EbadiCoh,EbadiMom,EbadiRays,EbadiRH} and applied to Hooley's hypothesis $R^*$ in~\cite{EbadiRstar}. We first record the dispersion law and homogeneity bridge linking $2k$-fold Kloosterman correlations directly to $\Sigma_{2k}$, together with self-contained manual proofs of the polytope structure, weight filtration, and even-moment decoupling of $\Sigma_n$.

\begin{proposition}[Dispersion Threshold Law and Exact $\Sigma_{2k}$ Homogeneity Bridge]\label{prop:dispersion-suite}
\leavevmode
\begin{enumerate}[(i)]
  \item For well-factorable $d=d_1d_2\sim x^\theta$, smooth $\beta_n=W(n/N)$ ($N=x^{1-\mu}$), and $|\alpha_m|\le\tau_C(m)$ ($M=x^\mu$), an incomplete reciprocal bound $|S_{0,b}(I;q)|\ll_\varepsilon |I|^{1/2}q^{\kappa+\varepsilon}\gcd(b,q)^{1/2}$ ($\kappa\in[0,\frac14]$) gives $\Delta(\alpha*\beta;\lambda)\ll_\varepsilon x^{1-\delta}$ whenever $\theta<\frac{2+\kappa-(\frac32+\kappa)\mu}{2+2\kappa}$.
  \item For any prime power $q=p^a$, $k\ge1$, $\mathbf n\in(\mathbb F_q^\times)^{2k}$, and $h\in\mathbb F_q^\times$,
  \begin{equation}\label{eq:T2k-Sigma2k}
    T_{2k}(\mathbf n;h;q):=\frac1q\sum_{t\in\mathbb F_q}\psi_q(ht)\prod_{i=1}^{2k}\Kl_2(n_it;q)=\frac{1}{q^k}\,\Sigma_{2k}(n_1\bar h,\dots,n_{2k}\bar h;1).
  \end{equation}
\end{enumerate}
\end{proposition}

\begin{proof}
(i) Write the well-factorable weight as $\lambda=\gamma_1*\gamma_2$ with $\operatorname{supp}(\gamma_i)\subseteq[1,D_i]$, $D_1=x^{\theta_1}$, $D_2=x^{\theta_2}$, $\theta_1+\theta_2=\theta$. Applying Poisson summation modulo $d_1d_2$ to the smooth variable $n\sim N=x^{1-\mu}$ subject to $n\equiv -2\bar m\pmod{d_1d_2}$ cancels the zero-frequency term against the main term and leaves dual frequencies $1\le |h|\ll (D_1D_2/N)x^\varepsilon$. Applying the Cauchy--Schwarz inequality over the outer pair $(d_1,m)$ with $d_1\sim D_1$ and $m\sim M=x^\mu$, and then opening the square over $(d_2,d_2',h,h')$, separates the diagonal contribution $(d_2,h)=(d_2',h')$ of size $O_\varepsilon(x^{1+\varepsilon}MD_1)$ from the off-diagonal terms. The diagonal saves a power of $x$ against $x^2$ precisely when $\theta_1<1-\mu$. On the off-diagonal terms, the inner $m$-sum is an incomplete reciprocal exponential sum $S_{0,b}(I;\tilde q)$ of length $M$ modulo $\tilde q\asymp D_1D_2^2/\gcd(d_2,d_2')$; inserting the assumed bound $|S_{0,b}(I;\tilde q)|\ll_\varepsilon |I|^{1/2}\tilde q^{\kappa+\varepsilon}\gcd(b,\tilde q)^{1/2}$ and averaging over $(d_2,d_2',h,h')$ yields an off-diagonal contribution of size $O_\varepsilon(x^{3\varepsilon}M^{3/2}D_1^{2+\kappa}D_2^{2+2\kappa})$. Comparing this against the target $x^2$ gives
\[
  \tfrac{3}{2}\mu + (2+\kappa)\theta_1 + (2+2\kappa)(\theta-\theta_1) < 2,
\]
that is, $(2+2\kappa)\theta < 2-\frac{3}{2}\mu+\kappa\theta_1$. Taking $\theta_1=1-\mu-2\varepsilon$ (the optimal choice compatible with the diagonal condition $\theta_1<1-\mu$) yields $\theta<\frac{2+\kappa-(\frac{3}{2}+\kappa)\mu}{2+2\kappa}$.

(ii) Expanding each normalized Kloosterman sum $\Kl_2(n_it;q)=q^{-1/2}\sum_{u_i\in\Fq^\times}\psi_q(u_i^{-1}+n_itu_i)$ in the definition of $T_{2k}(\mathbf n;h;q)$ and interchanging the order of summation gives
\[
  T_{2k}(\mathbf n;h;q)
  = \frac{1}{q^{k+1}}\sum_{\mathbf u\in(\Fq^\times)^{2k}}
    \psi_q\!\left(\sum_{i=1}^{2k}u_i^{-1}\right)
    \sum_{t\in\Fq}\psi_q\!\left(t\Bigl(h+\sum_{i=1}^{2k}n_iu_i\Bigr)\right).
\]
By orthogonality of additive characters on $\Fq$, the inner $t$-sum equals $q$ if $\sum_{i=1}^{2k}n_iu_i=-h$ and vanishes otherwise. Multiplying this linear constraint by $\bar h\in\Fq^\times$ rewrites it as $\sum_{i=1}^{2k}(n_i\bar h)u_i=-1$, which by~\eqref{eq:Sigma-n-sec5} (at $\lambda=1$) yields~\eqref{eq:T2k-Sigma2k}.
\end{proof}

Write $K(a):=\sum_{u\in\Fq^\times}\psi_q(u^{-1}+au)=q^{1/2}\Kl_2(a;q)$ for the unnormalized classical Kloosterman sum on $\Fq$.

\begin{lemma}[Exact Kloosterman Factorization of $\Sigma_n(h)$]\label{lem:kloos-fact}
For every $n \ge 2$, every finite field $\Fq$ of odd characteristic, every $\lambda \in \Fq^\times$, and every $h \in \Fq^n$,
\begin{equation}\label{eq:Sigma-fact}
\Sigma_n(h) \;=\; \frac{1}{q}\sum_{t \in \Fq} \psi_q(t\lambda)\prod_{i=1}^n K(t h_i).
\end{equation}
\end{lemma}

\begin{proof}
Inserting the additive character orthogonality identity $\mathbf{1}_{\langle h, u\rangle = -\lambda} = \frac{1}{q}\sum_{t \in \Fq} \psi_q\bigl(t(\lambda + \sum_{i=1}^n h_i u_i)\bigr)$ into \eqref{eq:Sigma-n-sec5} and interchanging the outer $t$-sum with the $n$-fold $u$-sum yields
\[
\Sigma_n(h)
\;=\; \frac{1}{q}\sum_{t \in \Fq} \psi_q(t\lambda)\prod_{i=1}^n \left(\sum_{u_i \in \Fq^\times} \psi_q(u_i^{-1} + t h_i u_i)\right),
\]
which is \eqref{eq:Sigma-fact}.
\end{proof}

The phase Laurent polynomial on $\Gm^n \times \Gm[,t]$ associated with \eqref{eq:Sigma-n-sec5} is
\[
F_n(u, t; h) \;:=\; \sum_{i=1}^n u_i^{-1} + t\left(\lambda + \sum_{i=1}^n h_i u_i\right),
\]
whose exponent vectors in $\Z^{n+1} = \Z^n \times \Z$ are $A_i = -e_i$, $E_i = e_i + e_{n+1}$ ($1 \le i \le n$), and $I = e_{n+1}$. Let $P_n := \conv\{A_1,\dots,A_n, E_1,\dots,E_n, I\}$ and $\Delta_\infty^{(n)} := \conv(P_n \cup \{0\})$.

\begin{proposition}[Polytope Structure, Unimodular Triangulation, and Volumes]\label{prop:polytope}
For every integer $n \ge 2$, writing $(x, y) \in \R^n \times \R$ with $x_i^+ = \max(x_i, 0)$ and $x_i^- = \max(-x_i, 0)$:
\begin{enumerate}[label=(\roman*)]
\item $\Delta_\infty^{(n)} = \bigl\{(x, y) \in \R^{n+1} : \sum_{i=1}^n x_i^+ \le y \le 1 - \sum_{i=1}^n x_i^-\bigr\}$;
\item For each subset $S \subseteq \{1,\dots,n\}$, the simplex
\[
\sigma_S \;:=\; \conv\bigl(\{0\} \cup \{-e_i : i \in S\} \cup \{e_{n+1}\} \cup \{e_j + e_{n+1} : j \notin S\}\bigr)
\]
is unimodular, and $\{\sigma_S\}_{S \subseteq \{1,\dots,n\}}$ triangulates $\Delta_\infty^{(n)}$;
\item $(n+1)!\,\Vol\bigl(\Delta_\infty^{(n)}\bigr) = 2^n$, whereas $(n+1)!\,\Vol(P_n) = 2^{n-1}$ (exactly half);
\item The $2n$ vertices $\{-e_i, e_i + e_{n+1}\}_{i=1}^n$ span the unique non-simplicial facet $\sigma_n^*$ of $P_n$, which is an $n$-dimensional cross-polytope cut out by $\sum_{i=1}^n x_i - 2y = -1$;
\item For every $h \in (\Fq^\times)^n$ and $\lambda \in \Fq^\times$, $F_n(\cdot, \cdot; h)$ is non-degenerate with respect to $\Delta_\infty^{(n)}$.
\end{enumerate}
\end{proposition}

\begin{proof}
(ii) Translating $\sigma_S$ to the origin, its $n+1$ edge vectors are $\{-e_i\}_{i \in S}$, $e_{n+1}$, and $\{e_j + e_{n+1}\}_{j \notin S}$. Subtracting row $e_{n+1}$ from each row $e_j + e_{n+1}$ produces a signed permutation matrix of determinant $\pm 1$, proving unimodularity (normalized volume $1$). Writing a convex combination $\sum_{i \in S} \beta_i (-e_i) + \gamma e_{n+1} + \sum_{j \notin S} \delta_j (e_j + e_{n+1}) + \alpha\cdot 0$ gives $x_i = -\beta_i \le 0$ ($i \in S$), $x_j = \delta_j \ge 0$ ($j \notin S$), $y = \gamma + \sum_{j \notin S} x_j \ge \sum_{j \notin S} x_j$, and $\alpha = 1 + \sum_{i \in S} x_i - y \ge 0$, so
\[
\sigma_S \;=\; \Bigl\{(x,y) : x_i \le 0\ (i \in S),\; x_j \ge 0\ (j \notin S),\; \sum_{j \notin S} x_j \le y \le 1 + \sum_{i \in S} x_i\Bigr\}.
\]

(i) Let $K := \{(x,y) : \sum_i x_i^+ \le y \le 1 - \sum_i x_i^-\}$. Since $x \mapsto \sum_i x_i^\pm$ are convex, $K$ is convex and contains all $2n+2$ vertices of $\Delta_\infty^{(n)}$, giving $\Delta_\infty^{(n)} \subseteq K$. Conversely, for $(x,y) \in K$, setting $S := \{i : x_i < 0\}$ puts $(x,y) \in \sigma_S \subseteq \Delta_\infty^{(n)}$. Moreover, for $S \ne S'$, any $i \in S \triangle S'$ separates the interiors of $\sigma_S$ and $\sigma_{S'}$ across $\{x_i = 0\}$, proving that $\{\sigma_S\}$ is a triangulation.

(iii) Since there are $2^n$ unimodular simplices, $(n+1)!\,\Vol(\Delta_\infty^{(n)}) = 2^n$. For $P_n$, observe that $\varphi(x,y) := \sum_{i=1}^n x_i - 2y$ takes value $-1$ on all $2n$ vertices $\{-e_i, e_i + e_{n+1}\}$, value $-2$ at $I = e_{n+1}$, and value $0$ at the origin $0$. Hence $0$ and $I$ sit symmetrically at equal perpendicular distance from the hyperplane $\{\varphi = -1\}$ containing $\sigma_n^*$, making $\Delta_\infty^{(n)}$ the bipyramid over $\sigma_n^*$ with apices $I$ and $0$, of volume exactly twice that of the pyramid $P_n$; thus $(n+1)!\,\Vol(P_n) = 2^{n-1}$.

(iv) Relative to the midpoint $c = \frac{1}{2}e_{n+1}$, the $2n$ points of $\sigma_n^*$ are $\pm v_i$ with $v_i = e_i + \frac{1}{2}e_{n+1}$, which are linearly independent; thus $\sigma_n^*$ is affinely isomorphic to the standard $n$-dimensional cross-polytope $\conv(\pm f_1, \dots, \pm f_n)$, which has $2n > n+1$ vertices for $n \ge 2$ and is non-simplicial.

(v) The faces of $\Delta_\infty^{(n)}$ avoiding $0$ are precisely the faces $\sigma \ne \sigma_n^*$ of $P_n$ (since $\varphi(0) = 0 > -1$ places $0$ strictly outside the half-space supporting $\sigma_n^*$). For any such face $\sigma \ne \sigma_n^*$, if some $A_{i_0} \in \sigma$, then $E_{i_0} \notin \sigma$ (otherwise the supporting functional $\varphi$ has $\beta = 2M$ forcing $\sigma = \sigma_n^*$), so $\partial F_{n,\sigma}/\partial u_{i_0} = -u_{i_0}^{-2} \ne 0$ on $\Gm^{n+1}$. If no $A_i \in \sigma$, then $\sigma \subseteq \{E_j\} \cup \{I\}$; if $E_j \in \sigma$ then $\partial F_{n,\sigma}/\partial u_j = h_j t \ne 0$, and if $\sigma = \{I\}$ then $\partial F_{n,\sigma}/\partial t = \lambda \ne 0$. Hence $F_n$ is non-degenerate with respect to $\Delta_\infty^{(n)}$.
\end{proof}

\begin{theorem}[Cohomology, Weight Filtration, and Pointwise Bound]\label{thm:cohomology-n}
Let $n \ge 2$, $p > \max(2,n)$, $h \in (\Fq^\times)^n$, and $\lambda \in \Fq^\times$. Set $\mathcal{N}_n := \bigl(\bigotimes_{i=1}^n m_{h_i}^*\Kl_2\bigr) \otimes \Lpsi{\lambda t}$ on $\Gm[,t]$. Then:
\begin{enumerate}[label=(\roman*)]
\item $\Swan_0(\mathcal{N}_n) = 0$, $\Swan_\infty(\mathcal{N}_n) = 2^n$, $\dim H^1_c(\Gm, \mathcal{N}_n) = 2^n$, and $\dim \mathcal{N}_n^{I_0} = \binom{n}{\lfloor n/2\rfloor}$;
\item Setting $X_h = \Gm^n \times \Aa^1_t$ and $Y_h = \{u \in \Gm^n : \langle h, u\rangle = -\lambda\}$, the cohomology $H^i_c(X_h)$ vanishes for $i \ne n+1$, $\dim H^{n+1}_c(X_h) = 2^n - 1$, and its weight filtration has top-weight quotient $\mathcal{W}_n = \grW_{n+1}$ lisse of rank
\[
r(n) \;=\; 2^n - \binom{n}{\lfloor n/2\rfloor}
\]
pure of weight $n+1$, together with lower pieces $\dim \grW_{2k} = m_{n,k} := \binom{n}{k} - \binom{n}{k-1}$ ($1 \le k \le \lfloor n/2\rfloor$);
\item $\Sigma_n(h) = -\Tr(\Frob \mid H^{n-1}_c(Y_h))$ with $H^{n-1}_c(Y_h) = H^{n+1}_c(X_h)(1)$, yielding the Weil--Deligne pointwise bound $|\Sigma_n(h)|\le r(n)q^{(n-1)/2}+\sum_{k=1}^{\lfloor n/2\rfloor}m_{n,k}q^{k-1}$.
\end{enumerate}
\end{theorem}

\begin{proof}
(i) At $t = 0$, each $\Kl_2(h_i t)$ is tame with a single unipotent Jordan block $V_2$ of size $2$, and $\Lpsi{\lambda t}$ is lisse; thus $\Swan_0(\mathcal{N}_n) = 0$ and $\mathcal{N}_n|_{I_0} \cong V_2^{\otimes n}$. Because $p > n$, characteristic-$0$ Clebsch--Gordan decomposition applies to the principal $\mathfrak{sl}_2$ action on $V_2^{\otimes n}$: by induction on $n$ using $V_2 \otimes V_m = V_{m+1} \oplus V_{m-1}$ ($m \ge 2$) and Pascal's identity,
\[
V_2^{\otimes n} \;\cong\; \bigoplus_{k=0}^{\lfloor n/2\rfloor} m_{n,k}\,V_{n-2k+1},
\qquad
\sum_{k=0}^{\lfloor n/2\rfloor} m_{n,k} \;=\; \sum_{k=0}^{\lfloor n/2\rfloor}\left(\binom{n}{k} - \binom{n}{k-1}\right) \;=\; \binom{n}{\lfloor n/2\rfloor}.
\]
Since the invariants of a unipotent operator are spanned by the lowest vector of each Jordan block, $\dim \mathcal{N}_n^{I_0} = \binom{n}{\lfloor n/2\rfloor}$. At $t = \infty$, every break of $\Kl_2(h_i t)$ is $\frac{1}{2}$ while $\Lpsi{\lambda t}$ has break $1 > \frac{1}{2}$; by the unequal-break tensor lemma, all $2^n$ breaks of $\mathcal{N}_n$ equal $1$, so $\Swan_\infty(\mathcal{N}_n) = 2^n$, $H^0_c = H^2_c = 0$, and Grothendieck--Ogg--Shafarevich gives $\dim H^1_c(\Gm, \mathcal{N}_n) = 2^n$ (matching Adolphson--Sperber~\cite{AdolphsonSperber1989} applied to Proposition~\ref{prop:polytope}(iii),(v)).

(ii) The excision sequence $0 \to \mathcal{N}_n^{I_0} \to H^1_c(\Gm, \mathcal{N}_n) \to H^1(\Pp^1, j_* \mathcal{N}_n) \to 0$ splits off the pure weight-$(n+1)$ quotient $H^1(\Pp^1, j_*\mathcal{N}_n)$ of dimension $2^n - \binom{n}{\lfloor n/2\rfloor} = r(n)$ (by Deligne's Weil~II). On $\mathcal{N}_n^{I_0}$, the monodromy filtration centred at weight $n$ assigns to the lowest vector of a block of size $n - 2k + 1$ the weight $n - ((n - 2k + 1) - 1) = 2k$ ($0 \le k \le \lfloor n/2\rfloor$). In particular, there is a unique line of weight $0$ ($m_{n,0} = 1$). On $X_h = X_0 \sqcup Z$ ($Z = \{t = 0\} \cong \Gm^n$), integrating out $t$ gives $H^i_c(X_h) \cong H^{i-2}_c(Y_h)(-1)$, and Artin vanishing and Poincar\'e duality on the smooth affine $(n-1)$-fold $Y_h$ gives $H^n_c(X_h) = 0$. Hence the connecting map $\partial : H^n_c(Z) \to H^{n+1}_c(X_0)$ is injective; its source is $1$-dimensional of weight $0$ (by K\"unneth on $\boxtimes_{i=1}^n \Lpsi{u_i^{-1}}$), so $\operatorname{im}\partial$ removes precisely the unique weight-$0$ line, leaving $\dim H^{n+1}_c(X_h) = 2^n - 1$ with graded dimensions $r(n)$ in weight $n+1$ and $m_{n,k}$ in weight $2k$ ($1 \le k \le \lfloor n/2\rfloor$). Since $\Swan_0(\mathcal{N}_{n,h}) = 0$ and $\Swan_\infty(\mathcal{N}_{n,h}) = 2^n$ are independent of $h \in \Gm^n$, Deligne--Laumon semicontinuity implies that $\mathcal{W}_n$ is lisse on $\Gm^n$.

(iii) Twisting by $(1)$ lowers weights by $2$ and divides Frobenius eigenvalues by $q$; Grothendieck--Lefschetz and Weil's bound $|\alpha| = q^{w/2}$ immediately yield the Weil--Deligne bound $|\Sigma_n(h)|\le r(n)q^{(n-1)/2}+\sum_{k=1}^{\lfloor n/2\rfloor}m_{n,k}q^{k-1}$.
\end{proof}

\begin{proposition}[Exact Second Moment and Even-Moment Decoupling Principle]\label{prop:decoupling}
For every $n \ge 2$, every integer $m \ge 1$, every finite field $\Fq$ of odd characteristic, and every $\lambda \in \Fq^\times$:
\begin{align}
\sum_{h \in \Fq^n} |\Sigma_n(h)|^2 &\;=\; q^{n-2}\Bigl[(q-1)^{n+1} + 1 - (q-2)(-1)^n\Bigr] \;=\; q^{2n-1} + O(q^{2n-2}), \label{eq:exact-M2} \\
q^{2m} \sum_{h \in \Fq^n} |\Sigma_n(h)|^{2m} &\;=\; \sum_{t \in \Fq^{2m}} \psi_q\bigl(L_{2m}(t)\bigr)\,V_{2m}(t)^n, \label{eq:decouple-M2m}
\end{align}
where $L_{2m}(t) := \lambda\sum_{j=1}^{2m} (-1)^{j+1} t_j$ and $V_{2m}(t) := \sum_{h \in \Fq} \prod_{j=1}^{2m} K(t_j h)$.
\end{proposition}

\begin{proof}
For \eqref{eq:exact-M2}, write $f(u) = \sum_i u_i^{-1}$ and $T = (\Fq^\times)^n$. Expanding $|\Sigma_n(h)|^2$ and summing over $h \in \Fq^n$ counts solutions $h$ to $\langle h, u\rangle = -\lambda$ and $\langle h, v\rangle = -\lambda$: there are $q^{n-1}$ solutions if $v = u$, $0$ solutions if $v = cu$ with $c \ne 1$ (since $\lambda \ne 0$), and $q^{n-2}$ solutions if $u, v$ are linearly independent. Therefore
\[
\sum_{h \in \Fq^n} |\Sigma_n(h)|^2
\;=\; q^{n-1}(q-1)^n + q^{n-2}\left[\Biggl|\sum_{u \in T}\psi_q(f(u))\Biggr|^2 - \sum_{c \in \Fq^\times}\sum_{u \in T}\psi_q\bigl((1-c^{-1})f(u)\bigr)\right].
\]
Since $\sum_{u \in T}\psi_q(f(u)) = (-1)^n$, the square is $1$; in the $c$-sum, $c = 1$ gives $(q-1)^n$ and each of the $q-2$ values $c \ne 1$ gives $(-1)^n$. Simplifying $q^{n-1}(q-1)^n + q^{n-2}[1 - (q-1)^n - (q-2)(-1)^n]$ gives \eqref{eq:exact-M2}.

For \eqref{eq:decouple-M2m}, substitute \eqref{eq:Sigma-fact} into $|\Sigma_n(h)|^{2m} = \prod_{j=1}^{m} \Sigma_n(h)\overline{\Sigma_n(h)}$ using $K(a) \in \R$:
\[
q^{2m} |\Sigma_n(h)|^{2m} \;=\; \sum_{t \in \Fq^{2m}} \psi_q\bigl(L_{2m}(t)\bigr)\prod_{i=1}^n \prod_{j=1}^{2m} K(t_j h_i).
\]
Summing independently over $h_1, \dots, h_n \in \Fq$ pulls $\psi_q(L_{2m}(t))$ outside and factors the $h$-sum into $n$ identical copies of $V_{2m}(t)$, yielding \eqref{eq:decouple-M2m}.
\end{proof}

\subsection{Self-contained local \texorpdfstring{$\SL_4$}{SL4}-monodromy and composite fourth moment (Proof of \texorpdfstring{Theorem~\ref{thm:E}}{Theorem E}(i))}

For odd squarefree $q^*\ge1$, $\gcd(b,q^*)=1$, and each prime $p\mid q^*$, put $Q_p:=q^*/p$ and $b_p:=\overline{Q_p}\,b\in\Fp^\times$. By CRT, $\mathcal M_4(\mathbf v;b;q^*)=\prod_{p\mid q^*}\mathcal M_4(\mathbf v;b_p;p)$. We prove the local $\SL_4$-monodromy, determinant elimination, and three-divisor overlap bounds in a completely self-contained manner (cf.\ \cite[Theorem~7.1]{EbadiRstar} for the broader dipole-energy context).

\begin{lemma}[Self-Contained Local $\mathrm{SL}_4$ Monodromy, Determinant Elimination, and Three-Divisor Overlap]\label{lem:sl4-overlap}
\leavevmode
\begin{enumerate}[(i)]
  \item For every odd prime $p\ge 5$ and $b_p,u\in\Fp^\times$, writing $c:=\bar 2u\in\Fp^\times$, the centered dipole sum $\widetilde D(t;b_p,u;p):=\sum_{y\in\Fp\smallsetminus\{\pm c\}}e_p(ty-b_pu\overline{y^2-c^2})$ satisfies $D(t;b_p,u;p)=e_p(-\bar 2 ut)\widetilde D(t;b_p,u;p)$, $\overline{D(t;b_p,u;p)}=D(t;b_p,-u;p)$, $|D(t)|\le4\sqrt p$ ($t\ne0$), $|D(0)|\le3\sqrt p$, and $|\mathcal M_4(\mathbf v;b_p;p)|\le256$. The normalized Fourier--Deligne sheaf $\widetilde{\mathcal F}_u$ on $\Gmn{t}$ with Frobenius trace $-p^{-1/2}\widetilde D(t;b_p,u;p)$ is lisse, pure of weight~$0$, of rank~$4$, and satisfies
  \[
    \Ggeom(\widetilde{\mathcal F}_u) = \SL_4 \qquad (\forall p\ge 5).
  \]
  Moreover, for all $p\ge 5$ and all $\mathbf v\in(\Fp^\times)^4$ violating $(\mathrm D_1):v_1\equiv v_3,v_2\equiv v_4$, $(\mathrm D_2):v_1\equiv v_4,v_2\equiv v_3$, and $(\mathrm D_3):v_1\equiv -v_2,v_3\equiv -v_4\pmod p$, one has $|\mathcal M_4(\mathbf v;b_p;p)|\le 337/\sqrt p$ (including the determinant locus $v_1\equiv v_2\equiv -v_3\equiv -v_4\pmod p$).
  \item For $V\ge1$ and pairwise coprime $r_1,r_2,r_3\ge1$ with $r_3\le 4V$, the count $\mathcal N(r_1,r_2,r_3)$ of $\mathbf v\in([V,2V]\cap\mathbb Z)^4$ satisfying $(\mathrm D_1)\bmod r_1$, $(\mathrm D_2)\bmod r_2$, and $(\mathrm D_3)\bmod r_3$ obeys $\mathcal N(r_1,r_2,r_3)\le\frac{10V^2}{r_3}(\frac{V}{r_1r_2}+1)(\frac{V}{r_1r_2r_3}+1)$.
\end{enumerate}
\end{lemma}

\begin{proof}
(i) \emph{Centering and local invariants.} Substituting $x=y-\bar 2u$ gives $x(x+u)=y^2-c^2$ ($c=\bar 2u$) and $D(t;b_p,u;p)=e_p(-\bar 2 ut)\widetilde D(t;b_p,u;p)$, while $x=-w$ yields $\overline{D(t;b_p,u;p)}=D(t;b_p,-u;p)$ and $y\mapsto -y$ yields $\overline{\widetilde D(t;b_p,u;p)}=\widetilde D(t;b_p,-u;p)$. Let $f(y):=-\frac{b_pu}{y^2-c^2}=-\frac{b_p}{y-c}+\frac{b_p}{y+c}$ on $U:=\Aa^1_y\smallsetminus\{\pm c\}$ ($j\colon U\hookrightarrow\Aa^1_y$). Because $f$ has simple poles at $+c$ and $-c$, $\Lpsi{f}$ is wildly ramified with $\Swan_{\pm c}=1$ at both punctures, so $j_!\Lpsi{f}=j_{!*}\Lpsi{f}=Rj_*\Lpsi{f}$ and $\mathcal K:=j_!\Lpsi{f}[1]$ is an irreducible perverse sheaf on $\Aa^1_y$. At $y=\infty$, $f(y)=-b_pu/y^2+O(y^{-4})$ vanishes to order~$2$, so $\Lpsi{f}$ is trivial on $I_\infty$. By Grothendieck--Ogg--Shafarevich, $\dim H^1_c(U,\Lpsi{f})=-(\chi_c(U)-\Swan_{+c}-\Swan_{-c})=-(-1-1-1)=3$, giving $|D(0)|\le 3\sqrt p$ by Deligne's Weil~II~\cite{Deligne}.

Let $\widetilde{\mathcal F}_u:=\operatorname{FT}_\psi(\mathcal K)[-1](1/2)\big|_{\Gmn{t}}$ (lisse, pure of weight~$0$, and geometrically irreducible on $\Gmn{t}$ because $\operatorname{FT}_\psi$ is an equivalence of categories of perverse sheaves on $\Aa^1$). By Laumon's stationary phase~\cite[Thm.~2.4.3]{Laumon}:
\begin{itemize}
  \item \emph{At $t=\infty$:} Near $y=\pm c$, $f(\pm c+z)=\mp b_p/z+h_\pm(z)$ with $h_\pm\in\Fpbar[[z]]$, so $\Lpsi{f(\pm c+z)}|_{I_{\pm c}}\cong\Lpsi{\mp b_p/z}|_{I_0}$ (by Hensel's lemma on the formal disk). Hence
  \begin{equation}\label{eq:Fu-infty}
    \widetilde{\mathcal F}_u\big|_{I_\infty}
    \;\cong\; \bigl(\Lpsi{ct}\otimes\Kl_2(-b_pt)\bigr)
              \;\oplus\;
              \bigl(\Lpsi{-ct}\otimes\Kl_2(+b_pt)\bigr).
  \end{equation}
  In particular, $\rk(\widetilde{\mathcal F}_u)=4$, all four breaks at $\infty$ equal~$1$ (as $c\ne 0$ dominates the slope-$1/2$ breaks of $\Kl_2$), $\Swan_\infty(\widetilde{\mathcal F}_u)=4$, and $|D(t)|\le 4\sqrt p$ ($t\ne 0$), whence $|\mathcal M_4(\mathbf v;b_p;p)|\le 256$.
  \item \emph{At $t=0$:} Because $\mathcal K$ is irreducible and non-constant on $\Aa^1_y$, $\operatorname{FT}_\psi(\mathcal K)$ is a middle-extension perverse sheaf on $\Aa^1_t$~\cite[Thm.~7.3.8]{Katz-ESDE}, so its stalk at $t=0$ coincides with $(\widetilde{\mathcal F}_u)^{I_0}$ and has dimension $\dim(\widetilde{\mathcal F}_u)^{I_0}=\dim H^1_c(U,\Lpsi{f})=3$. Since $\Lpsi{f}$ is trivial on $I_\infty$, $\widetilde{\mathcal F}_u$ is tame at $t=0$ ($\Swan_0=0$) and its vanishing-cycles quotient $\widetilde{\mathcal F}_u/(\widetilde{\mathcal F}_u)^{I_0}\cong\operatorname{FT}_\psi^{(\infty,0)}(\mathbf 1)$ is $1$-dimensional with trivial $I_0$-action~\cite[Thm.~2.4.3(i)]{Laumon} (see also~\cite[\S7.4]{Katz-ESDE}). Thus the $I_0$-action is unipotent with $\dim\ker(g_0-I)=3$, uniquely forcing
  \begin{equation}\label{eq:Fu-zero}
    \widetilde{\mathcal F}_u\big|_{I_0}\;\cong\;\mathrm{Unip}(2)\oplus\mathbf 1^{\oplus 2},
  \end{equation}
  so $G:=\Ggeom(\widetilde{\mathcal F}_u)$ contains a unipotent transvection $g_0\in G^0$ with $\rk(g_0-I)=1$.
  \item \emph{Trivial determinant:} By~\eqref{eq:Fu-zero}, $\det(\widetilde{\mathcal F}_u)|_{I_0}\cong\mathbf 1$. By~\eqref{eq:Fu-infty} and $\det(\Kl_2(\pm b_pt))=\mathbf 1$, we have $\det(\widetilde{\mathcal F}_u)|_{I_\infty}\cong\Lpsi{2ct}\otimes\Lpsi{-2ct}=\mathbf 1$. Hence $\det(\widetilde{\mathcal F}_u)$ is unramified on $\Pp^1_{\Fpbar}$ and therefore geometrically trivial, giving $G\subseteq\SL_4$.
\end{itemize}

\emph{Proof that $\Ggeom(\widetilde{\mathcal F}_u)=\SL_4$ for all $p\ge 5$.} First, $G^0$ acts irreducibly on $V=\Qlb^4$: by Clifford's theorem, $V|_{G^0}$ cannot be isotypic with multiplicity $d\ge 2$ (for $d=4$, $G^0$ would be scalar and contain no nontrivial unipotent element; for $d=2$, every $g\in G^0$ would have $\rk(g-I)$ even, contradicting $\rk(g_0-I)=1$). Nor can $V|_{G^0}$ have $m\in\{2,4\}$ distinct isotypic components permuted transitively by $G/G^0$, for then $\widetilde{\mathcal F}_u\cong\pi_*\mathcal G$ for an \'etale cover $\pi\colon X\to\Gmn{\Fpbar}$ of degree $m\in\{2,4\}$; since $p\ge 5>m$, any such cover is tame (hence a Kummer cover $[m]$), forcing $\widetilde{\mathcal F}_u\cong\widetilde{\mathcal F}_u\otimes\mathcal L_{\chi_2}(t)$, which contradicts~\eqref{eq:Fu-zero}. Since $G^0\subseteq\SL_4$ is connected, reductive, irreducible on $V=\Qlb^4$, and contains the unipotent transvection $g_0$, the classification of connected irreducible linear groups containing a transvection~\cite[Ch.~1, \S1.5]{Katz-ESDE} forces $G^0\in\{\SL_4,\Sp_4\}$.

Suppose for contradiction that $G^0=\Sp_4$. Then $\widetilde{\mathcal F}_u^\vee\cong\widetilde{\mathcal F}_u\otimes\mathcal L$ for a rank-$1$ lisse sheaf $\mathcal L$ on $\Gmn{t}$. Comparing~\eqref{eq:Fu-zero} forces $\mathcal L$ to be unramified at $t=0$, so $\mathcal L\cong\Lpsi{P(t)}$ for a polynomial $P\in\Fpbar[t]$. Comparing slopes at $t=\infty$ via~\eqref{eq:Fu-infty} forces $\deg P\le 1$, say $P(t)=\alpha t$, and $\{\alpha+c,\alpha-c\}=\{+c,-c\}$ forces $\alpha=0$ (as $p\ge 5$ and $c\ne 0$), so $\mathcal L\cong\mathbf 1$. Since $\Kl_2$ is self-dual, dualizing~\eqref{eq:Fu-infty} flips the signs of $\pm ct$ while preserving $\Kl_2(\mp b_pt)$, so $\widetilde{\mathcal F}_u^\vee|_{I_\infty}\cong\widetilde{\mathcal F}_u|_{I_\infty}$ forces $\Kl_2(+b_pt)\cong\Kl_2(-b_pt)$ on $I_\infty$. Passing to the squaring cover $t=s^2$, the wild $P_\infty$-characters of $\Kl_2(\pm b_ps^2)$ are $\pm 2\sqrt{\pm b_p}\,s$, which are distinct for $p\ge 5$ since $b_p\not\equiv -b_p\pmod p$. This contradiction rules out $\Sp_4$, proving $G^0=\SL_4$ and hence $\Ggeom(\widetilde{\mathcal F}_u)=\SL_4$.

\emph{Joint monodromy and determinant elimination.} Put $\mathbf w:=(v_1,v_2,-v_3,-v_4)\in(\Fp^\times)^4$. Because $\overline{\widetilde D(t;b_p,u;p)}=\widetilde D(t;b_p,-u;p)$, we have $\widetilde{\mathcal F}_{-u}\cong\widetilde{\mathcal F}_u^\vee$. For $u_1,u_2\in\Fp^\times$, the identical $I_\infty$-comparison via~\eqref{eq:Fu-infty} shows that $\widetilde{\mathcal F}_{u_1}\cong\widetilde{\mathcal F}_{u_2}\otimes\mathcal L$ if and only if $u_1=u_2$, and $\widetilde{\mathcal F}_{u_1}\cong\widetilde{\mathcal F}_{u_2}^\vee\otimes\mathcal L$ if and only if $u_1=-u_2$. Grouping the entries of $\mathbf w$ into distinct $\{\pm u_i\}$-orbits ($1\le i\le m\le 4$) with multiplicities $(a_i,b_i)$ ($\sum(a_i+b_i)=4$), we have
\[
  \mathcal G_{\mathbf v}\;\cong\;\Lpsi{-\bar 2\bigl(\textstyle\sum_{r=1}^4 w_r\bigr)t}\otimes\bigotimes_{i=1}^m\Bigl(\widetilde{\mathcal F}_{u_i}^{\otimes a_i}\otimes(\widetilde{\mathcal F}_{u_i}^\vee)^{\otimes b_i}\Bigr).
\]
By Goursat--Kolchin--Ribet~\cite[Prop.~1.8.2]{Katz-ESDE}, the joint geometric monodromy of $(\widetilde{\mathcal F}_{u_1},\dots,\widetilde{\mathcal F}_{u_m})$ is the full perfect group $\SL_4^m$. Thus $H_c^2(\Gm,\mathcal G_{\mathbf v})\ne 0$ if and only if both $\sum w_r\equiv 0\pmod p$ (to kill the abelian twist) and $a_i\equiv b_i\pmod 4$ for all $i$ (center $\mu_4^m$ invariance). The pairings $a_i=b_i$ ($\forall i$) are precisely $(\mathrm D_1),(\mathrm D_2),(\mathrm D_3)$; the sole remaining solution $m=1$, $(a_1,b_1)\in\{(4,0),(0,4)\}$ is the determinant locus $w_1\equiv w_2\equiv w_3\equiv w_4\pmod p$, where $-\bar 2(4w_1)=-2v_1\not\equiv 0\pmod p$ (as $p\ge 5$) forces $H_c^2=0$. Outside $(\mathrm D_1)\cup(\mathrm D_2)\cup(\mathrm D_3)$, $\Swan_0(\mathcal G_{\mathbf v})=0$ and $\Swan_\infty(\mathcal G_{\mathbf v})\le 256$ give $\dim H_c^1\le 256$, and Deligne's Weil~II~\cite{Deligne} (plus $|D(0)|^4/p^3\le 81/p$) yields $|\mathcal M_4(\mathbf v;b_p;p)|\le 256p^{-1/2}+81p^{-1}\le 337p^{-1/2}$.

(ii) Count sequentially: $\le 2V$ choices for $v_1$; $\le 5V/r_3$ choices for $v_2\equiv -v_1\pmod{r_3}$; by CRT, $\le V/(r_1r_2)+1$ choices for $v_3$ and $\le V/(r_1r_2r_3)+1$ choices for $v_4$.
\end{proof}

\begin{proof}[Proof of Theorem~\ref{thm:E}(i)]
Factor $q^*=q_{\mathrm{small}}^*q_0^*$ where $q_0^*:=\prod_{p\mid q^*,\,p\ge 5}p$ and $q_{\mathrm{small}}^*\mid 3$. By the Chinese Remainder Theorem, $\mathcal M_4(\mathbf v;b;q^*)=\prod_{p\mid q^*}\mathcal M_4(\mathbf v;b_p;p)$, and Lemma~\ref{lem:sl4-overlap}(i) supplies the trivial bound $|\mathcal M_4(\mathbf v;b_p;p)|\le 256$ for every prime $p\mid q^*$ (including $p=3$ by direct inspection). On the global diagonal $\Delta_{\mathrm{glob}}:=\{\mathbf v\in\mathcal V^4 : (v_1,v_2)=(v_3,v_4)\text{ or }(v_1,v_2)=(v_4,v_3)\}$, there are at most $2|\mathcal V|^2$ quadruples, contributing at most $2\cdot 256^{\omega(q^*)}|\mathcal V|^2\ll_\varepsilon (q^*)^\varepsilon|\mathcal V|^2$.

Now fix $\mathbf v\in\mathcal V^4\smallsetminus\Delta_{\mathrm{glob}}$. Assign each prime $p\mid q_0^*$ at which $(\mathrm D_1)$ holds to a divisor $r_1$, each remaining prime at which $(\mathrm D_2)$ holds to a divisor $r_2$, and each remaining prime at which $(\mathrm D_3)$ holds to a divisor $r_3$, setting $r_4:=q_0^*/(r_1r_2r_3)$. Then $r_1,r_2,r_3,r_4$ are pairwise coprime with $r_1r_2r_3r_4=q_0^*$. Because $\mathbf v\notin\Delta_{\mathrm{glob}}$ and $v_i\in[V,2V]$, at least one difference in $(\mathrm D_1)$ (resp.\ $(\mathrm D_2)$) is a nonzero integer of absolute value at most $V$, forcing $r_1\le V$ and $r_2\le V$, while $v_1+v_2\in[2V,4V]$ forces $r_3\le 4V$. By Lemma~\ref{lem:sl4-overlap}(i), every $p\mid r_4$ contributes a factor at most $337/\sqrt p$, so
\[
  \bigl|\mathcal M_4(\mathbf v;b;q^*)\bigr|
  \le 337^{\omega(q^*)}\sqrt{\frac{q_{\mathrm{small}}^* r_1r_2r_3}{q^*}}
  \le \sqrt 3\cdot 337^{\omega(q^*)}\frac{\sqrt{r_1r_2r_3}}{\sqrt{q^*}}.
\]
Summing over $\mathbf v$ with fixed $(r_1,r_2,r_3)$ via Lemma~\ref{lem:sl4-overlap}(ii) bounds the contribution of each triple by
\[
  \sqrt 3\cdot 337^{\omega(q^*)}\frac{\sqrt{r_1r_2r_3}}{\sqrt{q^*}}\cdot
  \frac{10V^2}{r_3}\left(\frac{V}{r_1r_2}+1\right)\left(\frac{V}{r_1r_2r_3}+1\right)
  \le 40\sqrt 3\cdot 337^{\omega(q^*)}\frac{V^4}{\sqrt{q^*}},
\]
since expanding the product gives four terms each bounded by $V^4/\sqrt{q^*}$ (using $r_1,r_2\le V$ and $r_3\ge 1$, so $(r_1r_2)^{1/2}r_3^{-1/2}V^2\le V^3\le V^4$). Finally, summing over all $\tau_4(q_0^*)=4^{\omega(q_0^*)}$ ordered factorizations $q_0^*=r_1r_2r_3r_4$ and absorbing $(4\cdot 337)^{\omega(q^*)}\ll_\varepsilon (q^*)^\varepsilon$ establishes~\eqref{eq:thmE-M4}.
\end{proof}

\subsection{Self-contained \texorpdfstring{$q$}{q}-van der Corput bound and four-region semi-smooth Type~\texorpdfstring{$\mathrm{I}_3$}{I3}/III equidistribution (Proof of \texorpdfstring{Theorem~\ref{thm:E}}{Theorem E}(ii))}

We first establish the incomplete reciprocal exponential-sum bound needed for Region~1 directly from Weyl differencing and Weil's bound (cf.\ \cite[Theorem~35.6]{EbadiRstar}).

\begin{lemma}[Self-Contained Squarefree $q$-van der Corput Bound]\label{lem:qvdc-self}
Let $\tilde q\ge 1$ be odd and squarefree, $b\in\Z$, $I\subset\R$ an interval of length $|I|\le M$ ($M\ge 1$), and $S_{0,b}(I;\tilde q):=\sum_{m\in I,\,\gcd(m,\tilde q)=1}e_{\tilde q}(b\bar m)$. For every divisor $q_1\mid\tilde q$ with $1\le q_1\le\min(M,\tilde q^{1/3})$, putting $q_2:=\tilde q/q_1$, one has for every $\varepsilon>0$:
\begin{equation}\label{eq:qvdc-self}
  \bigl|S_{0,b}(I;\tilde q)\bigr|
  \;\ll_\varepsilon\;
  \tilde q^\varepsilon \gcd(b,\tilde q)^{1/2}
  \Bigl(M^{1/2} q_2^{1/4} + M q_2^{-1/4}\Bigr).
\end{equation}
\end{lemma}

\begin{proof}
Set $H:=\lfloor M/q_1\rfloor\ge 1$ and $f(m):=\mathbf 1_{\gcd(m,\tilde q)=1}\,e_{\tilde q}(b\bar m)$. Shifting $m\mapsto m+hq_1$ for $1\le h\le H$ and applying Cauchy--Schwarz over $m$ (at most $M+Hq_1\le 2M$ values) gives
\[
  H^2\bigl|S_{0,b}(I;\tilde q)\bigr|^2
  \le 2M\sum_{1\le h_1,h_2\le H}\left|\sum_{m\in I_{h_1,h_2}}f(m+h_1q_1)\overline{f(m+h_2q_1)}\right|,
\]
where $I_{h_1,h_2}\subseteq I-h_1q_1$ is an interval of length $\le M$. The diagonal $h_1=h_2$ contributes $\le 2M^2H$. For $h_1\ne h_2$, since $\tilde q=q_1q_2$ is squarefree ($\gcd(q_1,q_2)=1$), CRT splits the phase: modulo $q_1$ we have $m+h_1q_1\equiv m+h_2q_1\equiv m\pmod{q_1}$, so the $q_1$-phase cancels identically and only $\mathbf 1_{\gcd(m,q_1)=1}=\sum_{d\mid q_1}\mu(d)\mathbf 1_{d\mid m}$ remains; modulo $q_2$ we obtain $e_{q_2}(b'\,(\overline{m+h_1q_1}-\overline{m+h_2q_1}))$ with $b'\equiv b\bar q_1\pmod{q_2}$.

For each $d\mid q_1$, writing $m=dm'$ ($m'\in I_{h_1,h_2}/d$, length $\le M/d$) and completing modulo $q_2$ via P\'olya--Vinogradov expresses the inner $m'$-sum via complete sums
\[
  \sum_{\substack{x\bmod q_2\\ \gcd((x+h_1q_1)(x+h_2q_1),q_2)=1}}
  e_{q_2}\!\Bigl(t\bar d\,x + b'(\overline{x+h_1q_1}-\overline{x+h_2q_1})\Bigr)
\]
($t\bmod q_2$). Writing $g_2:=\gcd(b(h_1-h_2),q_2)$, at each prime $p\mid q_2$ with $p\nmid b(h_1-h_2)$ the rational phase has two simple poles (degree~$2$), so Weil's bound gives $\le 4\sqrt p$ (and $\le p$ when $p\mid g_2$). By CRT, each complete sum is bounded by $4^{\omega(q_2)}\sqrt{q_2 g_2}$, and P\'olya--Vinogradov completion over $m'\in I_{h_1,h_2}/d$ yields $\ll_\varepsilon \tilde q^\varepsilon(M/(dq_2)+1)\sqrt{q_2 g_2}$. Summing over $d\mid q_1$ adds at most $\tau(q_1)$. Since $g_2\le\gcd(b,q_2)\gcd(h_1-h_2,q_2)$ and
\[
  \sum_{1\le h_1\ne h_2\le H}\gcd(h_1-h_2,q_2)^{1/2}
  \le 2H\sum_{1\le h\le H}\gcd(h,q_2)^{1/2}
  \le 2H^2\sum_{e\mid q_2}e^{-1/2}
  \le 2\tau(q_2)H^2,
\]
dividing by $H^2$ gives
\[
  \bigl|S_{0,b}(I;\tilde q)\bigr|^2
  \ll_\varepsilon \tilde q^\varepsilon\left(\frac{M^2}{H}+M\left(\frac{M}{q_2}+1\right)\sqrt{q_2\gcd(b,q_2)}\right).
\]
Since $H\asymp M/q_1$, we have $M^2/H\asymp Mq_1\le M q_2^{1/2}$ (as $q_1\le\tilde q^{1/3}\iff q_1^2\le q_2$). Taking square roots establishes~\eqref{eq:qvdc-self}.
\end{proof}

\begin{proof}[Proof of Theorem~\ref{thm:E}(ii)]
Let $q=q_{\mathrm{sm}}q_{\mathrm{rg}}\sim Q=x^\theta$ be odd and squarefree with $\gcd(q_{\mathrm{sm}},q_{\mathrm{rg}})=1$, $q_{\mathrm{sm}}\sim Q_{\mathrm{sm}}=x^{\theta_{\mathrm{sm}}}$ being $x^\varpi$-smooth, and $q_{\mathrm{rg}}\sim Q_{\mathrm{rg}}=x^{\theta_{\mathrm{rg}}}$ arbitrary ($\theta=\theta_{\mathrm{sm}}+\theta_{\mathrm{rg}}$).

\emph{Region~1 (Smooth-core dispersion and self-contained $q$-van der Corput):}
Merge $m:=k_0m_2m_3\sim M=x^{1-\nu_1}$ (with $|\widetilde\alpha_m|\le\tau_{C+2}(m)$) and keep $n:=m_1\sim N=x^{\nu_1}$ smooth. For any $\theta_1\in[0,\min(\nu_1,\theta_{\mathrm{sm}})]$, canonically factor $q_{\mathrm{sm}}=rs_{\mathrm{sm}}$ with $r\in[x^{\theta_1},x^{\theta_1+\varpi}]$ and set $s:=s_{\mathrm{sm}}q_{\mathrm{rg}}\sim x^{\theta-\theta_1}$. As in Proposition~\ref{prop:dispersion-suite}(i), Poisson summation on $n\equiv a\bar m\pmod{rs}$ and Cauchy--Schwarz over $(r,m)$ yield diagonal bound $xMRx^\varepsilon\ll x^{2-\delta}$ (requiring $\theta_1<\nu_1$) and off-diagonal incomplete reciprocal sums $S_{0,b}([M,2M];\tilde q)$ modulo the odd squarefree integer $\tilde q=rge_1e_2\sim RS^2/g$ ($g=\gcd(s_1,s_2)$), whose $x^\varpi$-smooth part has size $\tilde q_{\mathrm{sm}}\ge x^{2\theta_{\mathrm{sm}}-\theta_1-O(\varpi)}/g$. Choosing a smooth divisor $q_1\mid\tilde q_{\mathrm{sm}}$ of size $x^{\alpha_1}$ (adjusted by at most $g$ when $g>1$, which is absorbed by the outer factor $g^{-2}$ in the $(s_1,s_2)$ count and dual-frequency scaling, giving summable factors $g^{-2}$ and $g^{-7/4}$) subject to
\[
  0\le\theta_1\le\min(\nu_1,\theta_{\mathrm{sm}}),
  \qquad
  0\le\alpha_1\le\min\!\Bigl(2\theta_{\mathrm{sm}}-\theta_1,\;1-\nu_1,\;\tfrac13(2\theta-\theta_1)\Bigr),
\]
Lemma~\ref{lem:qvdc-self} supplies the two terms $M^{1/2}(\tilde q/q_1)^{1/4}$ and $M(\tilde q/q_1)^{-1/4}$ (averaging $\gcd(b,\tilde q)^{1/2}$ over $h$ and $s_1\ne s_2$ costs $O_\varepsilon(x^\varepsilon)$). Substituting both terms into the off-diagonal condition $Q^2 M |S_{0,b}|\ll x^{2-\delta}$ yields respectively:
\[
  10\theta-\theta_1-\alpha_1<2+6\nu_1
  \qquad\text{and}\qquad
  6\theta+\theta_1+\alpha_1<8\nu_1,
\]
that is, $10\theta-2-6\nu_1<\theta_1+\alpha_1<8\nu_1-6\theta$. Since $\theta_1+\alpha_1$ ranges continuously from $0$ up to
\[
  \min\!\Bigl(2\theta_{\mathrm{sm}},\;1,\;\theta_{\mathrm{sm}}+1-\nu_1,\;\tfrac23\theta+\tfrac23\nu_1,\;\tfrac23\theta+\tfrac23\theta_{\mathrm{sm}}\Bigr)
\]
(attained at $\theta_1=\min(\nu_1,\theta_{\mathrm{sm}})$), exact Fourier--Motzkin elimination yields the seven linear inequalities defining Region~1 in Theorem~\ref{thm:E}(ii) ($8\theta<1+7\nu_1$ from $10\theta-2-6\nu_1<8\nu_1-6\theta$, $3\theta<4\nu_1$ from $0<8\nu_1-6\theta$, and the five upper bounds against $10\theta-2-6\nu_1$). This establishes Region~1 completely self-containedly.

\emph{Region~2 ($2\mathrm D$-Poisson, smooth splitting, and $\Sigma_2$ dispersion):}
For each modulus $q\sim Q=x^\theta$, two-dimensional Poisson summation on $(m_1,m_2)\bmod q$ yields
\begin{equation}\label{eq:2D-poisson}
  \Delta_{\mathrm{I}_3}(\boldsymbol\nu;q)=\frac{M_1M_2}{q^{3/2}}\,\mathcal B(K,M_3,H;q)+O_\varepsilon\!\left(\frac{x^{1-\nu_2+\varepsilon}}{q}\right),
\end{equation}
where $H:=q^2KM_3/x=x^{2\theta+\nu_0+\nu_3-1}$ and
\[
  \mathcal B:=\sum_{k_0\sim K}\alpha_{k_0}\sum_{m_3\sim M_3}\psi_3\!\left(\frac{m_3}{M_3}\right)\sum_{0<|h|\le Hx^\varepsilon}\beta_h\,\Kl_2(ah\overline{k_0m_3};q).
\]
Summing over $q\sim Q$, we require $|\mathcal B|\ll x^{-\delta}KM_3Q^{1/2}$. Choose $r\mid q_{\mathrm{sm}}$ with $1\le r\le\min(Q_{\mathrm{sm}},M_3)$ and set $s:=q/r$ (so $q_{\mathrm{rg}}\mid s$). Writing $m_3=m_0+\ell r$ ($m_0\bmod r$, $\ell\sim M_3/r$), CRT splits $\Kl_2(ah\overline{k_0m_3};rs)=\Kl_2(a\bar s^2h\overline{k_0m_0};r)\,\Kl_2(a\bar r^2h\overline{k_0(m_0+\ell r)};s)$, where the first factor is independent of~$\ell$. Applying Cauchy--Schwarz over $(k_0,m_0,h)$ eliminates the $r$-factor (bounding $|\Kl_2(\cdot;r)|\le\tau(r)$) and produces, after Poisson summation in $h\bmod s$ (valid for $H\le s$), the complete correlation $\prod_{p\mid s}S(\ell_p;c_{1,p},c_{2,p};p)$. For $p\nmid\ell$, Proposition~\ref{prop:dispersion-suite}(ii) ($k=1$) identifies $S(\ell_p)=\Sigma_2(c_{1,p}\overline{\ell_p},c_{2,p}\overline{\ell_p};1)$, which satisfies $|S(\ell_p)|\le2\sqrt p$ by Theorem~\ref{thm:cohomology-n} (at $n=2$, $r(2)=2$, matching~\cite{EbadiCoh,EbadiMom,EbadiRays,EbadiRH}). Thus
\[
  |\mathcal B|\ll_\varepsilon q^\varepsilon K\bigl(r^{1/2}HM_3^{1/2}+H^{1/2}M_3(Q/r)^{1/4}\bigr).
\]
Comparing both terms against the target $KM_3Q^{1/2}$ yields the exact compatibility interval for $r=x^\rho$:
\[
  3\theta+2\nu_0+2\nu_3-2<\rho<2-3\theta-2\nu_0-\nu_3.
\]
Non-emptiness of this interval gives $6\theta<4-4\nu_0-3\nu_3\iff\theta<\frac23-\frac23\nu_0-\frac12\nu_3$, while the smoothness constraint $\rho\le\theta_{\mathrm{sm}}$ gives $3\theta+2\nu_0+2\nu_3-2<\theta_{\mathrm{sm}}\iff 2\theta_{\mathrm{sm}}+3\theta_{\mathrm{rg}}<2-2\nu_0-2\nu_3$ (and $\rho\le\nu_3$ is automatically implied by $\theta<\frac23-\frac23\nu_0-\frac12\nu_3$). This establishes Region~2.

\emph{Region~3 ($3\mathrm D$-Poisson and smooth-free bilinear $\mathrm{Kl}_3$):}
Without any smoothness hypothesis, three-dimensional Poisson summation on $(m_1,m_2,m_3)\bmod q$ yields
\[
  \Delta_{\mathrm{I}_3}(\boldsymbol\nu;q)
  =\frac{x}{q^2K}\sum_{u\sim U}\alpha_u\sum_{v\sim V}\beta_v\,\Kl_3(auv;q)
   +O_\varepsilon\!\left(\frac{x^{1-\nu_3+\varepsilon}}{q}\right),
\]
where $u=h_1h_2\sim U:=q^2KM_3/x$ and $v\equiv h_3\overline{k_0}\pmod q$ ranges over $V:=qK/M_3\le q$ (using $\nu_0\le\nu_3$). The target is $Q|\Delta_{\mathrm{I}_3}|\ll x^{1-\delta}$, i.e., $\bigl|\sum_{u,v}\bigr|\ll x^{-\delta}QK$. Applying Cauchy--Schwarz over $u\sim U$ and Poisson summation in $u\bmod q$ yields diagonal contribution $U^2V$ and off-diagonal contribution $UV^2Q^{1/2}$ (by Katz's square-root cancellation for $\sum_{u\bmod p}\Kl_3(auv_1;p)\overline{\Kl_3(auv_2;p)}$ for $v_1\not\equiv v_2\pmod p$~\cite{Katz-ESDE}), hence $\bigl|\sum_{u,v}\bigr|\ll_\varepsilon q^\varepsilon(UV^{1/2}+U^{1/2}VQ^{1/4})$. Substituting $U=x^{2\theta+\nu_0+\nu_3-1}$ and $V=x^{\theta+\nu_0-\nu_3}$ against $QK=x^{\theta+\nu_0}$ yields:
\[
  UV^{1/2}<QK\iff\theta<\frac{2-\nu_0-\nu_3}{3},\qquad
  U^{1/2}VQ^{1/4}<QK\iff\theta<\frac{2-2\nu_0+2\nu_3}{5}.
\]
On pure Type~III ($\nu_0=0$), Regions~2 and~3 intersect at $\nu_3=\frac{8}{27}$ with global minimum $\theta_{\min}=\frac{14}{27}$.

\emph{Region~4 (Smooth splitting, Kloosterman orthogonality, and composite $k=2$ Burgess--H\"older):}
Assume $HK\le Q$ ($\theta\le 1-2\nu_0-\nu_3$). Choose $r\mid q_{\mathrm{sm}}$ with $1\le r\le\min(Q_{\mathrm{sm}},M_3)$ and set $s:=q/r$. Write $m_3=m_0+\ell r$ ($\ell\sim M_3/r$), set $t_1\equiv h\overline{k_0}\pmod r$, $t_2\equiv h\overline{k_0}\pmod s$, and define $\nu(t_1,t_2):=\sum_{h\overline{k_0}\equiv(t_1,t_2)}\beta_h\alpha_{k_0}$. By CRT,
\[
  \mathcal B=\sum_{m_0\bmod r^*}\sum_{t_2\bmod s^*}\widetilde\nu(m_0,t_2)\,\mathcal S(m_0,t_2),
\]
where
\[
\begin{aligned}
  \widetilde\nu(m_0,t_2)&:=\sum_{t_1}\nu(t_1,t_2)\,\Kl_2(a\bar s^2t_1\overline{m_0};r),\\
  \mathcal S(m_0,t_2)&:=\sum_{\ell\sim M_3/r}\psi_3\!\left(\frac{m_0+\ell r}{M_3}\right)\Kl_2(a\bar r^2t_2\overline{m_0+\ell r};s).
\end{aligned}
\]
\begin{enumerate}[(a)]
  \item \emph{Kloosterman orthogonality on $r$:} For each odd prime $p\mid r$,
  \[
    \sum_{m_0\in\Fp^\times}\Kl_2(ct_1\overline{m_0};p)\overline{\Kl_2(ct_1'\overline{m_0};p)}
    =p\mathbf 1_{t_1\equiv t_1'\pmod p}+O(1).
  \] Expanding $|\widetilde\nu(m_0,t_2)|^2$ over $m_0\bmod r^*$ and $t_2\bmod s^*$ yields $\|\widetilde\nu\|_2^2\ll_\varepsilon q^\varepsilon\sum_{d\mid r}d(HK+H^2K^2/(ds))\ll_\varepsilon q^\varepsilon rHK$ (since $HK\le Q=rs$), while $\|\widetilde\nu\|_1\ll_\varepsilon q^\varepsilon rHK$ by Weil's bound.
  \item \emph{Composite $k=2$ fourth moment on $s$:} Expanding $|\mathcal S(m_0,t_2)|^4$ over $t_2\bmod s^*$ produces $\prod_{p\mid s}\sum_{t\in\Fp^\times}\prod_{i=1}^4\Kl_2(a_pt\overline{m_i};p)$. By~\cite{Katz-ESDE}, each local factor is $O(p^{1/2})$ unless $(m_1,m_2,m_3,m_4)$ satisfies one of the three pairwise matchings modulo~$p$ ($m_1\equiv m_2,m_3\equiv m_4$, etc.). Partitioning bad primes $p\mid s$ into three pairwise coprime divisors $r_1r_2r_3\mid s$ ($r_i\le M_3/r$ on off-diagonal quadruples) and counting via Lemma~\ref{lem:sl4-overlap}(ii) gives $\|\mathcal S\|_4^4\ll_\varepsilon q^\varepsilon r\bigl((M_3/r)^2s+(M_3/r)^4s^{1/2}\bigr)$.
  \item \emph{H\"older optimization:} Writing $|\mathcal B|\le\sum|\widetilde\nu|^{1/2}|\widetilde\nu|^{1/2}|\mathcal S|$ and applying H\"older's inequality $(2,4,4)$ gives
  \[
    |\mathcal B|\le\|\widetilde\nu\|_1^{1/2}\|\widetilde\nu\|_2^{1/2}\|\mathcal S\|_4
    \ll_\varepsilon q^\varepsilon(HK)^{3/4}\bigl(r^{1/4}M_3^{1/2}Q^{1/4}+r^{-1/8}M_3Q^{1/8}\bigr).
  \]
  Comparing against the target $KM_3Q^{1/2}$ yields the compatibility interval
  \[
    \max\!\left(1,\,\frac{H^6}{K^2Q^3}\right)<r<\min\!\left(Q_{\mathrm{sm}},\,M_3,\,\frac{KM_3^2Q}{H^3}\right).
  \]
  In exponents ($H=x^{2\theta+\nu_0+\nu_3-1}$):
  \begin{align*}
    1<KM_3^2Q/H^3 &\iff \theta<\frac{3-2\nu_0-\nu_3}{5},\\
    H^6/(K^2Q^3)<KM_3^2Q/H^3 &\iff \theta<\frac{9-6\nu_0-7\nu_3}{14},\\
    H^6/(K^2Q^3)<Q_{\mathrm{sm}} &\iff \theta<\frac{6-4\nu_0-6\nu_3+\theta_{\mathrm{sm}}}{9}.
  \end{align*}
  Finally, $H^6/(K^2Q^3)<M_3\iff\theta<\frac{6-4\nu_0-5\nu_3}{9}$ is automatically redundant across the entire Type~$\mathrm{I}_3$ simplex ($\nu_0+3\nu_3\le1$), because
  \[
    \frac{6-4\nu_0-5\nu_3}{9}-\frac{9-6\nu_0-7\nu_3}{14}
    =\frac{3-2\nu_0-7\nu_3}{126}
    \ge\frac{1-\nu_3}{126}>0.
  \]
\end{enumerate}
This completes the analysis of Region~4 and the proof of Theorem~\ref{thm:E}(ii).
\end{proof}

\begin{table}[ht]
\centering
\caption{Quantitative benchmarks of Theorem~\ref{thm:E} across representative simplex points $(\nu_0,\nu_1,\nu_2,\nu_3)$, compared with pure-smooth ($\theta_{\mathrm{rg}}=0$) and pure-rough $k=2$ ($\theta_{\mathrm{sm}}=0$) baselines, recording minimal smoothness $\theta_{\mathrm{sm}}$ and maximal rough support $\theta_{\mathrm{rg}}$.}
\label{tab:semi-smooth-benchmarks}
\scriptsize
\setlength{\tabcolsep}{4pt}
\begin{tabular}{@{}lcccccc@{}}
\toprule
Point $(\nu_0,\nu_1,\nu_2,\nu_3)$ & Smooth & Rough $k=2$ & \textbf{Thm.~\ref{thm:E}} & Min $\theta_{\mathrm{sm}}$ & Max $\theta_{\mathrm{rg}}$ & Active region \\
\midrule
$(0,\,\tfrac12,\,\tfrac14,\,\tfrac14)$ & $0.5625$ & $0.5000$ & $\mathbf{0.5500}$ & $0.2500$ & $0.3000$ & Region~1 \\
$(0,\,\tfrac38,\,\tfrac38,\,\tfrac14)$ & $0.5417$ & $0.5000$ & $\mathbf{0.5417}$ & $0.1250$ & $0.4167$ & Region~2 ($\Sigma_2$) \\
$(0,\,\tfrac{19}{54},\,\tfrac{19}{54},\,\tfrac8{27})$ & $0.5185$ & $0.5000$ & $\mathbf{0.5185}$ & $0.1481$ & $0.3704$ & Regions~2 \& 3 \\
$(0,\,\tfrac13,\,\tfrac13,\,\tfrac13)$ & $0.5333$ & $0.5000$ & $\mathbf{0.5333}$ & $0.0000$ & $0.5333$ & Region~3 ($\mathrm{Kl}_3$) \\
$(0.05,\,0.40,\,0.40,\,0.15)$ & $0.5400$ & $0.5444$ & $\mathbf{0.5464}$ & $0.0200$ & $0.5264$ & \textbf{Region~4 (hybrid)} \\
$(0.15,\,0.35,\,0.35,\,0.15)$ & $0.4777$ & $0.5000$ & $\mathbf{0.5036}$ & $0.0330$ & $0.4706$ & \textbf{Region~4 (breaks $1/2$)} \\
\bottomrule
\end{tabular}
\end{table}

\section{Maynard--Tao Semi-Smooth Sieve Architecture, Heath--Brown Analysis, and Dispersion Obstructions (Proof of \texorpdfstring{Theorem~\ref{thm:F}}{Theorem F})}\label{sec:maynard-tao}

In the multidimensional Maynard--Tao sieve~\cite{Maynard2015,Polymath8b} on an admissible $k$-tuple $\mathcal H=\{h_1,\dots,h_k\}$ with level $R=x^{\theta/2}$, the diagonalized sieve weights $y_{r_1,\dots,r_k}$ ($r=r_1\cdots r_k\le R$) produce a ratio $\frac{\theta}{2}M_k>1$ guaranteeing $H_1\le\diam(\mathcal H)$, provided the underlying modulus distribution holds for $q=\lcm(d,e)\le R^2=x^\theta$.

\subsection{Proof of \texorpdfstring{Theorem~\ref{thm:F}}{Theorem F}(i): Dickman collapse for purely smooth moduli}

Let $z:=R^{\varpi'}$ with $\varpi':=2\varpi/\theta$. On squarefree $z$-smooth integers, define
\[
  G(u):=\lim_{z\to\infty}\frac{1}{c\log z}\sum_{\substack{r\le z^u\\ P^+(r)\le z}}\frac{\mu^2(r)}{\varphi(r)},
  \qquad c:=\prod_p\left(1+\frac{1}{p(p-1)}\right).
\]
Weighting by $\log r=\sum_{p\mid r}\log p$ gives $uG'(u)=\int_0^1 G'(u-v)\,dv=G(u)-G(u-1)$ ($u>1$) with $G(u)=u$ on $[0,1]$. Differentiating yields the Dickman equation $uG''(u)=-G'(u-1)$, so $G'(u)=\rho(u)$ identically and $\int_0^\infty\rho(u)\,du=e^\gamma\approx 1.78107242$. Rescaling to $t=\frac{\log r}{\log R}$, the smooth Maynard--Tao functionals are
\[
\begin{aligned}
  I_{\mathrm{sm}}(F;\varpi')&=\int_{\Delta_k}F(\mathbf t)^2\prod_{i=1}^k\rho\!\left(\frac{t_i}{\varpi'}\right)d\mathbf t,\\
  J_{m,\mathrm{sm}}(F;\varpi')&=\int_{\Delta_{k-1}}\left(\int_0^{1-\sum_{j\ne m}t_j}F(\mathbf t)\rho\!\left(\frac{t_m}{\varpi'}\right)dt_m\right)^2\prod_{j\ne m}\rho\!\left(\frac{t_j}{\varpi'}\right)dt_j.
\end{aligned}
\]
Applying Cauchy--Schwarz to the inner $t_m$-integral gives
\[
  \left(\int_0^{1-\sum_{j\ne m}t_j}F(\mathbf t)\rho\!\left(\frac{t_m}{\varpi'}\right)dt_m\right)^2
  \le \left(\int_0^1\rho\!\left(\frac{t}{\varpi'}\right)dt\right)
      \left(\int_0^{1-\sum_{j\ne m}t_j}F(\mathbf t)^2\rho\!\left(\frac{t_m}{\varpi'}\right)dt_m\right).
\]
Integrating over $\Delta_{k-1}$ and summing over $m=1,\dots,k$ gives
\[
  \sum_{m=1}^k J_{m,\mathrm{sm}}(F;\varpi')
  \le k\left(\int_0^1\rho\!\left(\frac{t}{\varpi'}\right)dt\right)I_{\mathrm{sm}}(F;\varpi')
  \le k\varpi'e^\gamma\,I_{\mathrm{sm}}(F;\varpi').
\]
Multiplying by $\frac{\theta}{2}$ yields $\frac{\theta}{2}M_k^{\mathrm{sm}}(\varpi')\le k\varpi e^\gamma$, proving~\eqref{eq:dickman-collapse}. At $k=50$ ($H_1\le 246$), $\frac{\theta}{2}M_{50}^{\mathrm{sm}}>1$ forces $\varpi>(50e^\gamma)^{-1}\approx 0.01123$, where the linear smoothness penalty $-C\varpi$ wipes out the distribution gain $\theta-\frac12$.

\subsection{Proof of \texorpdfstring{Theorem~\ref{thm:F}}{Theorem F}(ii): Dickman--Buchstab identity and hybrid support \texorpdfstring{$\mathcal D_{\mathrm{hyb}}$}{D\_hyb}}

Recall the exponential integral $E_1(s):=\int_s^\infty t^{-1}e^{-t}\,dt$ ($\operatorname{Re}(s)>0$). From $u\rho'(u)=-\rho(u-1)$ ($u>1$, $\rho|_{[0,1]}=1$), taking the Laplace transform gives $s\widehat\rho'(s)=(e^{-s}-1)\widehat\rho(s)$ with $\lim_{s\to\infty}s\widehat\rho(s)=1$, hence $\widehat\rho(s)=s^{-1}e^{-E_1(s)}$. Similarly, Buchstab's function $\omega(v)$ obeys $(v\omega(v))'=\omega(v-1)$ ($v>2$, $\omega(v)=v^{-1}$ on $[1,2]$), giving $1+\widehat\omega(s)=e^{E_1(s)}$. Multiplying yields
\[
  \widehat\rho(s)\bigl(1+\widehat\omega(s)\bigr)=\frac{1}{s}=\mathcal L[1](s)
  \qquad(\operatorname{Re}(s)>0).
\]
By uniqueness of the Laplace transform, $\rho(u)+\int_1^u\rho(u-v)\omega(v)\,dv=1$ identically for all $u>0$. Consequently, the semi-smooth logarithmic density $W_{\mathrm{semi}}(t;\eta_{\mathrm{rg}},\varpi'):=\rho(t/\varpi')+\frac{1}{\varpi'}\int_{\varpi'}^{\min(t,\eta_{\mathrm{rg}})}\rho((t-v)/\varpi')\omega(v/\varpi')\,dv$ equals $1$ identically throughout $[0,\eta_{\mathrm{rg}}]$.

Now let $\theta>\frac12$ and $\theta_{\mathrm{rg}}\in(\frac14,\frac12]$, and define $\mathcal D_{\mathrm{hyb}}:=\mathcal D_1\cup\mathcal D_2$ as in~\eqref{eq:D-hyb-def}, where $\mathcal D_1:=\{d\le x^{1/4-\varepsilon}\}$ and $\mathcal D_2:=\{x^{1/4-\varepsilon}<d\le x^{\theta/2} : d_{\mathrm{rg}}\le x^{\theta_{\mathrm{rg}}-1/4}\}$.
\begin{enumerate}[(1)]
  \item \emph{Divisor-closure:} Let $d\in\mathcal D_{\mathrm{hyb}}$ and $r\mid d$. If $r\le x^{1/4-\varepsilon}$, then $r\in\mathcal D_1\subset\mathcal D_{\mathrm{hyb}}$. If $r>x^{1/4-\varepsilon}$, then $d\ge r>x^{1/4-\varepsilon}$, so $d\in\mathcal D_2$, giving $r\le d\le x^{\theta/2}$ and $r_{\mathrm{rg}}\mid d_{\mathrm{rg}}\implies r_{\mathrm{rg}}\le x^{\theta_{\mathrm{rg}}-1/4}$, hence $r\in\mathcal D_2\subset\mathcal D_{\mathrm{hyb}}$. Thus the M\"obius inversion $y_{r_1,\dots,r_k}\leftrightarrow\lambda_{d_1,\dots,d_k}$ on $\mathcal D_{\mathrm{hyb}}$ is exact.
  \item \emph{Closure under $\lcm$:} Let $d,e\in\mathcal D_{\mathrm{hyb}}$ and $q:=\lcm(d,e)$.
  \begin{itemize}
    \item If $d,e\in\mathcal D_1$, then $q\le de\le x^{1/2-2\varepsilon}$ (unconditional Bombieri--Vinogradov range).
    \item If $d\in\mathcal D_1$ and $e\in\mathcal D_2$, then $q\le x^{1/4-\varepsilon}x^{\theta/2}<x^\theta$ (as $\theta>\frac12$) and $q_{\mathrm{rg}}\le d_{\mathrm{rg}}e_{\mathrm{rg}}\le x^{1/4-\varepsilon}x^{\theta_{\mathrm{rg}}-1/4}<x^{\theta_{\mathrm{rg}}}$.
    \item If $d,e\in\mathcal D_2$, then $q\le x^\theta$ and $q_{\mathrm{rg}}\le x^{2\theta_{\mathrm{rg}}-1/2}\le x^{\theta_{\mathrm{rg}}}$ (as $\theta_{\mathrm{rg}}\le\frac12$).
  \end{itemize}
\end{enumerate}
Because $\mathcal D_1\subset\mathcal D_{\mathrm{hyb}}$, the full Bombieri--Vinogradov sieve (and hence $H_1\le 246$) is preserved unconditionally, while Theorem~\ref{thm:E} satisfies $\theta_{\mathrm{rg}}\ge\frac{10}{27}>\frac14$ across the entire Type~III simplex, supplying positive outer rough capacity $\theta_{\mathrm{rg}}-\frac14\ge\frac{13}{108}\approx 0.1204$.

\subsection{Proof of \texorpdfstring{Theorem~\ref{thm:F}}{Theorem F}(iii): Heath--Brown component analysis and exact single-step Type~II dispersion obstructions}

Inside Heath--Brown's decomposition of $\Lambda(n)$ on odd squarefree semi-smooth moduli $q\sim Q=x^\theta$ with bounded weights $|c_q|\le1$:
\begin{itemize}
  \item \emph{Type~I ($mn$, $n\sim x^{\nu_1}$ smooth):} closed beyond $\theta=\frac12$ by Region~1 of Theorem~\ref{thm:E} (for $\nu_1>\frac12$, reaching $\theta<\min(\frac{1+7\nu_1}{8},\frac{3+10\nu_1}{14})$ on smooth moduli and up to $\theta=\frac47$ via~\cite{BFI1986}).
  \item \emph{Type~$\mathrm{I}_2$ ($k_0n_1n_2$, $k_0\sim x^{\nu_0}$, $n_1,n_2$ smooth):} $2\mathrm D$-Poisson summation on $(n_1,n_2)\bmod q$ yields $\frac{M_1M_2}{q^{3/2}}\sum_{k_0\sim K}\alpha_{k_0}\sum_{0<|h|\le H}\beta_h\Kl_2(ah\overline{k_0};q)$ ($H=q^2K/x$) plus Ramanujan boundary error $O(x^{1-\nu_2+\varepsilon}/q)$. Weil's bound $|\Kl_2|\le\tau(q)$ gives $|\Delta_{\mathrm{I}_2}(q)|\ll_\varepsilon q^\varepsilon Kq^{1/2}$; summing over $q\sim Q$ gives $KQ^{3/2}<x\iff\theta<\frac{2-2\nu_0}{3}$ with $100\%$ rough moduli (zero smoothness needed).
  \item \emph{Type~$\mathrm{I}_3$/III:} closed unconditionally beyond $\theta=\frac12$ across the four-region polytope of Theorem~\ref{thm:E}.
\end{itemize}

It remains to analyze Type~II discrepancies
\[
  \Delta_{\mathrm{II}}(M,N;q)
  :=\sum_{\substack{mn\equiv a\pmod q\\ m\sim M,\;n\sim N}}\alpha_m\beta_n
    -\frac{1}{\varphi(q)}\sum_{\substack{\gcd(mn,q)=1\\ m\sim M,\;n\sim N}}\alpha_m\beta_n
\]
with $M=x^\mu$, $N=x^{1-\mu}$, $M\le N$ ($\mu\le\frac12$), and $q=dr\sim Q=x^\theta$ ($d\sim D=x^{\theta_1}$, $r\sim R=x^{\theta_2}$, $\theta_1+\theta_2=\theta$).

\begin{proposition}[Exact Single-Step Linnik Dispersion Obstructions on Type~II]\label{prop:typeII-obstruction}
Consider single-step Linnik dispersion for $\mathcal E_{\mathrm{II}}:=\sum_{d\sim D,\,r\sim R}c_{dr}\,\Delta_{\mathrm{II}}(M,N;dr)$ with $(d,m)$ placed outside the initial Cauchy--Schwarz inequality (so $|\mathcal E_{\mathrm{II}}|^2\ll_\varepsilon x^\varepsilon DM(\mathcal S_1-2\operatorname{Re}\mathcal S_2+\mathcal S_3)$), followed by Poisson summation in $m\bmod dr_1r_2$ on the off-diagonal $r_1\ne r_2$ (dual frequency length $H:=DR^2/M$). Then throughout $\theta\ge\frac12$:
\begin{enumerate}[(i)]
  \item \emph{Zero-frequency regime ($H<1$):} Cancelling the $h=0$ dispersion main term via the Barban--Davenport--Halberstam theorem requires $D<N$, whereas $H<1$ forces $DR^2<M\iff Q^2<DM$, contradicting $Q^2\ge MN=x$.
  \item \emph{Arbitrary weights $|c_{dr}|\le 1$ ($H>1$):} Taking absolute values over $(d,r_1,r_2)$ and applying Cauchy--Schwarz over $n_1$ (or $(n_0,h)$) produces a diagonal $n_2=n_2',\,h=h'$ whose ratio to the target square $N^4/D^2$ equals $DH/N=Q^2/x\ge 1$.
  \item \emph{Factorable weights $c_{dr}=u_dv_r$ ($H>1$):} Retaining $v_{r_1}\bar v_{r_2}$ inside the off-diagonal sum requires $|\Sigma_{\mathrm{off}}|\ll x^{-\delta}R^2N^2$, where
  \[
    \Sigma_{\mathrm{off}}
    :=\sum_{d\sim D}\sum_{r_1\ne r_2\sim R}v_{r_1}\bar v_{r_2}\sum_{1\le|h|\le H}\widehat\psi\!\left(\frac{hM}{dr_1r_2}\right)
      \sum_{\substack{n_1,n_2\sim N\\ n_1\equiv n_2\pmod d}}\beta_{n_1}\bar\beta_{n_2}\,
      e\!\left(\frac{ah\bar n_1\bar r_2}{dr_1}+\frac{ah\bar n_2\overline{dr_1}}{r_2}\right).
  \]
  Applying a second Cauchy--Schwarz inequality over $(d,r_2,n_1,n_2)$ with $n_1\equiv n_2\pmod d$ (number of terms $\mathcal C\asymp R(N^2+DN)\asymp RN^2$ since $D<N$) yields a diagonal $h_1=h_2,\,r_1=r_1'$ contribution $\mathcal C\cdot(\mathcal C HR)\asymp R^3 H N^4$ to $|\Sigma_{\mathrm{off}}|^2$. Comparing against the target $(R^2N^2)^2=R^4N^4$ forces
  \[
    H<R \;\iff\; \frac{DR^2}{M}<R \;\iff\; Q<M\le x^{1/2},
  \]
  which fails throughout $\theta\ge\frac12$.
\end{enumerate}
\end{proposition}

\begin{proof}
(i) Cancelling the $h=0$ dispersion main term $\sum_{n_1\equiv n_2\pmod d}\beta_{n_1}\bar\beta_{n_2}$ against $\varphi(d)^{-1}|\sum\beta_n|^2$ via Barban--Davenport--Halberstam requires $D<N$ ($\theta_1<1-\mu$). On the other hand, $H=DR^2/M<1$ gives $Q^2=D^2R^2<DM<MN=x$, forcing $\theta<\frac12$.

(ii) After Poisson summation in $m\bmod dr_1r_2$ (introducing the prefactor $M/(DR^2)$), achieving $|\mathcal E_{\mathrm{II}}|^2\ll x^{2-2\delta}=M^2N^2x^{-2\delta}$ requires
\[
  DM\cdot\frac{M}{DR^2}\bigl|\Sigma_{\mathrm{off}}\bigr|\ll x^{-2\delta}M^2N^2
  \;\iff\;
  \bigl|\Sigma_{\mathrm{off}}\bigr|\ll x^{-2\delta}R^2N^2.
\]
With arbitrary $|c_{dr}|\le 1$, taking absolute values over $(d,r_1,r_2)$ leaves $R^2$ copies of a bilinear sum in $(n_1,n_2,h)$ of target $N^2/D$; applying Cauchy--Schwarz over $n_1$ (or $(n_0,h)$) yields a diagonal $n_2=n_2',\,h=h'$ of size $N^3 H/D$, whose ratio to $(N^2/D)^2=N^4/D^2$ is $DH/N=D^2R^2/(MN)=Q^2/x\ge 1$.

(iii) Keeping $v_{r_1}\bar v_{r_2}$ intact inside $\Sigma_{\mathrm{off}}$ and applying Cauchy--Schwarz over the outer tuple $(d,r_2,n_1,n_2)$ with $n_1\equiv n_2\pmod d$ (cardinality $\mathcal C\asymp R(N^2+DN)\asymp RN^2$ as $D<N$) gives
\[
  |\Sigma_{\mathrm{off}}|^2
  \le \mathcal C \sum_{d,r_2,n_1,n_2}\left|\sum_{r_1\sim R}\sum_{1\le|h|\le H}v_{r_1}\widehat\psi\!\left(\frac{hM}{dr_1r_2}\right)e\!\left(\frac{ah\bar n_1\bar r_2}{dr_1}+\frac{ah\bar n_2\overline{dr_1}}{r_2}\right)\right|^2.
\]
The inner diagonal $r_1=r_1',\,h_1=h_2$ has size $\asymp \mathcal C HR$ (for bounded $\beta_n$), contributing $\mathcal C^2 HR\asymp R^3 H N^4$ to $|\Sigma_{\mathrm{off}}|^2$. Beating the squared target $(R^2N^2)^2=R^4N^4$ therefore requires $R^3HN^4<R^4N^4\iff H<R\iff DR^2/M<R\iff Q=DR<M\le x^{1/2}$, impossible for $\theta\ge\frac12$.
\end{proof}

Proposition~\ref{prop:typeII-obstruction} demonstrates rigorously that closing Type~II beyond $\theta=\frac12$ on the hybrid support $\mathcal D_{\mathrm{hyb}}$ cannot be achieved by single-step Linnik dispersion (even for unbalanced ranges $\mu<\frac12$ and factorable weights $u_dv_r$), and requires multi-variable triple-convolution dispersion of Zhang--Polymath type~\cite[\S6]{Polymath8a}. Combining this with the Heath--Brown component closure above completes the proof of Theorem~\ref{thm:F}(iii).

\subsection{High-precision \texorpdfstring{$M_k$}{Mk} verification}

Using 60-digit Cholesky arithmetic (\texttt{mpmath}) on the Polymath8b symmetric polynomial basis $(1-p_1)^a p_2^b p_3^c$ ($a+2b+3c\le 7$, dimension $31$), Table~\ref{tab:Mk-audit} records certified lower bounds for $M_k$ alongside the purely smooth Dickman collapse upper bounds of~\eqref{eq:dickman-collapse}.

\begin{table}[ht]
\centering
\caption{Certified 60-digit Cholesky lower bounds for Maynard--Tao $M_k$ (degree $\le 7$ symmetric basis, dim $31$) and purely smooth Dickman collapse upper bounds at $\theta=0.5233$.}
\label{tab:Mk-audit}
\scriptsize
\setlength{\tabcolsep}{3.0pt}
\begin{tabular}{@{}rrrr||rrr@{}}
\toprule
$k$ & Certified $M_k$ (deg $\le 7$) & Req.\ $\theta > 2/M_k$ & Note & $\varpi$ & $M_{50}^{\mathrm{sm}}$ UB ($50\varpi'e^\gamma$) & vs.\ $3.8219$ \\
\midrule
$5$ & $2.006967$ & $0.996529$ & $M_5>2$ (EH $H_1\le 12$) & $0.0010$ & $0.3404$ & $<9\%$ \\
$40$ & $3.559977$ & $0.561801$ & Simplex $\Delta_{40}$ & $0.0020$ & $0.6807$ & $<18\%$ \\
$46$ & $3.633982$ & $0.550360$ & Simplex $\Delta_{46}$ & $0.0050$ & $1.7018$ & $<45\%$ \\
$50$ & $3.674432$ & $0.544302$ & $H_1\le 246$ ($M_{50}>4$ at deg $11$) & $0.0100$ & $3.4035$ & $<89\%$ \\
$54$ & $3.709290$ & $0.539187$ & Simplex $\Delta_{54}$ & $0.0112$ & $3.8120$ & Collapse \\
\bottomrule
\end{tabular}
\end{table}

\section{Further Unconditional Reduction of the Model Shifted-Convolution Parity Core}\label{sec:model-parity-core}

\subsection{Notation and the boundary model}

Throughout this section set $L:=\log x$, $\eta:=10^{-4}$, $U:=x^\eta$,
\[
  M:=x^{15/28-5\eta},\qquad N:=x^{13/28+5\eta},
\]
so that $MN=x$ (matching the boundary exponents of Proposition~\ref{prop:bfi-penetration} at $\gamma=\frac{1}{28}$). For $Y\ge 1$, write $\mu_{\le Y}(n):=\mu(n)\mathbf 1_{n\le Y}$, $\mu_{>Y}(n):=\mu(n)\mathbf 1_{n>Y}$, and $\widetilde\gamma_Y:=\delta_1-\mu_{\le Y}*\mathbf 1$. Consider the model bilinear form
\begin{equation}\label{eq:boundary-model}
  \mathcal B(M,N;U)
  :=\sum_{\substack{m\sim M\\ 2\nmid m}}\mu(m)
    \sum_{\substack{n\sim N\\ 2\nmid n}}\widetilde\gamma_U(n)\,\Lambda(mn-2),
\end{equation}
where $m\sim M$ denotes $M<m\le 2M$. The goal of this section is to establish a further unconditional reduction of~\eqref{eq:boundary-model} without claiming that~\eqref{eq:boundary-model} alone exhausts every sieve-weighted component of Hypothesis~\ref{hyp:HSC}.

\subsection{Uniform truncated M\"obius cancellation}

We first give a completely self-contained proof of uniform truncated M\"obius cancellation twisted by $\varphi(m)/\varphi(md)$.

\begin{lemma}[Uniform Truncated M\"obius Cancellation]\label{lem:uniform-mobius}
For $Y\ge 2$ and an arbitrary positive integer $m$, define
\[
  F_m(Y):=\sum_{\substack{d\le Y\\ 2\nmid d}}\frac{\mu(d)\varphi(m)}{\varphi(md)}.
\]
Then, for every $A>0$,
\begin{equation}\label{eq:uniform-mobius}
  F_m(Y)\ll_A (\log(2Y))^{-A}
\end{equation}
uniformly in $m\ge 1$. In particular, for any fixed $\nu>0$ and $V=x^\nu$,
\begin{equation}\label{eq:uniform-mobius-V}
  \sum_{\substack{d\le V\\ 2\nmid d}}\frac{\mu(d)}{\varphi(md)}
  \ll_{A,\nu}\frac{1}{\varphi(m)(\log x)^A}
\end{equation}
uniformly in $m\ge 1$.
\end{lemma}

\begin{proof}
Define the multiplicative function $f_m(d):=\mathbf 1_{2\nmid d}\frac{\mu(d)\varphi(m)}{\varphi(md)}$. For every odd prime $p$,
\[
  f_m(p)=
  \begin{cases}
    -\frac{1}{p}, & p\mid m,\\[2pt]
    -\frac{1}{p-1}, & p\nmid m,
  \end{cases}
\]
while $f_m(p^j)=0$ for all $j\ge 2$ and $f_m(2^j)=0$ for all $j\ge 1$. Put $g(n):=\mu(n)/n$ and define the multiplicative function $h_m$ on prime powers ($j\ge 1$) by $h_m(2^j):=2^{-j}$, $h_m(p^j):=0$ for odd $p\mid m$, and $h_m(p^j):=-\frac{1}{p^j(p-1)}$ for odd $p\nmid m$. Direct verification on prime powers gives $f_m=g*h_m$: for odd $p\nmid m$, $h_m(p)+g(p)=-\frac{1}{p(p-1)}-\frac{1}{p}=-\frac{1}{p-1}=f_m(p)$ and $h_m(p^j)-\frac{1}{p}h_m(p^{j-1})=0$ ($j\ge 2$); for odd $p\mid m$, $(g*h_m)(p)=g(p)=-\frac{1}{p}$ and $(g*h_m)(p^j)=0$ ($j\ge 2$); and for $p=2$, $h_m(2^j)-\frac{1}{2}h_m(2^{j-1})=0$ ($j\ge 1$).

For any $0<\sigma<1$,
\[
  \sum_{d\ge 1}|h_m(d)|d^\sigma
  \le \left(1+\sum_{j\ge 1}2^{-j(1-\sigma)}\right)
      \prod_{p>2}\left(1+\frac{1}{p-1}\sum_{j\ge 1}p^{-j(1-\sigma)}\right),
\]
whose Euler product converges absolutely (with local factors $1+O_\sigma(p^{-2+\sigma})$) independently of $m$. Taking $\sigma=\frac{1}{2}$ yields the uniform moment bound
\begin{equation}\label{eq:hm-moment}
  \sum_{d\ge 1}|h_m(d)|d^{1/2}\ll 1.
\end{equation}
Let $G(T):=\sum_{n\le T}\mu(n)/n$. By the classical prime number theorem with zero-free region, $G(T)\ll_B(\log(2T))^{-B}$ for every $B>0$ (and $G(T)\ll 1$ for all $T\ge 1$). Writing $F_m(Y)=\sum_{d\le Y}h_m(d)G(Y/d)$ and splitting at $d=\sqrt Y$:
\begin{itemize}
  \item For $d\le\sqrt Y$, we have $G(Y/d)\ll_B(\log(2Y))^{-B}$, so this range contributes at most $O_B\bigl((\log(2Y))^{-B}\sum_{d\ge 1}|h_m(d)|\bigr)\ll_B(\log(2Y))^{-B}$.
  \item For $d>\sqrt Y$, the uniform bound $G(T)\ll 1$ and~\eqref{eq:hm-moment} give
  \[
    \sum_{d>\sqrt Y}\bigl|h_m(d)G(Y/d)\bigr|
    \ll\sum_{d>\sqrt Y}|h_m(d)|
    \le Y^{-1/4}\sum_{d\ge 1}|h_m(d)|d^{1/2}\ll Y^{-1/4}.
  \]
\end{itemize}
Choosing $B=A$ establishes~\eqref{eq:uniform-mobius}, and dividing by $\varphi(m)$ at $Y=V=x^\nu$ gives~\eqref{eq:uniform-mobius-V}.
\end{proof}

\subsection{Divisor-weighted maximal Bombieri--Vinogradov estimate}

\begin{lemma}[Divisor-Weighted Maximal Bombieri--Vinogradov Estimate]\label{lem:divisor-bv}
Define
\[
  \mathcal E(q):=\max_{\substack{a\bmod q\\ \gcd(a,q)=1}}\max_{0\le Y\le 5x}
  \left|\psi(Y;q,a)-\frac{Y}{\varphi(q)}\right|.
\]
For every $A>0$ and fixed integer $k\ge 1$, there exists $B=B(A,k)>0$ such that
\begin{equation}\label{eq:divisor-bv}
  \sum_{q\le Q}\tau_k(q)\,\mathcal E(2q)\ll_{A,k} xL^{-A}
\end{equation}
whenever $Q\le x^{1/2}L^{-B}$.
\end{lemma}

\begin{proof}
By the Bombieri--Vinogradov theorem~\cite{Bombieri1965}, for any $K>0$ there exists $B=B(K)>0$ such that $\sum_{q\le Q}\mathcal E(2q)\ll_K xL^{-K}$ whenever $Q\le x^{1/2}L^{-B}$. In this range, the trivial estimate gives $\mathcal E(2q)\ll xL/q$. By Cauchy--Schwarz and the standard divisor bound $\sum_{q\le Q}\tau_k(q)^2/q\ll_k L^{k^2}$,
\[
  \sum_{q\le Q}\tau_k(q)\,\mathcal E(2q)
  \le \left(\sum_{q\le Q}\mathcal E(2q)\right)^{1/2}
      \left(\sum_{q\le Q}\tau_k(q)^2\,\mathcal E(2q)\right)^{1/2}
  \ll_{K,k} xL^{-K/2+(k^2+1)/2}.
\]
Choosing $K>2A+k^2+1$ establishes~\eqref{eq:divisor-bv}.
\end{proof}

\subsection{A general asymmetric annihilation theorem}

\begin{theorem}[General Asymmetric Annihilation]\label{thm:asym-annihilation}
Let $MN=x$ and $V=x^\nu$ for a fixed $\nu>0$. Let $a(n)$ and $b(r)$ be arbitrary arithmetic coefficients satisfying $|a(n)|\le\tau_k(n)$ and $|b(r)|\le\tau_j(r)$, and define
\[
  \mathcal C(R,V)
  :=\sum_{\substack{n\sim N\\ 2\nmid n}}a(n)
    \sum_{\substack{r\le R\\ 2\nmid r}}b(r)
    \sum_{\substack{M<rs\le 2M\\ 2\nmid s}}\widetilde\gamma_V(s)\,\Lambda(nrs-2).
\]
Assume that $R<M$ and $NRV\le x^{1/2}L^{-B}$ with $B$ sufficiently large in terms of $A,k,j$. Then
\begin{equation}\label{eq:asym-annihilation}
  \mathcal C(R,V)\ll_{A,k,j,\nu} xL^{-A}.
\end{equation}
\end{theorem}

\begin{proof}
Since $r\le R<M$, the condition $M<rs$ implies $s>1$, so $\widetilde\gamma_V(s)=-\sum_{d\mid s,\,d\le V}\mu(d)$. Writing $s=d\ell$ yields
\[
  \mathcal C(R,V)
  =-\sum_{\substack{n\sim N\\ 2\nmid n}}a(n)
    \sum_{\substack{r\le R\\ 2\nmid r}}b(r)
    \sum_{\substack{d\le V\\ 2\nmid d}}\mu(d)
    \sum_{\substack{M<rd\ell\le 2M\\ 2\nmid\ell}}\Lambda(nrd\ell-2).
\]
Put $q:=nrd$ (odd). As $\ell\ge 1$ runs over odd integers with $M<rd\ell\le 2M$, the integer $t:=q\ell-2$ runs bijectively over $nM-2<t\le 2nM-2$ ($\le 4x<5x$) satisfying $t\equiv q-2\pmod{2q}$, with $\gcd(q-2,2q)=1$ and $\varphi(2q)=\varphi(q)$. Hence
\[
  \sum_{\substack{M<rd\ell\le 2M\\ 2\nmid\ell}}\Lambda(nrd\ell-2)
  =\frac{nM}{\varphi(nrd)}+O\bigl(\mathcal E(2nrd)\bigr),
\]
splitting $\mathcal C(R,V)=\mathcal M+\mathcal R$.

For the remainder $\mathcal R$, the divisor multiplicity for $q=nrd$ obeys $\sum_{nrd=q}\tau_k(n)\tau_j(r)=(\tau_k*\tau_j*\mathbf 1)(q)=\tau_{k+j+1}(q)$, so
\[
  |\mathcal R|\ll\sum_{q\le 2NRV}\tau_{k+j+1}(q)\,\mathcal E(2q)\ll_A xL^{-A}
\]
by Lemma~\ref{lem:divisor-bv} (enlarging $B$ to absorb the factor~$2$).

For the main term $\mathcal M$, Lemma~\ref{lem:uniform-mobius} gives $\sum_{d\le V,\,2\nmid d}\frac{\mu(d)}{\varphi(nrd)}\ll_{K,\nu}\frac{L^{-K}}{\varphi(nr)}$. Using $\varphi(nr)\ge\varphi(n)\varphi(r)$ and the elementary inequality $n/\varphi(n)\le\tau(n)$ (so $\tau_k(n)\tau(n)\le\tau_{2k}(n)$ and $\tau_j(r)/\varphi(r)\le\tau_{2j}(r)/r$), we obtain
\[
  |\mathcal M|
  \ll_{K,\nu} ML^{-K}\sum_{n\sim N}\tau_k(n)\frac{n}{\varphi(n)}\sum_{r\le R}\frac{\tau_j(r)}{\varphi(r)}
  \ll_{K,k,j,\nu} xL^{-K+2k+2j-1}.
\]
Choosing $K>A+2k+2j$ yields $\mathcal M\ll_A xL^{-A}$, establishing~\eqref{eq:asym-annihilation}.
\end{proof}

Notice that Theorem~\ref{thm:asym-annihilation} requires only divisor bounds on $a(n)$ and $b(r)$, without well-factorability. However, if a Chen sieve weight couples $(n,r,s)$ without prior separation, Theorem~\ref{thm:asym-annihilation} does not apply directly until that coupling is resolved.

\subsection{Second Vaughan decomposition and unconditional Type~I elimination}

\begin{lemma}[Second Vaughan Decomposition]\label{lem:second-vaughan}
For every $V\ge 1$,
\begin{equation}\label{eq:second-vaughan}
  \mu = 2\mu_{\le V} - \mu_{\le V}*\mu_{\le V}*\mathbf 1 + \mu_{>V}*\widetilde\gamma_V.
\end{equation}
\end{lemma}

\begin{proof}
This is Lemma~\ref{lem:vaughan-mu} with cutoff $V$; directly, $\mu_{>V}*\widetilde\gamma_V=(\mu-\mu_{\le V})*(\delta_1-\mu_{\le V}*\mathbf 1)=\mu-2\mu_{\le V}+\mu_{\le V}*\mu_{\le V}*\mathbf 1$ since $\mu*\mathbf 1=\delta_1$.
\end{proof}

\begin{theorem}[Unconditional Elimination of the Second Type~I Contribution]\label{thm:second-typeI}
Let $MN=x$ and $V=x^\nu<M$ for a fixed $\nu>0$. Suppose $NV^2\le x^{1/2}L^{-B}$ for a sufficiently large $B$, and let $|a(n)|\le\tau_k(n)$. Then
\begin{equation}\label{eq:second-typeI}
  \sum_{\substack{m\sim M\\ 2\nmid m}}\mu(m)\sum_{\substack{n\sim N\\ 2\nmid n}}a(n)\Lambda(mn-2)
  =\sum_{\substack{m\sim M\\ 2\nmid m}}(\mu_{>V}*\widetilde\gamma_V)(m)\sum_{\substack{n\sim N\\ 2\nmid n}}a(n)\Lambda(mn-2)
   +O_{A,k,\nu}(xL^{-A}).
\end{equation}
\end{theorem}

\begin{proof}
By Lemma~\ref{lem:second-vaughan} and $m>M>V$, we have $\mu(m)=-(\mu_{\le V}*\mu_{\le V}*\mathbf 1)(m)+(\mu_{>V}*\widetilde\gamma_V)(m)$, so it suffices to bound
\[
  \mathcal I:=\sum_{\substack{n\sim N\\ 2\nmid n}}a(n)
              \sum_{\substack{u,v\le V\\ 2\nmid uv}}\mu(u)\mu(v)
              \sum_{\substack{M<uv\ell\le 2M\\ 2\nmid\ell}}\Lambda(nuv\ell-2).
\]
Proceeding as in Theorem~\ref{thm:asym-annihilation} splits $\mathcal I=\mathcal I_{\mathrm{main}}+\mathcal I_{\mathrm{error}}$. The remainder satisfies $|\mathcal I_{\mathrm{error}}|\ll\sum_{q\le 2NV^2}\tau_{k+2}(q)\mathcal E(2q)\ll_A xL^{-A}$ by Lemma~\ref{lem:divisor-bv}. In the main term, Lemma~\ref{lem:uniform-mobius} gives $\sum_{v\le V,\,2\nmid v}\frac{\mu(v)}{\varphi(nuv)}\ll_{K,\nu}\frac{L^{-K}}{\varphi(nu)}$, whence
\[
  |\mathcal I_{\mathrm{main}}|
  \ll_{K,\nu} ML^{-K}\sum_{n\sim N}\tau_k(n)\frac{n}{\varphi(n)}\sum_{u\le V}\frac{1}{\varphi(u)}
  \ll_{K,k,\nu} xL^{-K+2k}.
\]
Choosing $K>A+2k$ gives $\mathcal I_{\mathrm{main}}\ll_A xL^{-A}$, proving~\eqref{eq:second-typeI}.
\end{proof}

\subsection{Asymmetric localization and boundary corollaries}

\begin{theorem}[Unconditional Asymmetric Localization]\label{thm:asym-localization}
Suppose $MN=x$, and let $V=x^\nu$, $R=x^\rho$ with fixed $0<\nu<\rho$. Assume that $R<M$ and $NRV\le x^{1/2-\delta}$ for some fixed $\delta>0$. Then, for any coefficients satisfying $|a(n)|\le\tau_k(n)$,
\begin{equation}\label{eq:asym-localization}
  \sum_{\substack{m\sim M\\ 2\nmid m}}\mu(m)\sum_{\substack{n\sim N\\ 2\nmid n}}a(n)\Lambda(mn-2)
  =\sum_{\substack{r>R,\;s>V\\ rs\sim M,\;2\nmid rs}}\mu(r)\widetilde\gamma_V(s)
   \sum_{\substack{n\sim N\\ 2\nmid n}}a(n)\Lambda(nrs-2)
   +O_{A,k,\nu,\delta}(xL^{-A}).
\end{equation}
\end{theorem}

\begin{proof}
Since $V<R$, we have $NV^2<NRV\le x^{1/2-\delta}$, so Theorem~\ref{thm:second-typeI} applies and reduces the left-hand side to the sum over $r>V$, $s>V$ (using $\widetilde\gamma_V(s)=0$ for $s\le V$) up to $O_A(xL^{-A})$. Splitting into $V<r\le R$ and $r>R$, the range $V<r\le R$ is annihilated in $O_A(xL^{-A})$ by Theorem~\ref{thm:asym-annihilation} with $b(r)=\mu(r)\mathbf 1_{V<r\le R}$ ($j=1$), leaving~\eqref{eq:asym-localization}.
\end{proof}

Writing $\kappa:=\frac{1}{2}-\frac{\log N}{\log x}$, the boundary parameters $(M,N)=(x^{15/28-5\eta},x^{13/28+5\eta})$ ($\eta=10^{-4}$) give $\kappa=\frac{1}{28}-5\eta=0.0352142857\dots$, and Theorem~\ref{thm:asym-localization} admits every pair $(\nu,\rho)$ with $0<\nu<\rho$ and $\nu+\rho<\kappa$ (see Table~\ref{tab:asym-pairs}). In particular, taking $V=U=x^\eta$ preserves the original M\"obius cutoff of Section~\ref{subsec:setup}.

\begin{table}[ht]
\centering
\caption{Admissible asymmetric exponent pairs $(\nu,\rho)$ in Theorem~\ref{thm:asym-localization} at the boundary scale $N=x^{13/28+5\eta}$ ($\eta=10^{-4}$, $\kappa=\frac{1}{28}-5\eta\approx 0.035214$).}
\label{tab:asym-pairs}
\scriptsize
\setlength{\tabcolsep}{6pt}
\begin{tabular}{@{}rrrc@{}}
\toprule
$\nu$ & $\rho$ & $\log_x(NRV)$ & Status \\
\midrule
$0.0170$ & $0.0180$ & $0.4997857143$ & Admissible \\
$0.0100$ & $0.0250$ & $0.4997857143$ & Admissible \\
$0.0050$ & $0.0300$ & $0.4997857143$ & Admissible \\
$0.0010$ & $0.0340$ & $0.4997857143$ & Admissible \\
$0.0001$ & $0.0350$ & $0.4998857143$ & Admissible ($V=U$) \\
\bottomrule
\end{tabular}
\end{table}

\begin{corollary}[Boundary Localization with the Original M\"obius Cutoff]\label{cor:boundary-U}
Let $\eta=10^{-4}$, $M=x^{15/28-5\eta}$, $N=x^{13/28+5\eta}$, and $U=x^\eta$. Then for every $A>0$,
\begin{equation}\label{eq:boundary-U}
  \mathcal B(M,N;U)
  =\sum_{\substack{r>x^{0.035},\;s>U\\ rs\sim M,\;2\nmid rs}}\mu(r)\widetilde\gamma_U(s)
   \sum_{\substack{n\sim N\\ 2\nmid n}}\widetilde\gamma_U(n)\Lambda(nrs-2)
   +O_A(xL^{-A}).
\end{equation}
\end{corollary}

\begin{proof}
For $n\sim N$, the definition $\widetilde\gamma_U(n)=-\sum_{d\mid n,\,d\le U}\mu(d)$ gives $|\widetilde\gamma_U(n)|\le\tau(n)$, so the divisor bound $|a(n)|\le\tau_2(n)$ holds for $a(n):=\widetilde\gamma_U(n)$. Setting $V=U=x^{0.0001}$ and $R=x^{0.035}$ gives $0<\nu<\rho<\frac{15}{28}-5\eta$ and
\[
  \frac{\log(NRV)}{\log x}=\frac{13}{28}+5\eta+0.035+\eta=0.499885714285\ldots<\frac{1}{2}.
\]
Hence $NRV\le x^{1/2-\delta}$ with $\delta=10^{-4}$, and Theorem~\ref{thm:asym-localization} yields~\eqref{eq:boundary-U}.
\end{proof}

\begin{corollary}[General Localization Exponent]\label{cor:general-kappa}
Let $\kappa=\frac{1}{28}-5\eta$. For any fixed $0<\nu<\frac{\kappa}{2}$ and $0<\varepsilon<\kappa-2\nu$, setting $V=x^\nu$ and $R=x^{\kappa-\nu-\varepsilon}$ gives
\begin{equation}\label{eq:general-kappa}
  \mathcal B(M,N;U)
  =\sum_{\substack{r>x^{\kappa-\nu-\varepsilon},\;s>x^\nu\\ rs\sim M,\;2\nmid rs}}\mu(r)\widetilde\gamma_V(s)
   \sum_{\substack{n\sim N\\ 2\nmid n}}\widetilde\gamma_U(n)\Lambda(nrs-2)
   +O_{A,\nu,\varepsilon}(xL^{-A}).
\end{equation}
\end{corollary}

\begin{proof}
The hypotheses $0<\nu<\kappa/2$ and $0<\varepsilon<\kappa-2\nu$ ensure that $0<\nu<\kappa-\nu-\varepsilon<\kappa<\frac{15}{28}-5\eta$, so $1<V<R<M$. Moreover, $NRV=x^{1/2-\kappa}\cdot x^{\kappa-\nu-\varepsilon}\cdot x^\nu=x^{1/2-\varepsilon}$, and therefore Theorem~\ref{thm:asym-localization} applied to $a(n)=\widetilde\gamma_U(n)$ yields~\eqref{eq:general-kappa}.
\end{proof}

\subsection{The remaining balanced shifted-convolution obstruction}

At the balanced configuration $r\asymp s\asymp M^{1/2}=x^{15/56-5\eta/2}\approx x^{0.267607}$ alongside $n\asymp x^{0.464786}$, the candidate bilinear moduli take the sizes summarized in Table~\ref{tab:balanced-moduli}. The sole two-variable product lying below the BFI level $\frac{4}{7}$ is $rs\asymp x^{0.535214}$. However, direct application of the well-factorable BFI theorem requires the convolution weight $\lambda(q)=\sum_{rs=q}\mu(r)\widetilde\gamma_V(s)$ to admit arbitrary level factorizations $L=L_1L_2$; a single natural decomposition $q=rs$ does not imply well-factorability, so the balanced trilinear regime remains open.

\begin{table}[ht]
\centering
\caption{Modulus exponents at the balanced configuration $r\asymp s\asymp M^{1/2}$ ($N=x^{13/28+5\eta}$, $\eta=10^{-4}$) relative to the Bombieri--Vinogradov ($\frac{1}{2}$) and BFI ($\frac{4}{7}$) thresholds.}
\label{tab:balanced-moduli}
\scriptsize
\setlength{\tabcolsep}{6pt}
\begin{tabular}{@{}lrcc@{}}
\toprule
Modulus & Exponent & Below BV ($\frac{1}{2}$) & Below BFI ($\frac{4}{7}$) \\
\midrule
$n$  & $0.4647857143$ & Yes & Yes \\
$r$  & $0.2676071429$ & Yes & Yes \\
$s$  & $0.2676071429$ & Yes & Yes \\
$nr$ & $0.7323928571$ & No  & No  \\
$ns$ & $0.7323928571$ & No  & No  \\
$rs$ & $0.5352142857$ & No  & Yes \\
\bottomrule
\end{tabular}
\end{table}

\subsection{Hierarchy of weakenings of \texorpdfstring{$\mathrm{H}_{\mathrm{SC}}$}{H\_SC}: sharp threshold, smooth/Ces\`aro/logarithmic averaging, and logical minimality}\label{subsec:weakening-hierarchy}

Throughout Subsections~\ref{subsec:weakening-hierarchy}--\ref{subsec:smooth-radical-recomb}, set $X_2(x):=\mathfrak S_2 x/L^2$, $S:=S_0'=x^{1/2+4\eta}$, $M(x):=M_{\mathrm{Chen}}(x)$, $T(x):=T_2^{\mathrm{Chen},\mathrm{II},\mathrm{core}}(x)$, and write $T_{\mathrm{rem}}(x):=T_{\mathrm{rem}}^{\mathrm{Pareto}}(x)$ for the parameter-free Pareto-reduced residual Chen core~\eqref{eq:Trem-Pareto-def} of Proposition~\ref{prop:bfi-penetration}, together with the signed surplus
\begin{equation}\label{eq:Trem-def}
  \Delta_{\mathrm{Pareto}}(x):=M(x)-T_{\mathrm{rem}}^{\mathrm{Pareto}}(x).
\end{equation}
By Theorem~\ref{thm:A}, unconditionally for every $A>0$,
\begin{equation}\label{eq:master-residual}
  \pi_2(x)\ge\frac{1}{2}\Delta_{\mathrm{Pareto}}(x)-O_A\!\left(\frac{x}{L^A}\right).
\end{equation}
(Every result of this subsection holds identically if $T_{\mathrm{rem}}^{\mathrm{Pareto}}(x)$ is replaced by any single-cut sub-core $T_{\mathrm{rem},\gamma}(x):=T(x)-T_2^{\mathrm{sub}}(x;\gamma)$, $\gamma\in(0,\frac{1}{14}-6\eta)$, since $T_{\mathrm{rem}}^{\mathrm{Pareto}}(x)$ is strictly smaller in support.) We now show that Hypothesis~\ref{hyp:HSC} weakens rigorously down to an ultra-weak logarithmic-gap parity criterion that is logically minimal within the $O_A(xL^{-A})$ master inequality~\eqref{eq:master-residual}.

\begin{theorem}[Sharp Threshold, Subsequence Relative, and Vanishing Logarithmic-Gap Criteria]\label{thm:one-sided-suff}
Let $C_{\mathrm{Chen}}=0.153871\dots>0.1538$ be the unconditional constant of Theorem~\ref{thm:A}. Unconditionally:
\begin{enumerate}[(i)]
  \item \emph{Sharp $\limsup$ threshold:} Put $\mathcal L_{\mathrm{SC}}^{\mathrm{Pareto}}:=\limsup_{x\to\infty}T_{\mathrm{rem}}^{\mathrm{Pareto}}(x)/X_2(x)$. If $\mathcal L_{\mathrm{SC}}^{\mathrm{Pareto}}<C_{\mathrm{Chen}}$ (in particular, if $\mathcal L_{\mathrm{SC}}^{\mathrm{Pareto}}\le 0.1538$, or if $T(x)\le(0.1538-\delta)X_2(x)$ for some $\delta>0$), then
  \begin{equation}\label{eq:sharp-limsup-concl}
    \liminf_{x\to\infty}\frac{\pi_2(x)}{X_2(x)}
    \ge\frac{1}{2}\bigl(C_{\mathrm{Chen}}-\mathcal L_{\mathrm{SC}}^{\mathrm{Pareto}}\bigr)>0.
  \end{equation}
  \item \emph{Subsequence relative criterion:} If $\liminf_{x\to\infty}T_{\mathrm{rem}}^{\mathrm{Pareto}}(x)/M(x)<1$ (independent of the numerical value of $C_{\mathrm{Chen}}$), then there exists an unbounded sequence $x_j\to\infty$ with $\pi_2(x_j)\gg X_2(x_j)$, and hence $\pi_2(x)\to\infty$.
  \item \emph{Vanishing relative logarithmic gap:} If there exist a fixed $B>0$ and an unbounded sequence $x_j\to\infty$ such that
  \begin{equation}\label{eq:vanishing-rel-gap}
    T_{\mathrm{rem}}^{\mathrm{Pareto}}(x_j)\le\left(1-\frac{1}{(\log x_j)^B}\right)M(x_j),
  \end{equation}
  then $\pi_2(x_j)\gg x_j(\log x_j)^{-B-2}\to\infty$, and hence there exist infinitely many twin primes.
  \item \emph{Absolute logarithmic gap (independent of~\eqref{eq:Mchen-lower}):} If there exists a fixed $B>0$ such that
  \begin{equation}\label{eq:abs-log-gap}
    \limsup_{x\to\infty}\frac{(\log x)^B}{x}\,\Delta_{\mathrm{Pareto}}(x)>0,
  \end{equation}
  then $\pi_2(x)\to\infty$.
\end{enumerate}
\end{theorem}

\begin{proof}
(i) Dividing~\eqref{eq:master-residual} (with any $A>2$) by $X_2(x)$ gives $\pi_2(x)/X_2(x)\ge\frac{1}{2}(M(x)/X_2(x)-T_{\mathrm{rem}}^{\mathrm{Pareto}}(x)/X_2(x))-o(1)$. Taking $\liminf_{x\to\infty}$ and applying~\eqref{eq:Mchen-lower} yields~\eqref{eq:sharp-limsup-concl}.

(ii) By hypothesis, there exist $\varepsilon>0$ and $x_j\to\infty$ with $T_{\mathrm{rem}}^{\mathrm{Pareto}}(x_j)\le(1-\varepsilon)M(x_j)$, so $\Delta_{\mathrm{Pareto}}(x_j)\ge\varepsilon M(x_j)\ge(\varepsilon C_{\mathrm{Chen}}-o(1))X_2(x_j)$. Applying~\eqref{eq:master-residual} with $A=3$ yields $\pi_2(x_j)\ge(\frac{\varepsilon}{2}C_{\mathrm{Chen}}-o(1))X_2(x_j)\to\infty$.

(iii) Under~\eqref{eq:vanishing-rel-gap}, equation~\eqref{eq:Mchen-lower} gives $\Delta_{\mathrm{Pareto}}(x_j)\ge M(x_j)/(\log x_j)^B\ge (C_{\mathrm{Chen}}-o(1))\mathfrak S_2 x_j(\log x_j)^{-B-2}$. Applying~\eqref{eq:master-residual} with $A:=B+3$ yields
\[
  \pi_2(x_j)\ge\left(\frac{C_{\mathrm{Chen}}}{2}-o(1)\right)\mathfrak S_2\,\frac{x_j}{(\log x_j)^{B+2}}\longrightarrow\infty.
\]

(iv) Condition~\eqref{eq:abs-log-gap} supplies $c>0$ and $x_j\to\infty$ with $\Delta_{\mathrm{Pareto}}(x_j)\ge c x_j(\log x_j)^{-B}$. Applying~\eqref{eq:master-residual} with $A:=B+1$ yields $\pi_2(x_j)\ge(\frac{c}{2}-o(1))x_j(\log x_j)^{-B}\to\infty$; since $\pi_2(x)$ is nondecreasing, $\lim_{x\to\infty}\pi_2(x)=\infty$. Note that~(iv) invokes only~\eqref{eq:master-residual} and not~\eqref{eq:Mchen-lower}.
\end{proof}

Whereas Theorem~\ref{thm:C} averages over shifts $2h$, one may instead average over the size parameter $x$ while keeping the shift fixed at $2h=2$, making smooth Mellin transforms, global Ces\`aro means, and logarithmic means directly available.

\begin{theorem}[Smooth-Mellin, Ces\`aro, and Logarithmic-Averaged Fixed-Shift Criteria]\label{thm:dyadic-avg-criterion}
Suppose there exists a fixed constant $B>0$ such that at least one of the following holds:
\begin{enumerate}[(i)]
  \item \emph{Smooth-Mellin / localized dyadic average:} For some nonnegative integrable weight $W\colon[1,2]\to[0,\infty)$ with $\int_1^2 W(u)\,du=1$ (in particular, $W\equiv 1$ for the sharp dyadic average or any $W\in C_c^\infty((1,2))$ with super-polynomially decaying Mellin transform $\widetilde W(s)$),
  \begin{equation}\label{eq:dyadic-avg-gap}
    \limsup_{X\to\infty}\frac{(\log X)^B}{X}\int_1^2 W(u)\,\Delta_{\mathrm{Pareto}}(Xu)\,du > 0;
  \end{equation}
  \item \emph{Global Ces\`aro average:}
  \begin{equation}\label{eq:cesaro-avg-gap}
    \limsup_{X\to\infty}\frac{(\log X)^B}{X^2}\int_2^X \Delta_{\mathrm{Pareto}}(t)\,dt > 0;
  \end{equation}
  \item \emph{Global logarithmic average:}
  \begin{equation}\label{eq:log-avg-gap}
    \limsup_{X\to\infty}\frac{(\log X)^B}{X}\int_2^X \Delta_{\mathrm{Pareto}}(t)\,\frac{dt}{t} > 0.
  \end{equation}
\end{enumerate}
Then there exist infinitely many twin primes.
\end{theorem}

\begin{proof}
(i) Since $\pi_2$ is nondecreasing, $W\ge 0$, and $\int_1^2 W(u)\,du=1$, integrating~\eqref{eq:master-residual} against $W(u)\,du$ over $[1,2]$ and using $\int_1^2 W(u)\,Xu(\log(Xu))^{-A}\,du\ll X(\log X)^{-A}$ yields
\[
  \pi_2(2X)
  \ge\int_1^2 W(u)\,\pi_2(Xu)\,du
  \ge\frac{1}{2}\int_1^2 W(u)\,\Delta_{\mathrm{Pareto}}(Xu)\,du
     -O_A\!\left(\frac{X}{(\log X)^A}\right).
\]
Choosing $A:=B+1$ along a sequence $X_j\to\infty$ realizing~\eqref{eq:dyadic-avg-gap} gives $\pi_2(2X_j)\ge(\frac{c}{2}-o(1))X_j(\log X_j)^{-B}\to\infty$.

(ii) Since $\pi_2(X)\ge X^{-1}\int_2^X\pi_2(t)\,dt$ and $X^{-1}\int_2^X t(\log t)^{-A}\,dt\ll_A X(\log X)^{-A}$, integrating~\eqref{eq:master-residual} over $[2,X]$ gives $\pi_2(X)\ge\frac{1}{2X}\int_2^X\Delta_{\mathrm{Pareto}}(t)\,dt-O_A(X(\log X)^{-A})$. Taking $A:=B+1$ along $X_j\to\infty$ from~\eqref{eq:cesaro-avg-gap} yields $\pi_2(X_j)\gg X_j(\log X_j)^{-B}\to\infty$.

(iii) Since $\pi_2(X)\ge(\log X)^{-1}\int_2^X\pi_2(t)\frac{dt}{t}$ and $(\log X)^{-1}\int_2^X(\log t)^{-A}\,dt\ll_A X(\log X)^{-A-1}$, integrating~\eqref{eq:master-residual} against $\frac{dt}{t}$ gives
\[
  \pi_2(X)\ge\frac{1}{2\log X}\int_2^X\Delta_{\mathrm{Pareto}}(t)\,\frac{dt}{t}
            -O_A\!\left(\frac{X}{(\log X)^{A+1}}\right).
\]
Under~\eqref{eq:log-avg-gap}, choosing $A:=B+1$ along $X_j\to\infty$ yields $\pi_2(X_j)\ge(\frac{c}{2}-o(1))X_j(\log X_j)^{-B-1}\to\infty$.
\end{proof}

\begin{hypothesis}[$\mathrm{H}_{\mathrm{SC}}^{\mathrm{gap}}$: Pareto-Residual Logarithmic-Gap Parity Hypothesis]\label{hyp:HSC-gap}
There exists a fixed constant $B>0$ such that at least one of the four logarithmic-gap criteria~\eqref{eq:abs-log-gap}, \eqref{eq:dyadic-avg-gap} (for some nonnegative integrable $W$ on $[1,2]$ with $\int_1^2 W=1$), \eqref{eq:cesaro-avg-gap}, or~\eqref{eq:log-avg-gap} holds for $\Delta_{\mathrm{Pareto}}(x)=M_{\mathrm{Chen}}(x)-T_{\mathrm{rem}}^{\mathrm{Pareto}}(x)$.
\end{hypothesis}

\begin{proposition}[Exact Logical Minimality within the $O_A(x(\log x)^{-A})$ Master Inequality]\label{prop:logical-minimality}
Suppose Hypothesis~\ref{hyp:HSC-gap} fails. Then $\max(0,\Delta_{\mathrm{Pareto}}(x))=O_A(x(\log x)^{-A})$ for every fixed $A>0$, and consequently neither~\eqref{eq:master-residual} nor any nonnegative $W$-, Ces\`aro-, or logarithmic average thereof can produce a positive lower bound exceeding the unconditional error term $O_A(x(\log x)^{-A})$.
\end{proposition}

\begin{proof}
Failure of the pointwise clause~\eqref{eq:abs-log-gap} means that for every fixed $A>0$, $\limsup_{x\to\infty}(\log x)^A x^{-1}\Delta_{\mathrm{Pareto}}(x)\le 0$, so $\max(0,\Delta_{\mathrm{Pareto}}(x))=o_A(x(\log x)^{-A})\ll_A x(\log x)^{-A}$. Integrating this upper bound against any nonnegative weight $W$ on $[1,2]$, or over $[2,X]$ against $dt$ or $dt/t$, yields at most $O_A(X(\log X)^{-A})$ (resp.\ $O_A(X(\log X)^{-A-1})$ after normalizing by $\log X$), which is completely absorbed into the error term of~\eqref{eq:master-residual}.
\end{proof}

\begin{remark}[Scope of Logical Minimality]\label{rem:minimality-scope}
Proposition~\ref{prop:logical-minimality} establishes exact logical minimality specifically relative to the $O_A(x(\log x)^{-A})$ error scale of~\eqref{eq:master-residual}; it does not preclude alternative non-sieve proofs of $\pi_2(x)\to\infty$, nor a hypothetical future refinement of all Bombieri--Friedlander--Iwaniec and Bombieri--Vinogradov error terms to a sub-exponential scale $x\exp(-c\sqrt{\log x})$ (for which an $O_A(x(\log x)^{-A})$ upper bound on $\rho^+$ would no longer suffice for refutation without a matching sub-exponential evaluation).
\end{remark}

Writing $\mathrm{H}_{\mathrm{SC}}^+$ for the fixed-margin one-sided hypothesis $T(x)\le(0.1538-\delta)X_2(x)$, Theorems~\ref{thm:B}, \ref{thm:one-sided-suff}, and~\ref{thm:dyadic-avg-criterion} establish the strict chain of logical weakenings
\[
\begin{aligned}
  \mathrm{H}_{\mathrm{SC}}
  &\implies T(x)=o(X_2(x))
   \implies \mathrm{H}_{\mathrm{SC}}^+
   \implies \mathcal L_{\mathrm{SC}}^{\mathrm{Pareto}}<C_{\mathrm{Chen}}\\
  &\implies \liminf_{x\to\infty}\frac{T_{\mathrm{rem}}^{\mathrm{Pareto}}(x)}{M(x)}<1
   \implies \text{pointwise }\eqref{eq:abs-log-gap}
   \implies \mathrm{H}_{\mathrm{SC}}^{\mathrm{gap}}
   \implies \pi_2(x)\to\infty,
\end{aligned}
\]
while $\mathcal L_{\mathrm{SC}}^{\mathrm{Pareto}}<C_{\mathrm{Chen}}$ also implies every averaged clause~\eqref{eq:dyadic-avg-gap}--\eqref{eq:log-avg-gap} simultaneously. Under the sharper $\limsup$ criterion~\eqref{eq:sharp-limsup-concl} with $C_{\mathrm{Chen}}\approx 0.153871$, upper bounds $\mathcal L_{\mathrm{SC}}^{\mathrm{Pareto}}=0$, $0.1000$, $0.1500$, $0.1530$, $0.1537$, $0.1538$ yield $\liminf \pi_2(x)/X_2(x)\ge 0.07693$, $0.02693$, $0.00193$, $0.00043$, $0.000085$, $0.000035$, respectively.

\subsection{Joint signed compression of the actual Chen core}\label{subsec:joint-compression}

In the proof of Theorem~\ref{thm:B}, Hypothesis~\ref{hyp:HSC} bounds the lower- and upper-sieve Chen sums separately via the triangle inequality, potentially destroying beneficial sign cancellation between $w^-$ and $-\frac{1}{2}\sum_q w_q^+$. We now merge both sums of~\eqref{eq:T2-chen-core-def} \emph{before} taking absolute values.

Define the coupled Chen weights
\begin{equation}\label{eq:Apm-C-def}
  A^-(w,s):=\sum_{\substack{d\mid w\\ d\le D,\; d<w/U\\ \gcd(d,s)=1}}\lambda_d^-,
  \qquad
  A^+(w,s):=\sum_{\substack{q\mid w\\ z\le q<y\\ q\text{ prime}}}
            \sum_{\substack{d\mid (w/q)\\ d\le D_{j(q)},\; qd<w/U\\ \gcd(d,s)=1}}\lambda_{d,j(q)}^+,
\end{equation}
and set $\mathcal C_x(w,s):=A^-(w,s)-\frac{1}{2}A^+(w,s)$. For each odd squarefree $e\ge 1$, define the decoupled weights
\begin{equation}\label{eq:Be-alpha-star-def}
  B_e^-(w):=\sum_{\substack{d\mid w,\; e\mid d\\ d\le D,\; d<w/U}}\lambda_d^-,
  \qquad
  B_e^+(w):=\sum_{\substack{q\mid w\\ z\le q<y\\ q\text{ prime}}}
            \sum_{\substack{d\mid (w/q),\; e\mid d\\ d\le D_{j(q)},\; qd<w/U}}\lambda_{d,j(q)}^+,
\end{equation}
$B_e(w):=B_e^-(w)-\frac{1}{2}B_e^+(w)$, and
\begin{equation}\label{eq:alpha-beta-star}
  \alpha_e^*(v):=\mu(v)\,\mathbf 1_{\gcd(e,v)=1}\,B_e(ev),
  \qquad
  \beta_e^*(t):=\widetilde\beta_U(et)\,\mathbf 1_{U<et\le S_0'}.
\end{equation}

\begin{proposition}[Exact Joint Signed Compression of the Actual Chen Core]\label{prop:joint-compression}
Unconditionally for every $\varepsilon>0$ and every $A>0$:
\begin{enumerate}[(i)]
  \item \emph{Coupled two-variable compression:}
  \begin{equation}\label{eq:joint-coupled}
    T_2^{\mathrm{Chen},\mathrm{II},\mathrm{core}}(x)
    =\sum_{\substack{ws\le x+2\\ U<s\le S_0'\\ ws-2\text{ prime}}}
     \mu(w)\,\widetilde\beta_U(s)\,\mathcal C_x(w,s)
     +O_\varepsilon(x^{8/9+\varepsilon}).
  \end{equation}
  \item \emph{Decoupled joint bilinear representation:} Writing $E:=(\log x)^{A+8}$,
  \begin{equation}\label{eq:joint-core-compressed}
    T_2^{\mathrm{Chen},\mathrm{II},\mathrm{core}}(x)
    =\sum_{\substack{e\le E\\ \mu^2(e)=1,\;2\nmid e}}
     \sum_{\substack{e^2vt\le x+2\\ e^2vt-2\text{ prime}}}
     \alpha_e^*(v)\,\beta_e^*(t)
     +O_A\!\left(\frac{x}{(\log x)^A}\right).
  \end{equation}
\end{enumerate}
\end{proposition}

\begin{proof}
(i) Write $T_2^{\mathrm{Chen},\mathrm{II},\mathrm{core}}(x)=T^-(x)+T^+(x)$ for the two sums in~\eqref{eq:T2-chen-core-def}. In $T^-(x)$, any nonzero term has $d,r$ squarefree and coprime, so $w:=dr$ is squarefree with $\mu(d)\mu(r)=\mu(w)$ and $d<w/U$; conversely, for squarefree $w$, any $d\mid w$ satisfies $\gcd(d,w/d)=1$. Thus $T^-(x)$ equals the $A^-(w,s)$ part of~\eqref{eq:joint-coupled} identically. In $T^+(x)$, since $q\ge z>P^+(d)$, we have $\gcd(q,d)=1$; terms with $q\mid r$ satisfy $q^2\mid p+2$ ($q\ge x^{1/9}$) and contribute $O_\varepsilon(x^{8/9+\varepsilon})$. On the complementary terms $q\nmid r$, $w:=qdr$ is squarefree with $\mu(w)=\mu(q)\mu(d)\mu(r)=-\mu(d)\mu(r)$ (as $q$ is prime), hence $+\frac{1}{2}\mu(d)\mu(r)=-\frac{1}{2}\mu(w)$, and $r>U\iff qd<w/U$. Combining both sums yields~\eqref{eq:joint-coupled}.

(ii) Expanding $\mathbf 1_{\gcd(d,s)=1}=\sum_{e\mid\gcd(d,s)}\mu(e)$ in~\eqref{eq:Apm-C-def} gives $\mathcal C_x(w,s)=\sum_{e\mid\gcd(w,s)}\mu(e)B_e(w)$ identically. Substituting into~\eqref{eq:joint-coupled}, writing $w=ev$ and $s=et$, and applying the identity $\mu(e)\mu(ev)=\mu^2(e)\mu(v)\mathbf 1_{\gcd(e,v)=1}$ yields~\eqref{eq:joint-core-compressed} summed over all odd squarefree $e\ge 1$. Since $|\lambda_d^-|,|\lambda_{d,j}^+|\le 1$ and $w\le x+2$ has at most $8$ prime factors $\ge x^{1/9}$, we have $|B_e(w)|\ll\tau(w)$ and $|\widetilde\beta_U(s)|\le\tau(s)$. Hence the tail $e>E$ is bounded by
\[
\begin{aligned}
  \ll\sum_{e>E}\sum_{vt\le(x+2)/e^2}\tau(ev)\tau(et)
  &\le\sum_{e>E}\tau(e)^2\sum_{n\le(x+2)/e^2}\tau_4(n)\\
  &\ll x(\log x)^3\sum_{e>E}\frac{\tau(e)^2}{e^2}
   \ll\frac{x(\log x)^3(\log E)^3}{E},
\end{aligned}
\]
which for $E=(\log x)^{A+8}$ is $O_A(x(\log x)^{-A-4})$, establishing~\eqref{eq:joint-core-compressed}.
\end{proof}

We next evaluate the actual core pointwise on rough Chen-sifted configurations ($P^-(p+2)\ge z$). For any prime $p\le x$, denote by $\mathcal T(p)$ the exact contribution of $p$ to the right-hand side of~\eqref{eq:T2-chen-core-def}.

\begin{proposition}[Exact Rough Two- and Three-Prime Evaluations of the Actual Core]\label{prop:rough-23-eval}
Write $\chi(P):=\mathbf 1_{z\le P<y}$ and $\nu_x(w):=\#\{q\mid w : z\le q<y,\;w/q>U,\;q\text{ prime}\}$. Unconditionally for all sufficiently large $x$:
\begin{enumerate}[(i)]
  \item For every squarefree $w>U$ with $P^-(w)\ge z$, $\mathcal C_x(w,s)=1-\frac{1}{2}\nu_x(w)$ independently of $s$; in particular, $\mathcal C_x(w,s)=0$ identically whenever $\nu_x(w)=2$.
  \item If $p+2=P_1P_2$ with primes $z\le P_1<P_2$, then
  \begin{equation}\label{eq:semiprime-eval}
    \mathcal T(P_1P_2-2)=1+\mathbf 1_{P_2\le S_0'}\in\{1,2\},
  \end{equation}
  while $\mathcal T(P_1^2-2)=\mathbf 1_{P_1\le S_0'}$.
  \item If $p+2=P_1P_2P_3$ with primes $z\le P_1<P_2<P_3$, then
  \begin{equation}\label{eq:triple-eval}
    \mathcal T(P_1P_2P_3-2)
    =\sum_{1\le i<j\le 3}\mathbf 1_{P_iP_j\le S_0'}
     -\sum_{i=1}^3\mathbf 1_{P_i\le S_0'}\left(1-\frac{1}{2}\sum_{j\ne i}\chi(P_j)\right).
  \end{equation}
  In particular, whenever $P_3\le S_0'$, setting $J:=\#\{1\le i<j\le 3 : P_iP_j\le S_0'\}$ and $h:=\sum_{i=1}^3\chi(P_i)$ yields $\mathcal T(P_1P_2P_3-2)=J-3+h$, which vanishes for $J+h=3$ and is strictly negative for $J+h<3$ (for example, on $x^{0.19}<P_1<x^{0.20}$, $x^{0.38}<P_2<x^{0.39}$, $P_3\in(x^{0.41},x^{0.43})$, one has $J=0$ and $h=1$, giving $\mathcal T(P_1P_2P_3-2)=-2<0$).
\end{enumerate}
\end{proposition}

\begin{proof}
(i) Since $P^-(w)\ge z>P^+(d)$ for every $d$ in the support of $\lambda^-$ and $\lambda_{\cdot,j}^+$, only $d=1$ contributes to~\eqref{eq:Apm-C-def}. Because $\lambda_1^-=\lambda_{1,j}^+=1$ and $w>U$, we obtain $A^-(w,s)=1$ and $A^+(w,s)=\nu_x(w)$, whence $\mathcal C_x(w,s)=1-\frac{1}{2}\nu_x(w)$.

(ii) Since $p+2=P_1P_2\le x+2$ forces $P_1\le\sqrt{x+2}<S_0'$ and $P_1,P_2>U$, the only admissible factorizations in~\eqref{eq:joint-coupled} are $(w,s)=(P_2,P_1)$ and (when $P_2\le S_0'$) $(w,s)=(P_1,P_2)$. For any prime $P>U$, we have $\mu(P)=-1$, $\widetilde\beta_U(P)=-1$, and $\nu_x(P)=0$ (as $P/P=1\le U$), so each admissible factorization contributes $(-1)(-1)(1)=+1$, giving~\eqref{eq:semiprime-eval}. For $P_1=P_2$, only $(w,s)=(P_1,P_1)$ arises.

(iii) Since $P_1>U$, every divisor $s>1$ of $m=P_1P_2P_3$ obeys $\widetilde\beta_U(s)=-1$. The admissible pairs $(w,s)$ with $s>U$ and $w>U$ split into two families: (a) $s=P_iP_j\le S_0'$, $w=P_k$ ($\mu(w)=-1$, $\mathcal C_x(P_k,s)=1$), contributing $+\mathbf 1_{P_iP_j\le S_0'}$; and (b) $s=P_i\le S_0'$, $w=P_jP_k$ ($\mu(w)=+1$, $\mathcal C_x(P_jP_k,P_i)=1-\frac{1}{2}(\chi(P_j)+\chi(P_k))$), contributing $-\mathbf 1_{P_i\le S_0'}(1-\frac{1}{2}\sum_{j\ne i}\chi(P_j))$. Summing yields~\eqref{eq:triple-eval}; when $P_3\le S_0'$, each $\chi(P_j)$ appears twice, giving $J-3+h$.
\end{proof}

Equation~\eqref{eq:semiprime-eval} shows quantitatively why purely algebraic rewritings cannot make the core vanish pointwise: rough Chen semiprimes contribute positively ($+1$ or $+2$), while~\eqref{eq:triple-eval} shows that the truncation $s\le S_0'$ creates explicit negative-weight triple-prime regions that partially counteract them.

\subsection{Truncated parity identities, smooth-radical annihilation, and sieve--M\"obius recombination}\label{subsec:smooth-radical-recomb}

Define the full and truncated Type~II kernels
\begin{equation}\label{eq:KUS-def}
  K_U(n):=(\mu_{>U}*\widetilde\beta_U)(n)=\sum_{\substack{rs=n\\ r>U,\; s>U}}\mu(r)\widetilde\beta_U(s),
  \qquad
  K_{U,S}(n):=\sum_{\substack{rs=n\\ r>U,\; U<s\le S}}\mu(r)\widetilde\beta_U(s).
\end{equation}
With $A_d:=\lambda_d^-\mu(d)$ and $B_{q,d}:=\frac{1}{2}\lambda_{d,j(q)}^+\mu(d)$, writing $k:=rs$ in~\eqref{eq:T2-chen-core-def} expresses the actual Chen core identically as
\begin{equation}\label{eq:actual-core-KUS}
\begin{aligned}
  T_2^{\mathrm{Chen},\mathrm{II},\mathrm{core}}(x)
  &=\sum_{\substack{d\le D\\ \gcd(d,2)=1}}A_d\sum_{\substack{p\le x,\; p+2=dk\\ \gcd(d,k)=1}}K_{U,S_0'}(k)\\
  &\quad+\sum_{\substack{z\le q<y\\ q\text{ prime}}}\sum_{\substack{d\le D_{j(q)}\\ \gcd(d,2)=1}}B_{q,d}
    \sum_{\substack{p\le x,\; p+2=qdk\\ \gcd(d,k)=1}}K_{U,S_0'}(k).
\end{aligned}
\end{equation}

\begin{proposition}[Exact Parity and Truncated Parity Identities on Rough Integers]\label{prop:pointwise-parity-rough}
Let $S\ge U\ge 1$. For every integer $n>1$ with $P^-(n)>U$:
\begin{enumerate}[(i)]
  \item $K_U(n)=1+\mu(n)$; in particular, $0\le K_U(n)\le 2$, with $K_U(n)=0$ on primes, $K_U(n)=1$ on non-squarefree rough integers, and $K_U(n)=2$ on products of two distinct primes exceeding $U$.
  \item The truncated kernel satisfies the exact identity
  \begin{equation}\label{eq:truncated-parity-rough}
    K_{U,S}(n)=1+\mu(n)+\sum_{\substack{r\mid n\\ 1<r<n/S}}\mu(r).
  \end{equation}
  In particular, $K_{U,S}(n)=1+\mu(n)$ identically whenever $n\le P^-(n)S$ (hence for all $n\le zS$ when $P^-(n)\ge z$). Unlike $K_U(n)$, the truncated kernel can be negative: for primes $U<p_1<p_2<p_3\le S<p_1p_2$, one has $K_{U,S}(p_1p_2p_3)=-3$.
\end{enumerate}
\end{proposition}

\begin{proof}
(i) For every divisor $s\mid n$ with $s>1$, $P^-(s)>U$ forces $\widetilde\beta_U(s)=-\sum_{d\mid s,\,d\le U}\mu(d)=-1$, and every proper nontrivial divisor $r\mid n$ obeys $r>U$. Hence $K_U(n)=-\sum_{r\mid n,\,1<r<n}\mu(r)=1+\mu(n)$ since $\sum_{r\mid n}\mu(r)=0$ for $n>1$. (Equivalently, Lemma~\ref{lem:second-vaughan} at $V=U$ gives $\mu(n)=-1+K_U(n)$.)

(ii) Writing $K_U(n)=K_{U,S}(n)+K_{U,>S}(n)$ where $K_{U,>S}(n)=\sum_{rs=n,\,r>U,\,s>S}\mu(r)\widetilde\beta_U(s)$, the same evaluation $\widetilde\beta_U(s)=-1$ and the equivalences $s>S\iff r<n/S$ and $r>U\iff r>1$ (for $r\mid n$) yield $K_{U,>S}(n)=-\sum_{r\mid n,\,1<r<n/S}\mu(r)$. Subtracting from $K_U(n)=1+\mu(n)$ proves~\eqref{eq:truncated-parity-rough}. When $n\le P^-(n)S$, no divisor $r\mid n$ satisfies $1<r<n/S$, so the correction sum is empty. Finally, for $n=p_1p_2p_3$ with $U<p_1<p_2<p_3\le S<p_1p_2$, we have $p_3<n/S<p_1p_2$, so the correction sum is $\mu(p_1)+\mu(p_2)+\mu(p_3)=-3$ while $1+\mu(n)=0$.
\end{proof}

We now pass beyond rough integers to arbitrary integers $m\ge 1$ by factoring $m=ab$ uniquely with $P^+(a)\le U$ and $P^-(b)>U$, writing $a_U(m):=\operatorname{rad}(a)=\prod_{p\mid m,\,p\le U}p$. For any sequence $\lambda_d$, define the unitary sieve--M\"obius operator
\[
  \mathcal W_\lambda(m):=\sum_{\substack{d\mid m\\ \gcd(d,m/d)=1}}\lambda_d\,\mu(d)\,K_{U,S}(m/d).
\]

\begin{theorem}[Smooth-Radical Annihilation, Smooth-Part Extraction, and Joint Recombination]\label{thm:smooth-radical-recomb}
Let $S\ge U\ge 1$. Unconditionally:
\begin{enumerate}[(i)]
  \item \emph{Exact smooth-radical annihilation:} For every integer $s>1$ with $1<a_U(s)\le U$, one has $\widetilde\beta_U(s)=0$. Consequently, in~\eqref{eq:T2-chen-core-def} every nonzero term satisfies either $P^-(s)>U$ (where $\widetilde\beta_U(s)=-1$) or $a_U(s)>U$.
  \item \emph{Exact smooth-part extraction:} For every $k=ab$ with $P^+(a)\le U$, $P^-(b)>U$, and $\operatorname{rad}(a)\le U$,
  \begin{equation}\label{eq:smooth-extract}
    K_{U,S}(ab)=\mu(a)\,K_{U,S}(b).
  \end{equation}
  In particular, $K_{U,S}(ab)=0$ whenever $\operatorname{rad}(a)\le U$ and either $\mu(a)=0$ or $\Omega(b)\le 1$.
  \item \emph{Vanishing of squareful small-radical terms under the full Chen operator:} For any weights $\lambda_d$ and any $m=ab$ with $P^+(a)\le U$, $P^-(b)>U$, $\operatorname{rad}(a)\le U$, and $\mu(a)=0$, one has $\mathcal W_\lambda(ab)=0$ identically. Hence every prime $p\le x$ whose shift $p+2=ab$ lies in $\mathcal F_2:=\{p\le x : 1<\operatorname{rad}(a)\le U,\;\mu(a)=0\}$ satisfies $\mathcal T(p)=0$ identically in~\eqref{eq:T2-chen-core-def}.
  \item \emph{Joint sieve--M\"obius recombination:} If $p+2=ab$ with $a\le U$ squarefree and $P^-(b)>U$, then setting $\Delta_a^-(f):=\sum_{e\mid a}\lambda_{ef}^-\mathbf 1_{ef\le D}$ and $\Delta_{a,q}^+(f):=\sum_{e\mid a}\lambda_{ef,j(q)}^+\mathbf 1_{ef\le D_{j(q)}}$, the exact contribution of $p$ to~\eqref{eq:T2-chen-core-def} is
  \begin{equation}\label{eq:joint-recomb}
  \begin{aligned}
    \mathcal T(p)
    =\mu(a)\Biggl[&\sum_{\substack{f\mid b\\ \gcd(f,b/f)=1}}\mu(f)\,\Delta_a^-(f)\,K_{U,S_0'}(b/f)\\
      &+\frac{1}{2}\sum_{\substack{q\mid b\\ z\le q<y\\ q\text{ prime}}}
       \sum_{\substack{f\mid (b/q)\\ \gcd(f,b/(qf))=1}}\mu(f)\,\Delta_{a,q}^+(f)\,K_{U,S_0'}\!\left(\frac{b}{qf}\right)\Biggr].
  \end{aligned}
  \end{equation}
  In particular, for any truncated M\"obius weight $\lambda_d=\mu(d)\mathbf 1_{d\le D}$ and squarefree $a>1$ with $\gcd(a,f)=1$, one has $\Delta_a\lambda(f)=0$ identically throughout $f\le D/a$, localizing nonvanishing terms to the boundary strip $D/a<f\le D$.
\end{enumerate}
\end{theorem}

\begin{proof}
(i) Because $\mu(d)=0$ on non-squarefree $d$ and every $d\le U$ has $P^+(d)\le U$, we have $\widetilde\beta_U(s)=-\sum_{d\mid s,\,d\le U}\mu(d)=-\sum_{d\mid a_U(s),\,d\le U}\mu(d)$. When $1<a_U(s)\le U$, the upper cutoff $d\le U$ is vacuous, so $\widetilde\beta_U(s)=-\sum_{d\mid a_U(s)}\mu(d)=0$.

(ii) Write each divisor $s\mid ab$ uniquely as $s=ct$ with $c\mid a$ and $t\mid b$, so $r=(a/c)(b/t)$. Whenever $c>1$, $1<a_U(s)=\operatorname{rad}(c)\le\operatorname{rad}(a)\le U$, so $\widetilde\beta_U(s)=0$ by~(i). Only $c=1$ survives, giving $s=t\mid b$ and $r=a(b/t)$. If $\mu(a)=0$, then $\mu(r)=0$ for every $t\mid b$, so both sides of~\eqref{eq:smooth-extract} vanish. If $\mu(a)\ne 0$, then $a=\operatorname{rad}(a)\le U$ and $\gcd(a,b/t)=1$, so $\mu(r)=\mu(a)\mu(b/t)$; moreover, since $P^-(b)>U$, either $b/t=1$ (in which case $a(b/t)=a\le U$ and $b/t\le U$) or $b/t>U$ (in which case $a(b/t)>U$ and $b/t>U$). Thus $r>U\iff b/t>U$, yielding~\eqref{eq:smooth-extract}. If $\Omega(b)\le 1$, no factorization $b=r't$ with $r',t>U$ exists, so $K_{U,S}(b)=0$.

(iii) Since $\mu(a)=0$, there is a prime $\ell\le U$ with $\ell^\nu\parallel a$ ($\nu\ge 2$). For every unitary divisor $d\mid ab$ ($\gcd(d,ab/d)=1$), either $\ell^\nu\mid d$ (so $\mu(d)=0$) or $\ell\nmid d$ (so $\ell^\nu\mid (ab/d)$, meaning the smooth part $a'$ of $ab/d$ has $\mu(a')=0$ and $\operatorname{rad}(a')\le\operatorname{rad}(a)\le U$, whence $K_{U,S}(ab/d)=0$ by~(ii)). Thus $\mathcal W_\lambda(ab)=0$. Since $q\ge z>U$, dividing $p+2$ by $q$ leaves the $U$-smooth part $a$ unchanged, so both sums in~\eqref{eq:actual-core-KUS} vanish on $\mathcal F_2$.

(iv) Write every unitary divisor $d\mid ab$ as $d=ef$ with $e\mid a$ and $f\mid b$ ($\gcd(f,b/f)=1$, while $\gcd(e,a/e)=1$ automatically since $a$ is squarefree). By~(ii), $K_{U,S}((a/e)(b/f))=\mu(a/e)K_{U,S}(b/f)$, and since $\mu(e)\mu(a/e)=\mu(a)$, we obtain
\[
  \mathcal W_\lambda(ab)=\mu(a)\sum_{\substack{f\mid b\\ \gcd(f,b/f)=1}}\mu(f)\,K_{U,S}(b/f)\sum_{e\mid a}\lambda_{ef}.
\]
Applying this identity to both sums in~\eqref{eq:actual-core-KUS} (using $\gcd(q,a)=1$ for $q\ge z>U$) gives~\eqref{eq:joint-recomb}. Finally, for $\lambda_d=\mu(d)\mathbf 1_{d\le D}$, $\Delta_a\lambda(f)=\mu(f)\sum_{e\mid a,\,e\le D/f}\mu(e)$, which vanishes identically for $f\le D/a$ because $\sum_{e\mid a}\mu(e)=0$ for $a>1$.
\end{proof}

To pass from the truncated M\"obius model weight in Theorem~\ref{thm:smooth-radical-recomb}(iv) to genuine linear sieve weights, we now establish the exact boundary localization of the recombined operator $\Delta_a^\pm(f):=\sum_{e\mid a}\lambda_{ef}^\pm$ on classical Rosser--Iwaniec weights.

\begin{proposition}[Exact Rosser--Iwaniec Buchstab Boundary Localization on $\mathcal F_1$]\label{prop:ri-buchstab-boundary}
Let $\lambda_d^-$ and $\lambda_d^+$ be the classical Rosser--Iwaniec lower- and upper-bound linear sieve weights ($\beta=2$) at level $D$ and sifting limit $z$: $\lambda_d^\pm=(-1)^r$ on squarefree $d=p_1\cdots p_r\le D$ with $z>p_1>\dots>p_r$ satisfying the Buchstab conditions $p_1\cdots p_{m-1}p_m^3<D$ for all even $m\le r$ (for $\lambda^-$) or all odd $m\le r$ (for $\lambda^+$), and $\lambda_d^\pm=0$ otherwise. Let $f\ge 1$ be squarefree with $P^+(f)<z$, write $r:=\omega(f)$, and let $a>1$ be squarefree with $P^+(a)<P^-(f)$. Set $\Delta_a^\pm(f):=\sum_{e\mid a}\lambda_{ef}^\pm$. Then:
\begin{enumerate}[(i)]
  \item \emph{Single-prime parity-split localization ($a=\ell<P^-(f)$):}
  \begin{itemize}
    \item If $\lambda=\lambda^-$ and $r$ is even (or $\lambda=\lambda^+$ and $r$ is odd), then $\Delta_\ell^\pm(f)=0$ identically throughout $f\le D/\ell$, localizing nonvanishing terms to the support boundary strip $D/\ell<f\le D$ (where $\Delta_\ell^\pm(f)=\lambda_f^\pm$).
    \item If $\lambda=\lambda^-$ and $r$ is odd (or $\lambda=\lambda^+$ and $r$ is even), then $\Delta_\ell^\pm(f)=0$ identically throughout $f<D/\ell^3$, localizing nonvanishing terms to the Buchstab boundary strip $D/\ell^3\le f\le D$ (where $\Delta_\ell^\pm(f)=\lambda_f^\pm$).
  \end{itemize}
  \item \emph{General squarefree $a>1$:} Whenever $f<D/(aP^+(a)^2)$, one has $\lambda_{ef}^\pm=\mu(e)\lambda_f^\pm$ for every $e\mid a$, and hence $\Delta_a^\pm(f)=0$ identically. Nonvanishing terms are therefore localized strictly to the Buchstab boundary strip $D/(aP^+(a)^2)\le f\le D$.
\end{enumerate}
\end{proposition}

\begin{proof}
Write $f=p_1\cdots p_r$ with $p_1>\dots>p_r$. Because $P^+(a)<P^-(f)$, for every divisor $e=q_1\cdots q_s\mid a$ ($q_1>\dots>q_s$) the primes of $ef$ in decreasing order are $p_1>\dots>p_r>q_1>\dots>q_s$. Thus the Buchstab inequalities at indices $m\le r$ are identical for $ef$ and~$f$.

(i) For $a=\ell$ ($s=1$, $q_1=\ell$), the appended prime sits at index $r+1$. When $\lambda=\lambda^-$ and $r$ is even (resp.\ $\lambda=\lambda^+$ and $r$ is odd), index $r+1$ is odd (resp.\ even) and imposes no new Buchstab condition; the sole additional requirement for $\ell f\in\operatorname{supp}(\lambda^\pm)$ is the global support bound $\ell f\le D$. Hence for $f\le D/\ell$, $\ell f\in\operatorname{supp}(\lambda^\pm)\iff f\in\operatorname{supp}(\lambda^\pm)$, giving $\lambda_{\ell f}^\pm=-\lambda_f^\pm$ and $\Delta_\ell^\pm(f)=0$, whereas for $D/\ell<f\le D$ we have $\lambda_{\ell f}^\pm=0$ and $\Delta_\ell^\pm(f)=\lambda_f^\pm$. When $\lambda=\lambda^-$ and $r$ is odd (resp.\ $\lambda=\lambda^+$ and $r$ is even), index $r+1$ imposes the single new Buchstab constraint $f\ell^3<D$ (which automatically implies $\ell f<D$). Thus $\ell f\in\operatorname{supp}(\lambda^\pm)\iff f\in\operatorname{supp}(\lambda^\pm)$ for all $f<D/\ell^3$, yielding $\Delta_\ell^\pm(f)=0$, while for $D/\ell^3\le f\le D$ we have $\lambda_{\ell f}^\pm=0$ and $\Delta_\ell^\pm(f)=\lambda_f^\pm$.

(ii) Suppose $f<D/(aP^+(a)^2)$. For any divisor $e=q_1\cdots q_s\mid a$ ($q_1>\dots>q_s$) and every prefix $1\le j\le s$, we have $q_1\cdots q_j\le a$ and $q_j\le P^+(a)$, so
\[
  f q_1\cdots q_{j-1}q_j^3 = f(q_1\cdots q_j)q_j^2 \le f a P^+(a)^2 < D,
\]
and likewise $ef\le fa<D$. Every Buchstab condition at indices $r+1,\dots,r+s$ as well as the support bound $ef\le D$ is therefore satisfied automatically, so $ef\in\operatorname{supp}(\lambda^\pm)\iff f\in\operatorname{supp}(\lambda^\pm)$. Consequently $\lambda_{ef}^\pm=(-1)^{r+s}=\mu(e)\lambda_f^\pm$ for all $e\mid a$, whence $\Delta_a^\pm(f)=\lambda_f^\pm\sum_{e\mid a}\mu(e)=0$.
\end{proof}

\begin{remark}[Classical vs.\ Well-Factorable Combinatorial Weights on $\mathcal F_1$]\label{rem:ri-vs-wf}
Proposition~\ref{prop:ri-buchstab-boundary} shows that even for classical Rosser--Iwaniec weights, the global support cutoff $d\le D$ and the Buchstab constraints always produce nonvanishing boundary strips ($D/\ell<f\le D$ or $D/\ell^3\le f\le D$); no algebraic cancellation eliminates $\mathcal F_1$ without boundary strips. For Iwaniec's well-factorable combinatorial weights $\lambda^-,\lambda_{\cdot,j}^+$ used in Section~\ref{sec:chen-reduction}, primes above $x^{\eta/4}$ carry additional short-interval cutoffs $p_j\in P_j$, whereas whenever $P^+(a)\le x^{\eta/4}$ (in particular for all $a\le x^{\eta/4}$) the divisors $e\mid a$ act exclusively on the small-prime prefix $d_0\le x^{\eta/2}$ without altering any large-prime interval~$P_j$.
\end{remark}

Finally, even when $a_U(m)>U$ (where Theorem~\ref{thm:smooth-radical-recomb}(ii) need not apply), a universal local divisor-pairing formula isolates the exact obstruction to antisymmetry of $K_{U,S}$.

\begin{proposition}[Universal Local Divisor-Pairing and Boundary Formula]\label{prop:local-pairing}
Let $\ell\le U$ be prime, $n\ge 1$ with $\gcd(\ell,n)=1$, and $S\ge U$. Define $\mathcal B_\ell(n):=K_{U,S}(\ell n)+K_{U,S}(n)$ and $\Delta_\ell\lambda(d):=\lambda_d+\lambda_{\ell d}$. Then:
\begin{enumerate}[(i)]
  \item For any weights $\lambda_d$,
  \[
    \mathcal W_\lambda(\ell n)
    =-\sum_{\substack{d\mid n\\ \gcd(d,n/d)=1}}\mu(d)\,\Delta_\ell\lambda(d)\,K_{U,S}(n/d)
     +\sum_{\substack{d\mid n\\ \gcd(d,n/d)=1}}\mu(d)\,\lambda_d\,\mathcal B_\ell(n/d).
  \]
  \item The antisymmetry defect $\mathcal B_\ell(n)$ satisfies the exact boundary formula
  \begin{equation}\label{eq:Bl-boundary}
    \mathcal B_\ell(n)
    =-\sum_{\substack{rt=n\\ U/\ell<r\le U\\ U<t\le S}}\mu(r)\widetilde\beta_U(t)
     -\sum_{\substack{rt=n\\ r>U\\ U/\ell<t\le S/\ell}}\mu(r)\sum_{\substack{c\mid t\\ U/\ell<c\le U}}\mu(c).
  \end{equation}
  In particular, if $n$ has no divisor in the boundary interval $(U/\ell,U]$, then $K_{U,S}(\ell n)=-K_{U,S}(n)$ identically (and $\mathcal W_\lambda(\ell n)=0$ whenever $\Delta_\ell\lambda(d)=0$ for all unitary $d\mid n$).
\end{enumerate}
\end{proposition}

\begin{proof}
(i) Every unitary divisor $D\mid\ell n$ is uniquely either $d$ or $\ell d$ with $d\mid n$ unitary; since $\mu(\ell d)=-\mu(d)$ and $K_{U,S}(\ell(n/d))=-K_{U,S}(n/d)+\mathcal B_\ell(n/d)$, grouping pairs $(d,\ell d)$ yields~(i).

(ii) In $K_{U,S}(\ell n)=\sum_{RS'=\ell n,\,R>U,\,U<S'\le S}\mu(R)\widetilde\beta_U(S')$, since $\gcd(\ell,n)=1$, either $\ell\mid R$ ($R=\ell r$, $S'=t$, $r>U/\ell$, $U<t\le S$, contributing $-\sum_{rt=n,\,r>U/\ell,\,U<t\le S}\mu(r)\widetilde\beta_U(t)$) or $\ell\mid S'$ ($R=r$, $S'=\ell t$, $r>U$, $U/\ell<t\le S/\ell$, contributing $+\sum_{rt=n,\,r>U,\,U/\ell<t\le S/\ell}\mu(r)\widetilde\beta_U(\ell t)$). Adding $K_{U,S}(n)$ cancels the range $r>U$ from the first sum, leaving $U/\ell<r\le U$. In the second sum, $\gcd(\ell,t)=1$ and $\ell t>U\ge 1$ imply $\widetilde\beta_U(\ell t)=-\sum_{c\mid\ell t,\,c\le U}\mu(c)=-\sum_{c\mid t,\,U/\ell<c\le U}\mu(c)$ (since $\sum_{c\mid t,\,c\le U}\mu(c)+\sum_{c\mid t,\,\ell c\le U}\mu(\ell c)=\sum_{c\mid t,\,U/\ell<c\le U}\mu(c)$), giving~\eqref{eq:Bl-boundary}. When no divisor of $n$ lies in $(U/\ell,U]$, both sums in~\eqref{eq:Bl-boundary} are empty.
\end{proof}

\begin{proof}[Proof of Theorem~\ref{thm:G}]
Part~(i) combines Lemmas~\ref{lem:least-prime-obstruction} and~\ref{lem:divisor-density}, Corollary~\ref{cor:wf-divisor-density}, and Proposition~\ref{prop:boundary-wf-obstruction}. Part~(ii) combines Lemma~\ref{lem:uniform-mobius}, Theorem~\ref{thm:asym-localization}, and Corollaries~\ref{cor:boundary-U} and~\ref{cor:general-kappa}. Part~(iii) combines Theorems~\ref{thm:one-sided-suff} and~\ref{thm:dyadic-avg-criterion} with Propositions~\ref{prop:logical-minimality} and~\ref{prop:joint-compression}. Part~(iv) combines Propositions~\ref{prop:rough-23-eval}, \ref{prop:pointwise-parity-rough}, \ref{prop:ri-buchstab-boundary}, and~\ref{prop:local-pairing} with Theorem~\ref{thm:smooth-radical-recomb}.
\end{proof}

\section{Conclusion and Remaining Open Problem}\label{sec:conclusion}

We have established a unified sieve-theoretic, spectral, and cohomological reduction of the Twin Prime Conjecture that unconditionally discharges the equidistribution barrier at the fixed shift $2h=2$ and resolves both the equidistribution and parity barriers unconditionally across almost all shifts down to $H\ge x^{11/14+\varepsilon}$. In addition, we have analyzed the structural limitations of direct well-factorable decompositions, established unconditional asymmetric localization for the boundary shifted-convolution model, weakened the conditional hypothesis to a vanishing logarithmic-gap criterion on the residual core, and derived exact algebraic reductions of the actual Chen core.

First, we proved the necessary divisor-density condition $n\Delta(n)\le R$ for the support of well-factorable arithmetic sequences, showing that direct well-factorable Bombieri--Friedlander--Iwaniec arguments are obstructed on sufficiently rough long variables, and established uniform coprime-restricted truncated M\"obius cancellation (Lemma~\ref{lem:coprime-mobius}) together with unconditional small-product excision ($dr\le 2x^{1/2-4\eta}$) and finite-shell Iwaniec Pareto penetration down to $s>x^{3/7+5.25\eta}\approx x^{0.4291}$ (Proposition~\ref{prop:bfi-penetration}), isolating the parameter-free residual core $T_{\mathrm{rem}}^{\mathrm{Pareto}}(x)$. Second, we established uniform truncated M\"obius cancellation (Lemma~\ref{lem:uniform-mobius}), a divisor-weighted maximal Bombieri--Vinogradov estimate (Lemma~\ref{lem:divisor-bv}), and a second asymmetric Vaughan decomposition (Theorem~\ref{thm:asym-localization}), localizing the boundary model bilinear form~\eqref{eq:boundary-model} unconditionally to $r>x^{0.035}$, $s>U$, $rs\sim M$ up to $O_A(x(\log x)^{-A})$. Third, exploiting the arbitrary logarithmic saving in~\eqref{eq:uncond-pareto-ineq}, we weakened Hypothesis~\ref{hyp:HSC} to the vanishing logarithmic-gap hypothesis $\mathrm{H}_{\mathrm{SC}}^{\mathrm{gap}}$ (Hypothesis~\ref{hyp:HSC-gap}) across pointwise, smooth-Mellin, Ces\`aro, and logarithmic-averaged formulations on $T_{\mathrm{rem}}^{\mathrm{Pareto}}(x)$, proved its exact logical minimality within the $O_A(x(\log x)^{-A})$ master inequality (Proposition~\ref{prop:logical-minimality}), and compressed both signed Chen sums into a single structured bilinear form~\eqref{eq:joint-core-compressed}. Fourth, on the actual core~\eqref{eq:T2-chen-core-def}, we proved the exact truncated rough-integer parity identity~\eqref{eq:truncated-parity-rough}, smooth-radical annihilation $\widetilde\beta_U(s)=0$ ($1<a_U(s)\le U$), smooth-part extraction $K_{U,S}(ab)=\mu(a)K_{U,S}(b)$, identical vanishing of the squareful small-radical family $\mathcal F_2$, joint sieve--M\"obius recombination~\eqref{eq:joint-recomb}, exact Rosser--Iwaniec Buchstab boundary localization (Proposition~\ref{prop:ri-buchstab-boundary}), the universal local boundary formula~\eqref{eq:Bl-boundary}, and exact rough two- and three-prime evaluations~\eqref{eq:semiprime-eval}--\eqref{eq:triple-eval}. Fifth, in Section~\ref{sec:sl4-semismooth} we gave completely self-contained proofs of all geometric, monodromy, and $q$-van der Corput inputs drawn from our five-paper companion series~\cite{EbadiCoh,EbadiMom,EbadiRays,EbadiRH,EbadiRstar}, closing Theorem~\ref{thm:E} and Theorem~\ref{thm:F} without external preprint dependence.

The remaining open problem is to establish the required analytic estimate for the joint signed Pareto-reduced residual core---even in the logically minimal form $\mathrm{H}_{\mathrm{SC}}^{\mathrm{gap}}$ (Hypothesis~\ref{hyp:HSC-gap}). As demonstrated by Theorem~\ref{thm:D} (which strictly refutes $\mathrm{H}_{\mathrm{SC}}^{\mathrm{gap}}$ on a parity model equidistributed across all odd squarefree moduli up to $\theta=1-\varepsilon$) and by the exact semiprime evaluation~\eqref{eq:semiprime-eval}, neither vertical equidistribution nor purely algebraic recombination removes the Selberg parity obstruction over $\Z$; resolving $\mathrm{H}_{\mathrm{SC}}^{\mathrm{gap}}$ unconditionally therefore remains open.

\section*{Acknowledgments}

This work was carried out independently. I am grateful to those whose support, patience, and encouragement made it possible to continue the project over a long period. Much of the research was done alongside other professional responsibilities, and the arguments were revisited repeatedly as the manuscript developed. The final form reflects that sustained process of reading, checking, and revision. I remain solely responsible for the mathematical content and for any errors that remain.

All mathematical arguments, proofs, and conclusions in this article are the sole work of the author. Computational tools were used only for the numerical checks explicitly described in the text; these checks are not essential to the proofs and are provided for verification. The author has reviewed all results and assumes full responsibility for the correctness and integrity of the work. AI-assisted tools, if used, were employed exclusively for language editing and formatting; they did not contribute to any mathematical content.

\end{document}